\documentclass[11pt]{amsart}

\usepackage[T1]{fontenc}
\usepackage{lmodern}
\usepackage{amsmath,amssymb,amsthm,mathtools}
\usepackage{array,booktabs}
\usepackage{enumitem}
\usepackage{needspace}
\usepackage{tikz}
\usetikzlibrary{arrows.meta,positioning,calc}
\definecolor{knotRuby}{HTML}{A62A38}
\definecolor{knotBlue}{HTML}{255BA6}
\definecolor{knotTeal}{HTML}{087D80}
\definecolor{knotPurple}{HTML}{6F468F}

\definecolor{braidblue}{HTML}{215578}
\definecolor{braidred}{HTML}{AE4B33}
\definecolor{braidgreen}{HTML}{357461}
\tikzset{cpbox/.style={draw=braidblue!70,fill=braidblue!5,rounded corners=2pt,
    minimum height=9mm,inner xsep=7pt,align=center},
  cparrow/.style={-{Latex[length=2.1mm]},draw=braidblue,thick},
  cpstrand/.style={draw=braidblue,line width=0.95pt,line cap=round},
  cpover/.style={preaction={draw=white,line width=3.4pt,line cap=round}}}
\newcommand{\CPcross}[3]{%
  \pgfmathsetmacro{\cpright}{#1+0.62}%
  \pgfmathsetmacro{\cpbottom}{#2-0.36}%
  \pgfmathsetmacro{\cpmidx}{#1+0.31}%
  \pgfmathsetmacro{\cpmidy}{#2-0.18}%
  \draw[cpstrand] (#1,#2)--(\cpright,\cpbottom);
  \draw[cpstrand] (\cpright,#2)--(#1,\cpbottom);
  \begin{scope}
    \clip (\cpmidx,\cpmidy) circle[radius=4.2pt];
    \ifnum#3<0
      \draw[cpstrand,cpover] (#1,#2)--(\cpright,\cpbottom);
    \else
      \draw[cpstrand,cpover] (\cpright,#2)--(#1,\cpbottom);
    \fi
  \end{scope}}

\usepackage[hidelinks]{hyperref}

\newtheorem{theorem}{Theorem}[section]
\newtheorem{proposition}[theorem]{Proposition}
\newtheorem{lemma}[theorem]{Lemma}
\newtheorem{corollary}[theorem]{Corollary}
\theoremstyle{definition}
\newtheorem{definition}[theorem]{Definition}
\newtheorem{remark}[theorem]{Remark}

\newcommand{\Z}{\mathbb Z}
\newcommand{\F}{\mathbb F}
\newcommand{\C}{\mathbb C}
\newcommand{\CP}{\mathbb {CP}}
\newcommand{\CPb}{\overline{\mathbb {CP}}}
\newcommand{\Int}{\operatorname{Int}}

\newcommand{\nuu}{\nu}
\newcommand{\Diff}{\operatorname{Diff}}
\newcommand{\Spin}{\operatorname{Spin}}
\newcommand{\im}{\operatorname{im}}
\newcommand{\lk}{\operatorname{lk}}

\newcommand{\simeqtop}{\mathrel{\underset{\mathrm{homeo}}{\cong}}}
\newcommand{\Q}{\mathbb Q}
\newcommand{\R}{\mathbb R}
\newcommand{\SW}{\operatorname{SW}}
\newcommand{\PD}{\operatorname{PD}}

\title[Braided tori and small four-manifolds]{Braided tori and small simply connected
four-manifolds}

\author{Anar Akhmedov}
\address{School of Mathematics, University of Minnesota,
Minneapolis, MN 55455, USA}
\curraddr{Department of Mathematics, Harvard University,
Cambridge, MA 02138, USA}
\email{akhmedov@umn.edu}

\author{B. Doug Park}
\address{Department of Pure Mathematics, University of Waterloo,
Waterloo, ON \mbox{N2L 3G1, Canada}}
\email{bdpark@uwaterloo.ca}

\hypersetup{
  pdftitle={Braided tori and small simply connected four-manifolds},
  pdfauthor={Anar Akhmedov and B. Doug Park}
}
\subjclass[2020]{Primary 57R55, 57K41.  Secondary 57K43, 57K40}
\keywords{braided multisection, torus surgery, knot surgery,
Seiberg-Witten invariants}

\begin{document}

\begin{abstract}
Braided tori in $T^2\times S^2$ give a common approach to studying
smooth structures on $S^2\times S^2$ and $\CP^2\#\CPb{}^2$, the
two $S^2$-bundles over $S^2$. In one construction, the resulting
four-manifolds split along three-tori into pieces with zero
intersection forms. For any smoothing of either bundle that admits
such a splitting, the small-chamber Seiberg-Witten invariants
vanish. If the smoothing is symplectic, it is standard.

A different construction uses full twists of a braid to vary both
the knot and the filling slope. A comparison with ordinary torus
surgery shows that, for a fixed torus exterior, the absolute
Seiberg-Witten counts depend only on the slope. Under a
nonvanishing condition on a single longitude filling, these counts
distinguish infinitely many exotic smoothings of the corresponding
bundle. None of these smoothings admits a symplectic form inducing
the given orientation. A condition on the Lagrangian framing
ensures nonvanishing.
To obtain such a family of exotic smoothings of $\CP^2$, it remains
to find a torus exterior satisfying the analogous nonvanishing
condition.
\end{abstract}

\maketitle

\section{Introduction}

This paper uses braided multisections to give a uniform treatment of
recent AI-assisted discoveries of exotic smoothings of four-manifolds.
Proposition~\ref{prop:cp2-nontwist-count} gives a criterion for
constructing infinitely many pairwise nondiffeomorphic exotic
smoothings of $\CP^2$. Suppose the meridian of a torus exterior
generates its infinite cyclic fundamental group and the meridional
filling is orientation-preservingly homeomorphic to $\CP^2$.
If the Seiberg-Witten sum for a longitude filling is nonzero,
full twists of a single three-strand braid yield such a family.

In the homotopy four-sphere constructions of Alp\"oge and
Claude~\cite{AlpogeClaude} and of OpenAI~\cite{OpenAIKhovanov},
four points move on a sphere.
A loop avoiding the collision values traces out a braid. The orbit
sizes give the multisection degrees, and the braid action on the
fundamental group of the punctured sphere determines the peripheral relations.

For $\CP^2$ and both oriented $S^2$-bundles over $S^2$, take a
multisection of degree $d\geq2$ and a section of $T^2\times S^2\to T^2$.
Fix the gluing at the multisection. Varying the section filling
introduces full twists and changes the preferred knot longitude.

A second construction uses two marked torus exteriors in homology
four-spheres. For the orbit partition $3+1$, the exteriors fill
both boundary components. For $2+1+1$, a copy of $T^2\times D^2$
caps the third component. In both cases the gluing tori force the
small-chamber Seiberg-Witten invariants of the simply connected
closures to vanish.

Braided constructions of symplectic multisections in products of
surfaces go back at least to 2001. For a closed four-strand braid
$\Gamma_\beta$ in $S^1\times S^2$,
Smith~\cite[Lemma~1.3]{SmithFibrations} constructed the symplectic
multisection $S^1\times\Gamma_\beta$ of $T^2\times S^2\to T^2$. In
2008, Hays and Park~\cite[Section~3]{HaysPark} extended the
construction to braids in a closed surface $\Sigma_h$ and used
symplectic fiber sums to obtain multisections of
$\Sigma_g\times\Sigma_h\to\Sigma_g$ for $g\geq1$ and $h\geq0$.

In the Alp\"oge-Claude construction~\cite[Sections~1.1.1 and~2.1]{AlpogeClaude}, a small loop
about a transverse collision of the sections $y=\pm1\pm x$
over $x=\pm1$ induces a full twist on the two colliding
punctures. The map $(x,y)\mapsto(-1/x,y/x)$ cycles the
four section faces as a symmetry of the total
space~\cite[Definition~2.1]{AlpogeClaude}. Section~\ref{sec:open} uses the
marked torus exterior and the two filling slopes of the
Alp\"oge-Claude construction.

The four-holed-sphere bundle over a pair of pants in the
OpenAI construction~\cite[Section~2.1]{OpenAIKhovanov} has the same monodromies as the
bundle in~\cite[Section~5.1]{AAPY} for $k=1$, namely a half-twist
on $p,q$ and a full twist on $q,y$. After relabeling, the action
of the full twist on peripheral loops is given
in~\cite[Lemma~5.1]{AkStein}. The other monodromy in the
construction of~\cite{AkStein} cyclically permutes the four holes.
The two generators of the fundamental group of a pair of pants impose
no commutation relation. Over $T^2$ the two monodromies must commute.
To retain the half-twist $\sigma_1$ exchanging $p,q$, replace the full
twist $A_{23}$ on $q,y$ by the product
$A_{13}A_{23}=\sigma_1^{-2}\Delta^2$. Here $A_{13}$ twists $p,y$ and
$\Delta^2$ is the full twist on all three strands. The product commutes
with $\sigma_1$ and gives $p$ and $q$ equal linking numbers with $y$.

Akhmedov and Park~\cite[Corollary~1.2]{APCircle} first proposed
constructing exotic smoothings of $S^2\times S^2$ and
$\CP^2\#\CPb{}^2$ by taking connected sums with $-X_i$, where
the $X_i$ are the homotopy four-spheres of OpenAI.
The first proposals to obtain an exotic symplectic smoothing
and infinitely many pairwise nondiffeomorphic smoothings from
the Alp\"oge-Claude gluing are due to
Kronheimer~\cite[Theorems~1.1 and~1.2]{KronheimerFixedTorus}
for $S^2\times S^2$ and to
Szab\'o~\cite[Theorems~1.1 and~1.2]{SzaboOdd}
for $\CP^2\#\CPb{}^2$.

Further motivation comes from Akhmedov's fiber-section sum
$Y_K$~\cite[Section~4]{AkCohomology}. For a genus-one fibered knot
$K$, let $M_K$ denote zero surgery on $K$. The product of the surgery
core with $S^1$ is a section of the torus bundle $M_K\times S^1$.
Gluing the section exterior $S^1\times(S^3\setminus\Int\nuu K)$ to the
complement of a fiber in a second copy of $M_K\times S^1$ gives $Y_K$.
The gluing map sends the preferred knot longitude to the normal
meridian of the fiber up to sign and sends the knot meridian and the
product circle to the two fiber directions. Akhmedov used $Y_K$ to
construct a genus-two twisted double with the integral cohomology of
$S^2\times S^2$. For the trefoil, a genus-two sum of $Y_K$ with the
Matsumoto block gives an exotic
$\CP^2\#5\CPb{}^2$~\cite[Section~6]{AkSmall2008}. Akhmedov and Park
obtained an exotic $\CP^2\#3\CPb{}^2$ by summing $Y_K$ with the
twice-blown-up trefoil product along a genus-two
surface~\cite[Sections~3 and~5]{APSmall2008}. The boundary map
identifies fiber generators with section generators, and the resulting
relations imply simple connectivity.

The $3+1$ model arises from Akhmedov's elliptic quotient of
$M_K\times S^1$ for the trefoil and
figure-eight~\cite[Theorem~1.1]{AkBraids}. The zero section and the orbit
of
the three nonzero two-torsion points give a section and a
connected degree-three multisection in $T^2\times S^2$. The exterior
of the union is the manifold $M_\beta$ of Section~\ref{sec:31-torus}
for the corresponding braid. In the original fiber-section sum, the
deck action is free on the section boundary and has fixed circles on
the fiber boundary. Hence an equivariant gluing is
impossible~\cite[Theorem~1.2]{AkBraids}. The gluing maps in
Section~\ref{sec:31-torus} are specified in terms of peripheral bases
of the quotient exteriors.

In~\cite[Section~3]{APOdd2010}, Akhmedov and Park used the product of
a closed two-strand half-twist with a circle in $T^4$ to construct a
square-zero genus-two surface in $T^4\#\CPb{}^2$. In the $2+1+1$
construction the disk supporting the half-twist lies in the sphere
fiber, and two points outside the disk determine sections. More
generally, the product of a connected closed braid in $S^1\times D^2$
with a circle is a torus in $T^2\times D^2$, as in the constructions
of Fintushel and Stern~\cite{FSFixedClass,FSTori}.
For related constructions involving peripheral markings of braided
multisections, see~\cite{AkBraidedRational,AkBraids,AkStein}.

For the two-strand example in Section~\ref{sec:cp2-braided}, the
monodromy orbits of the four marked points form the partition
\begin{equation}\label{eq:orbit-partition}
               \{p,q\}\sqcup\{y\}\sqcup\{z\}.
\end{equation}
A half-twist exchanging $p$ and $q$ and a commuting pure braid give an
embedded double section $B_2$ and two sections $S_y,S_z$ of
$T^2\times S^2\to T^2$. The complement
\begin{equation}\label{eq:middle-definition-intro}
 M_{2,1,1}=(T^2\times S^2)\setminus
                 \Int\nuu(B_2\sqcup S_y\sqcup S_z)
\end{equation}
has three boundary components diffeomorphic to $T^3$. Let $E_1,E_2$ be
marked torus exteriors in integral homology four-spheres. Suppose that
$\pi_1(E_i)$ is infinite cyclic and generated by the meridian of $E_i$
for $i=1,2$. For orientation-reversing gluing maps $\rho_i$, set
\begin{equation}\label{eq:closed-construction-intro}
 Z_\rho=E_1\cup_{\rho_1} M_{2,1,1}\cup_{\rho_2}E_2
                       \cup_{\rho_0}(T^2\times D^2).
\end{equation}
The cap may be attached to any of the three boundary components. For
the partition $\{p,q,r\}\sqcup\{z\}$, the two torus exteriors are
attached to the two boundary components.

In both cases the absolute intersection form on each piece is
zero. The following vanishing theorem applies to any number of
pieces. For a decomposition of $X$ along a union $Y$ of three-tori,
the inclusion $H_2(Y;\Q)\to H_2(X;\Q)$ is dual, under the intersection
pairings, to the map $H_2(X;\Q)\to H_1(Y;\Q)$ given by intersection
with $Y$.

\begin{samepage}
\begin{theorem}\label{thm:sw-intro}
Let $X$ be a connected closed oriented smooth four-manifold with
$b_1(X)=0$ and $b^+(X)>0$. Suppose that $X$ splits along three-tori
into pieces with zero absolute intersection forms. Then
$\sigma(X)=0$ and the gluing three-tori carry a maximal
isotropic subspace of $H_2(X;\Q)$ spanned by classes of
embedded square-zero tori. The Seiberg-Witten invariants of $X$ vanish
for $b^+(X)>1$. For $b^+(X)=1$ the Seiberg-Witten invariants vanish in
the small chamber. In the other chamber, the absolute value of the
invariant with the corresponding point insertions is one for every
$\Spin^c$ structure of nonnegative expected dimension.
\end{theorem}
\end{samepage}

In rank two the gluing three-tori contain a homologically
essential square-zero torus. By Corollary~\ref{cor:rank-two-symplectic},
an exotic smoothing of $S^2\times S^2$ or $\CP^2\#\CPb{}^2$
with such a splitting admits no symplectic form in either
orientation.

For both orbit partitions,
Theorem~\ref{thm:sw-intro} implies vanishing for the simply connected
closures obtained from torus exteriors in homology four-spheres.
When the double section in the coordinate
model is capped meridionally, simple connectivity is equivalent to
primitivity of the cross product of the two meridian rows.
The gluings realize both rank-two forms in each construction.
With parity-adapted markings and outer meridional fillings
diffeomorphic to $S^4$, both families in
Propositions~\ref{prop:31-stable} and~\ref{prop:211-stable}
become standard after one $S^2\times S^2$ stabilization.
In~\cite[Theorem~2 and Corollary~3.2]{APCircle}, Akhmedov and Park
recovered a homotopy-sphere summand by surgery on a marked fiber of
either $S^2$-bundle over $S^2$ and compared stabilizations of knot-bar
homotopy spheres by framed circle surgery.

For the comparison with a direct torus filling, let $E$ be a compact
connected oriented smooth four-manifold with $\partial E=T^3$ and
$\pi_1(E)\cong\Z$. Fix a basis $(m,\lambda_1,\lambda_2)$ of
$H_1(\partial E;\Z)$ such that $m$ represents a generator of
$\pi_1(E)$ and $\lambda_1,\lambda_2$ are nullhomotopic in $E$.
For $r\in\Z$, denote by $X_r=E(m+r\lambda_1)$ the result of
attaching $T^2\times D^2$ with meridian $m+r\lambda_1$.
For a knot $K\subset S^3$ with meridian $p$ and preferred
longitude $L$, replace the torus cap by
$S^1_v\times(S^3\setminus\Int\nuu K)$ using the gluing map
\[
           (L,p,v)\longmapsto(m+r\lambda_1,\lambda_1,\pm\lambda_2).
\]
The sign is chosen to reverse the boundary orientation. Denote
the resulting manifold by $Y_r(K)$. The gluing agrees with the
boundary identification for $Y_K$ with normal slope $m+r\lambda_1$.

\begin{theorem}\label{thm:twist-rank-two}
Suppose $b^+(X_r)>0$. For every knot $K\subset S^3$, the
four-manifolds $X_r$ and $Y_r(K)$ are simply connected and
orientation-preservingly homeomorphic. The inclusions of $E$
identify the integral intersection lattices. Corresponding
$\Spin^c$ structures of nonnegative expected dimension have equal
absolute Seiberg-Witten point evaluations. For $b^+=1$ the
evaluations are taken in corresponding chambers. In particular,
the small chambers correspond for classes of positive square.
\end{theorem}

The proof in Subsection~\ref{subsec:twist-rank-two} compares knots
related by a crossing change. The zero-slope term in the surgery
formula vanishes because the corresponding filling admits an admissible
separating $T^3$ cut. The surgery torus is nullhomologous, as in rim
surgery~\cite{FSRim} and in the description of a branched cover
homeomorphic to $S^2\times S^2$
in~\cite[Proposition~8.3]{JuhaszPowell}. For the Alexander polynomial
formula for knot surgery on homologically essential tori, see Fintushel
and Stern~\cite{FSKnots}.

Let $\beta$ be a $d$-strand disk braid with knot closure, $d\geq2$.
Adjoin a fixed point outside the disk. Denote the axis meridian by
$u$ and the normal meridian of the section by $z$. Fix the gluing
map $(L,p,v)\mapsto(m,\lambda_1,\pm\lambda_2)$ at the multisection.
By Proposition~\ref{prop:full-twist-cap}, filling the section
boundary along $u+kz$ gives $Y_{-d^2k}(J_k)$, where $J_k$ is the
closure of $\beta$ after $k$ full twists. For the three-strand
braid of $5_2$ the direct filling slope is $m-9k\lambda_1$.

\smallskip
\noindent\emph{The complex projective plane.}
Suppose $X_0=E(m)$ is orientation-preservingly homeomorphic to
$\CP^2$. Choose a generator $h$ of $H^2(X_0;\Z)$ and let
$\mathfrak s$ be the $\Spin^c$ structure with first Chern class $3h$.
Write $A$ for its signed small-chamber count and $D$ for the
signed sum over extensions of $\mathfrak s|_E$ to $E(\lambda_1)$.
The longitude filling has $b^+=2$, so $D$ is independent of the
chamber. By~\eqref{eq:cp2-fulltwist}, with $h$ transported by the
lattice identification of Theorem~\ref{thm:twist-rank-two},
\[
 \bigl|\SW^{\mathrm{small}}_{Y_{-d^2k}(J_k)}(3h)\bigr|
       = |A-d^2kD|.
\]
The classes $\pm3h$ are the only classes of expected dimension
zero and have equal absolute counts. Thus the displayed value is
an invariant of the closed manifold without any marking.

For example, start with the braid $(\sigma_1\sigma_2)^4$.
After $k$ full twists the knot is $T(3,3k+4)$ and the count is
$|A-9kD|$. If $D\ne0$, these values increase strictly and exceed
one for all sufficiently large $k$. Proposition~\ref{prop:cp2-nontwist-count}
then rules out a symplectic form in either orientation.
The explicit exteriors in Subsections~\ref{subsec:cp2-standard}
and~\ref{subsec:cp2-nontwist}
contain a smooth sphere of square $+1$. The sphere survives both
the meridian and longitude fillings, forcing $A=D=0$ as shown in
Subsection~\ref{subsec:cp2-full-twists}. The construction therefore
requires a different exterior.

\smallskip
\noindent\emph{The rank-two case.}
For each conjugate pair of characteristic classes of square
eight on $X_0$, choose a representative $c_i$. Let $\mathfrak s_i$
be the $\Spin^c$ structure on $X_0$ with first Chern class $c_i$.
Denote by $D_i$ the signed sum of the Seiberg-Witten invariants
over all extensions of $\mathfrak s_i|_E$ to the longitude
filling $E(\lambda_1)$, with homology orientations as in~\cite{MMS}.

\begin{theorem}\label{thm:rank-two-braids}
Suppose $b_2(X_0)=2$, $\sigma(X_0)=0$ and $D_i\ne0$ for some $i$.
Fix a $d$-strand braid $\beta$ with knot closure, $d\geq2$, and
the gluing map at the multisection as above.
\begin{enumerate}[label=\textup{(\roman*)},leftmargin=*,itemsep=2pt]
\item For all but at most one $k\in\Z$, the section filling along
$u+kz$ gives an exotic smoothing of $S^2\times S^2$ or
$\CP^2\#\CPb{}^2$ according to the parity of the intersection
form of $X_0$. The resulting smoothing admits no symplectic form
inducing the construction orientation.
\item For all sufficiently large positive integers $k$, the
manifolds $Y_{-d^2k}(J_k)$ are pairwise nondiffeomorphic as
oriented four-manifolds.
\item If $X_0$ admits a symplectic form inducing the construction
orientation, then \textup{(i)} holds for every $k\ne0$ and
\textup{(ii)} holds for all $k\geq1$.
\end{enumerate}
\end{theorem}

For direct fillings, Fintushel, Park and Stern~\cite[Theorem~1 and
proof]{FPS} used a nonzero sum over extensions to distinguish
infinitely many smooth structures. Theorem~\ref{thm:twist-rank-two}
allows the knot to vary with the filling slope. If $A_i$ is the
signed small-chamber count for $c_i$ on $X_0$, the corresponding
absolute count on $Y_{-d^2k}(J_k)$ is
\[
                         |A_i-d^2kD_i|
\]
by Corollary~\ref{cor:rank-two-twist-criterion}. For a symplectic
four-manifold homeomorphic to either $S^2$-bundle over $S^2$, every
absolute small-chamber count of square eight is at most one.
The proof of Theorem~\ref{thm:rank-two-braids} in
Subsection~\ref{subsec:rank-two-counts} applies the bound in both
parities.

Corollary~\ref{cor:lagrangian-braids} gives a geometric condition
for the nonvanishing of $D_i$ for some $i$. Suppose $m$ is a
Luttinger filling slope and $\ell=\lambda_1+qm$ is the Lagrangian
push-off of a primitive curve on the torus, with $q\geq1$.
Under the hypotheses of the corollary,
\[
       D_i=-qA_i\quad\text{for every }i,\qquad
       \max_i |A_i-d^2kD_i|=|1+qd^2k|.
\]
Table~\ref{tab:rank-two-comparison} compares the section fillings
with the surgeries on the fixed torus in Kronheimer's symplectic
homotopy $S^2\times S^2$~\cite{KronheimerFixedTorus} and the
surgeries on Szab\'o's exotic symplectic
$\CP^2\#\CPb{}^2$~\cite{SzaboOdd}.

Varying a torus filling with the other gluing maps fixed also
occurs in the Akhmedov-Park construction of smooth structures on
$\CP^2\#2\CPb{}^2$~\cite[Section~9]{APOdd2010}. Akhmedov
discusses varying the knot through nonfibered genus-one twist
knots in the cohomology $S^2\times S^2$
construction~\cite[Section~4.1.3]{AkCohomology}. At fixed $r$, the pairs
$(Y_r(K),E)$ within each knot family of
Subsection~\ref{subsec:higher-twist-rank-two} are pairwise
nonhomeomorphic, although the absolute point evaluations agree.
For a nontrivial knot $K$, Proposition~\ref{prop:marked-transfer}
distinguishes the pairs $(Y_r(K),E)$ and $(X_r,E)$. Whether the
unmarked manifolds $Y_r(K)$ and $X_r$ are diffeomorphic remains
open in general.

Section~\ref{sec:pants-stein-doubles} constructs doubles of Stein
domains arising from bundles over a pair of pants.
Section~\ref{sec:open} studies the two fillings of the Alp\"oge-Claude
exterior and identifies the quotient of a closure by the involution
exchanging its two copies of the exterior.

Section~\ref{sec:cp2-braided} realizes the two knot bars of the homotopy
four-spheres $X_i$ in~\cite{APCircle} by capped braids. By
Proposition~\ref{prop:cp2-bar}, $P_i=\CP^2\#(-X_i)$ and $\CP^2$
have the same absolute Seiberg-Witten counts in both chambers.
Assuming the closed skein lasagna module calculation for $X_i$
in~\cite{OpenAIKhovanov}, $P_i$ is exotic by~\cite[Theorem~1]{APCircle}.
Hamilton's result~\cite[Proposition~3.4]{Hamilton} applied to the
projective line $H$ rules out symplectic forms on $P_i$, and
$b^+(-P_i)=0$ rules them out on $-P_i$. Blowing down $H$ recovers
$-X_i$. Thus if the $X_i$ are pairwise nondiffeomorphic as oriented
manifolds, so are the pairs $(P_i,H)$. Whether the unmarked $P_i$
are pairwise nondiffeomorphic remains open.

\section{Braids, torus exteriors, and markings}
\label{sec:preliminaries}

\subsection{Braid conventions}

Let $D\subset S^2$ be a disk containing the marked points $p,q,y$ in
the indicated order, and let $z$ lie outside $D$. In the braid group
$B_3=B_3(D;\{p,q,y\})$~\cite{Birman}, let $\sigma_1$ and $\sigma_2$
denote the positive half-twists exchanging $p,q$ and $q,y$,
respectively. Products act from right to left. Set
\[
 A_{12}=\sigma_1^2,\qquad
 A_{13}=\sigma_2\sigma_1^2\sigma_2^{-1},\qquad
 A_{23}=\sigma_2^2.
\]
The full twist in $B_3$ is
\begin{equation}\label{eq:full-twist}
 \Delta^2=A_{12}A_{13}A_{23}=(\sigma_1\sigma_2)^3.
\end{equation}

Use the same letters for the marked points and the corresponding fiber
meridians, based outside $D$. Choose the meridians so that
\begin{equation}\label{eq:fiber-product}
                         pqyz=1.
\end{equation}
The Artin action is given by
\begin{equation}\label{eq:artin-action}
 \alpha(p)=pqp^{-1},\qquad \alpha(q)=p,\qquad
 \alpha(y)=y,\qquad \alpha(z)=z,
\end{equation}
where $\alpha=\sigma_1$. In the $2+1+1$ model, conjugation
by the positive base loop gives the Artin action. The
geometric return map induces the inverse action. The convention for
closed disk braids is the geometric action with the preferred
longitude of the braid axis.

\begin{lemma}\label{lem:centralizer}
The centralizer of $\alpha$ in $B_3$ is
\[
                     C_{B_3}(\alpha)=\langle\alpha,\Delta^2\rangle.
\]
The pure elements of $C_{B_3}(\alpha)$ are precisely
\begin{equation}\label{eq:beta-family}
                   \beta_{m,n}=\alpha^{2m}\Delta^{2n},
                   \qquad m,n\in\Z.
\end{equation}
\end{lemma}

\begin{proof}
The quotient $B_3/\langle\Delta^2\rangle$ is isomorphic to
$\operatorname{PSL}(2,\Z)$. After conjugation, the image of $\alpha$
is the translation $x\mapsto x+1$. Every element commuting with the
translation fixes $\infty$. The stabilizer of $\infty$ in
$\operatorname{PSL}(2,\Z)$ is generated by $x\mapsto x+1$. Hence
$C_{B_3}(\alpha)=\langle\alpha,\Delta^2\rangle$.
Since the permutation of $\alpha$ is the
transposition $(p\ q)$ and $\Delta^2$ is pure, the element
$\alpha^a\Delta^{2b}$ is pure exactly when $a$ is even.
\end{proof}

\subsection{\texorpdfstring{$\Z$}{Z}-torus exteriors}

Let $T$ be a smoothly embedded oriented torus in an oriented integral
homology four-sphere $X$. The normal bundle of $T$ is trivial. For the
terminology $\Z$-torus, see~\cite{JuhaszPowell}. Set
\[
                         E_T=X\setminus\Int\nuu T.
\]

\begin{definition}\label{def:z-exterior}
A marked $\Z$-torus exterior is a torus exterior $E_T$ together with
a boundary basis
\[
                  (m,\lambda_1,\lambda_2)
\]
such that $m$ is a positive normal meridian and $\lambda_1,\lambda_2$
are zero-linking longitudes projecting to an oriented basis of
$H_1(T;\Z)$. The group and the inclusion homomorphism are required to
satisfy
\[
 \pi_1(E_T)=\langle e\rangle\cong\Z,\qquad
 m\longmapsto e,\qquad \lambda_1,\lambda_2\longmapsto1.
\]
\end{definition}

For any zero-linking longitude $\lambda$, the image of $\lambda+km$ in
$\pi_1(E_T)$ is $e^k$.

\begin{lemma}\label{lem:exterior-homology}
For a $\Z$-torus exterior $E_T$,
\[
 H_1(E_T;\Z)\cong\Z,\qquad
 H_2(E_T;\Z)\cong\Z^2,\qquad
 \chi(E_T)=2,\qquad \sigma(E_T)=0.
\]
The two zero-linking longitudes are trivial in $\pi_1(E_T)$.
\end{lemma}

\begin{proof}
Alexander duality gives the homology groups and the Euler
characteristic. By Novikov additivity,
$\sigma(E_T)=\sigma(X)-\sigma(T^2\times D^2)=0$. Since $\pi_1(E_T)$ is
infinite cyclic, the abelianization map $\pi_1(E_T)\to H_1(E_T;\Z)$ is
an isomorphism. The zero-linking longitudes belong to the kernel of
$H_1(\partial E_T)\to H_1(E_T)$ and hence represent the identity in
$\pi_1(E_T)$.
\end{proof}

\subsection{Orientation convention}

The product-coordinate basis on the boundary of a torus neighborhood is
ordered as
\[
                    (m,\lambda_1,\lambda_2).
\]
The columns of a gluing matrix give the images of the source basis
vectors in the target basis. The boundary orientation of a torus
exterior is opposite to the product orientation, whereas the boundary
orientation of $T^2\times D^2$ agrees with the product orientation. In
product coordinates an orientation-reversing gluing therefore has
determinant $-1$ between two exterior boundaries and $+1$ from an
exterior boundary to $\partial(T^2\times D^2)$.

\subsection{Spin markings}

The spin structure induced by the translation-invariant framing of
$\R^3/\Z^3$ serves as the affine origin. The reference spin structure
restricts to the nonbounding spin structure on each product-framed
coordinate circle and is invariant under linear torus
maps~\cite[p.~916]{MMS}. In an ordered basis the difference from
the reference spin structure is represented by a vector in $(\Z/2)^3$.
If $A$
is a boundary matrix and
$\epsilon_{\mathrm{source}},\epsilon_{\mathrm{target}}
\in(\Z/2)^3$ are the resulting vectors, the compatibility condition is
\begin{equation}\label{eq:spin-matrix}
 A^T\epsilon_{\mathrm{target}}
 =\epsilon_{\mathrm{source}}\pmod2.
\end{equation}
Changing the spin structure on a manifold $M$ by a class in
$H^1(M;\Z/2)$ changes the boundary vector by the restriction of the
class to $\partial M$.

\begin{definition}\label{def:parity-adapted}
A marked $\Z$-torus exterior is \emph{parity-adapted} if, for the
chosen longitude basis, the two spin structures on the exterior
restrict to the boundary vectors
\begin{equation}\label{eq:adapted-spin-vectors}
                         (x,0,1),\qquad x\in\Z/2,
\end{equation}
in the basis $(m,\lambda_1,\lambda_2)$.
\end{definition}

The exterior of the standard unknotted torus in $S^4$ admits a
parity-adapted marking. The meridian generates the exterior group.
Since the torus bounds a standard solid torus, the induced tangent
spin structure is even. An appropriate choice of longitude basis gives
the vector $(0,1)$.
Since the image of
$H^1(E_T;\Z/2)\to H^1(\partial E_T;\Z/2)$ is generated by the class
dual to $m$, the two extending boundary vectors are exactly
\eqref{eq:adapted-spin-vectors}. The framing conventions agree with
the conventions in~\cite{GompfStipsicz}.

\subsection{Circle surgery and torus fillings}
\label{subsec:circle-surgery}

For a primitive slope $\gamma$ on $\partial E$, write $E(\gamma)$
for the torus filling with meridian $\gamma$. The oriented
diffeomorphism type of $E(\gamma)$ depends only on the unoriented
slope
$\{\pm\gamma\}$, since a self-diffeomorphism of the boundary
of $T^2\times D^2$ preserving the meridian up to sign extends
over the cap~\cite[Section~1]{MMS}.

Propositions~\ref{prop:31-stable} and~\ref{prop:211-stable} use circle
surgery on a longitude filling. Changing the filling slope identifies
the resulting four-manifold with the result of circle surgery on $S^4$.

Suppose $(c,d,b)$ is a basis on a boundary three-torus of $E$.
Attach
\begin{equation}\label{eq:two-slope-trace}
 S^1_b\times D^2_c\times D^2_d
\end{equation}
to $E(c)\times[0,1]$ along the cap
$S^1_b\times D^2_c\times\partial D^2_d$ at the upper end.
The other face $S^1_b\times\partial D^2_c\times D^2_d$ has meridian
$d$. Hence the outgoing boundary is $E(d)$.
The common corner carries the original boundary coordinates.
The attachment is the product of $S^1_b$ with an ordinary
four-dimensional two-handle. Using one zero-handle and one
one-handle on $S^1_b$ gives a five-dimensional two-handle
followed by a three-handle. Reversing the trace exchanges
the indices, so the intermediate level is obtained by framed
circle surgery from either end. In the $c$-cap the attaching circle is
the $d$-circle.

The disk $D^2_c$ and the $b$ direction give the product framing of the
$d$-circle. In this framing, spin values $1$ and $0$ mean bounding and
nonbounding, respectively. A spin structure extends across the
two-handle exactly when the attaching circle has value $1$.

If the incoming end is a homotopy four-sphere $\Sigma$, the attaching
circle is nullhomotopic. Circle surgery therefore gives $\Sigma\#B$ for
one of the two oriented $S^2$-bundles $B$ over $S^2$~\cite[Sections~5.2
and~5.7]{GompfStipsicz}. For spin value $1$ the two-handle trace is
spin and $B$ is even. For value $0$ the second Stiefel-Whitney class of
the trace is nonzero. Its restriction to the intermediate level is
nonzero as well, since the dual handle has index three. Thus $B$ is
odd.

\begin{lemma}\label{lem:two-framed-meridian-surgeries}
Let $E$ be a marked $\Z$-torus exterior with $E(m)\cong S^4$,
and let $a$ be a primitive zero-linking longitude.
Product-framed circle surgery on the $m$-core of the cap in $E(a)$
gives a standard $S^2$-bundle over $S^2$. For a parity-adapted
marking with $a=\lambda_2$, the resulting manifold is $S^2\times S^2$.
\end{lemma}

\begin{proof}
Complete $a$ to a longitude basis $(a,b)$. The disk $D^2_a$ and
the $b$ direction frame the $m$-core. By~\eqref{eq:two-slope-trace},
the same intermediate level results from surgery on the $a$-core
in $E(m)\cong S^4$. Since the $a$-core is isotopic to the standard
circle in $S^4$, the result is a standard $S^2$-bundle over $S^2$.

For $a=\lambda_2$, the boundary vector $(1,0,1)$ of a parity-adapted
marking gives value $1$ on both $a$ and $m$. The corresponding spin
structure extends over the $a$-cap and the product-framed surgery
trace. Hence the resulting bundle is $S^2\times S^2$.
\end{proof}

\section{Commuting \texorpdfstring{$2+1+1$}{2+1+1} braided tori}
\label{sec:commuting-models}

\subsection{The coordinate model}

Write $T^2=S^1_s\times S^1_t$ and
$S^2=\C\cup\{\infty\}$. Choose $0<\varepsilon<1/4$ and set
\begin{equation}\label{eq:explicit-double-section}
 B_2=\{(s,t,\zeta)\in T^2\times S^2:
                 \zeta^2=\varepsilon^2\overline{s}\}.
\end{equation}
Choose two distinct constants $y_0,z_0$ outside the disk
$|\zeta|\le2\varepsilon$, and set
\begin{equation}\label{eq:constant-sections}
 S_y=T^2\times\{y_0\},\qquad
 S_z=T^2\times\{z_0\}.
\end{equation}

\begin{proposition}\label{prop:coordinate-model}
The surface $B_2$ is a connected embedded torus and projects to
$T^2$ as an unbranched double cover. The three tori
$B_2,S_y,S_z$ are pairwise disjoint and have trivial normal bundles.
The complement $M_{2,1,1}$ in~\eqref{eq:middle-definition-intro} is
a $\Sigma_{0,4}$-bundle over $T^2$ with conjugation actions
\[
                    \rho(u)=\sigma_1,\qquad \rho(v)=1,
\]
where $u,v$ are the $s$- and $t$-directions of the base.
\end{proposition}

\begin{proof}
The parametrization
\[
 S^1_r\times S^1_t\longrightarrow B_2,\qquad
 (r,t)\longmapsto(r^{-2},t,\varepsilon r)
\]
is an embedding. Projection to the base exhibits $B_2$ as a connected
double cover. Orient $B_2$ by pullback from the base. A positive
circuit in the $s$ direction exchanges the two roots by a clockwise
half-twist. Hence conjugation by $u$ induces $\alpha$. The
$t$-monodromy is trivial. The function
$\zeta^2-\varepsilon^2\overline{s}$ trivializes the normal bundle
since the derivative in the fiber direction is $2\zeta\ne0$ along
$B_2$. The normal bundles of the constant sections have product
trivializations. Removing disjoint disk neighborhoods of the four
marked points in each fiber gives a $\Sigma_{0,4}$-bundle.
\end{proof}

\begin{figure}[t]
\centering
\begin{tikzpicture}[scale=1.0,>=Latex]
  \draw[thick] (0,0) circle (2.0);
  \fill[blue!70!black] (-0.75,0) circle (2.5pt);
  \fill[blue!70!black] (0.75,0) circle (2.5pt);
  \fill[red!75!black] (0,1.15) circle (2.5pt);
  \fill[black] (0,-1.35) circle (2.5pt);
  \node[below] at (-0.75,-0.05) {$p$};
  \node[below] at (0.75,-0.05) {$q$};
  \node[right] at (0,1.15) {$y$};
  \node[right] at (0,-1.35) {$z$};
  \draw[blue!70!black,thick,->] (-0.7,0.15)
      .. controls (-0.2,0.8) and (0.2,0.8) .. (0.7,0.15);
  \draw[blue!70!black,thick,->] (0.7,-0.15)
      .. controls (0.2,-0.8) and (-0.2,-0.8) .. (-0.7,-0.15);
  \node[anchor=west] at (2.25,0.65) {$\{p,q\}$: one double section $B_2$};
  \node[anchor=west] at (2.25,0.05) {$\{y\}$: one section $S_y$};
  \node[anchor=west] at (2.25,-0.55) {$\{z\}$: one section $S_z$};
\end{tikzpicture}
\caption{The $2+1+1$ point-orbit pattern.  The $u$-monodromy
exchanges $p,q$ and fixes $y,z$.}
\label{fig:orbit-pattern}
\end{figure}
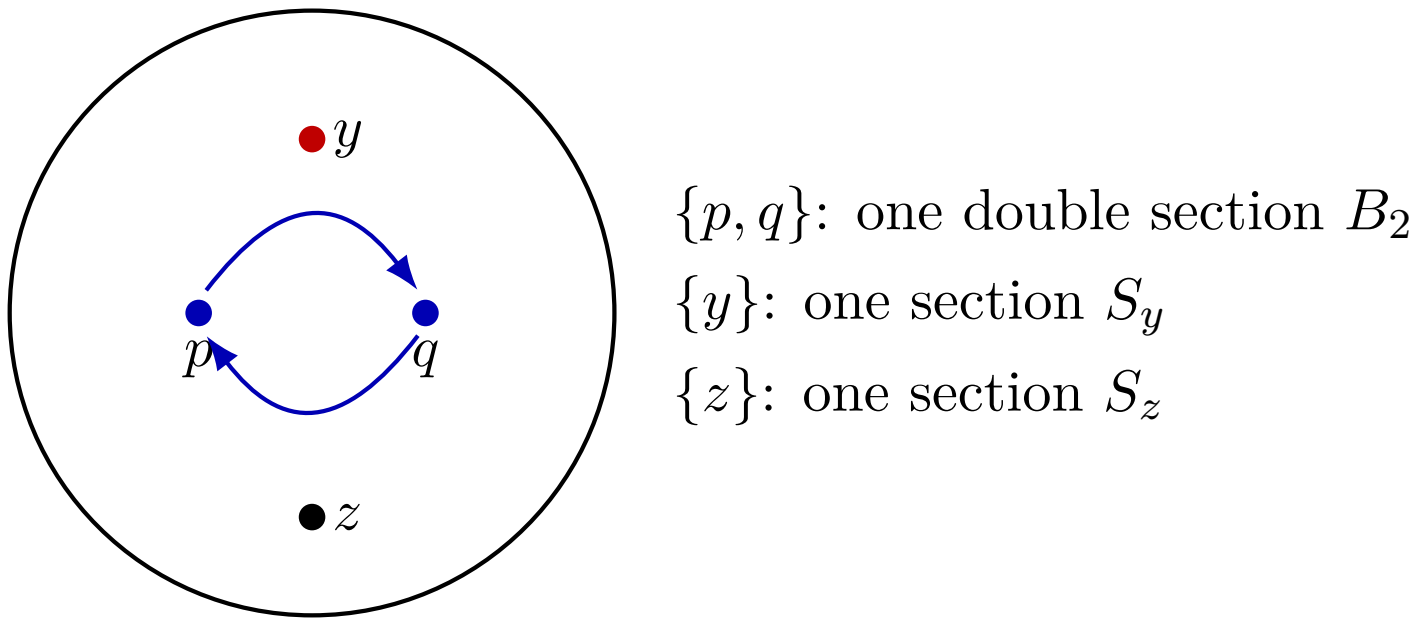

\subsection{Commuting pure monodromies}

The orbit partition is $2+1+1$ for any pure second monodromy commuting
with $\alpha$. For $m,n\in\Z$, set
\begin{equation}\label{eq:general-rho}
 \rho_{m,n}(u)=\alpha,\qquad
 \rho_{m,n}(v)=\beta_{m,n}=\alpha^{2m}\Delta^{2n}.
\end{equation}
By Lemma~\ref{lem:centralizer}, the representations
in~\eqref{eq:general-rho} exhaust the possibilities for first
monodromy $\alpha$ and pure second monodromy supported in $D$.

\begin{proposition}\label{prop:general-model}
Every representation~\eqref{eq:general-rho} is realized by three
disjoint square-zero tori
\[
 B_2\sqcup S_y\sqcup S_z\subset T^2\times S^2
\]
with degree pattern $2+1+1$. The exterior of the union is a
$\Sigma_{0,4}$-bundle over $T^2$ with three $T^3$ boundary
components.
\end{proposition}

\begin{proof}
For the realization of commuting braids in $T^2\times D$,
see Nakamura~\cite[Lemma~2.8]{Nakamura}. Choose geometric return maps
representing $\alpha^{-1}$ and $\beta_{m,n}^{-1}$. The half-twist is
supported near an arc joining
$p,q$, and the twists corresponding to $\alpha^2$ and $\Delta^2$
can be supported in nested annuli. The representatives commute
and are the identity near $\partial D$.
The associated $D$-bundle over $T^2$ is trivial because
$\Diff^+(D,\partial D)$ is contractible by Smale's
theorem~\cite{Smale}. Extending by the fixed
complementary disk gives the product $T^2\times S^2$. The orbit of
$p,q$ gives the connected double section and the pure second
monodromy fixes the singleton labels. In $T^2\times D$ the
tori $B_2$ and $S_y$ represent twice the base class and the
base class, respectively. The torus $S_z$ is a constant
section in the complementary disk. Hence all three tori have
self-intersection zero.
\end{proof}

Write $M_{m,n}$ for the exterior of the three tori, so that
$M_{0,0}=M_{2,1,1}$. All these exteriors are diffeomorphic as unmarked
manifolds. Indeed, replacing $v$ by $v-2mu$ changes the second
monodromy to $\alpha^{-2m}\beta_{m,n}=\Delta^{2n}$. With $z$ at
infinity, a fiberwise rotation of the affine plane through $n$ full
turns along the second base circle cancels the geometric return braid
$\Delta^{-2n}$. The resulting configuration map and the coordinate
model induce the same braid representation. Since the disk
configuration space is aspherical, the maps are homotopic. Such a
homotopy gives an isotopy of the braided tori~\cite{Birman}.

\subsection{Peripheral groups}
\label{sec:group}

In the coordinate model, a fixed point outside the braid
support gives a section of the complement and splits the
extension of fundamental groups.

\begin{proposition}\label{prop:middle-group}
The group of the coordinate complement has the presentation
\begin{align}
 \pi_1(M_{2,1,1})=\langle p,q,y,z,u,v\mid
 &pqyz=1,\ [u,v]=1,\nonumber\\
 &upu^{-1}=pqp^{-1},\quad uqu^{-1}=p,\nonumber\\
 &[u,y]=[u,z]=1,\quad
 [v,p]=[v,q]=[v,y]=[v,z]=1\rangle .
 \label{eq:middle-group}
\end{align}
A choice of normal framings gives the peripheral bases
\begin{equation}\label{eq:peripheral-bases-clean}
 \begin{aligned}
  T_2&:\quad \bigl(p,(pq)^{-1}u^2,v\bigr),\\
  T_y&:\quad (y,u,v),\\
  T_z&:\quad (z,u,v).
 \end{aligned}
\end{equation}
In each triple the first element is the normal meridian and the last
two are tangent longitudes.
\end{proposition}

\begin{proof}
The presentation follows from the semidirect product
$\pi_1(\Sigma_{0,4})\rtimes\Z^2$ and
\eqref{eq:artin-action}. The monodromy is trivial near $y,z$, so
$u,v$ are product longitudes at the singleton ends. At the double
section the covering subgroup is generated by $u^2,v$, and
\eqref{eq:artin-action} gives
\[
 \alpha^2(p)=(pq)p(pq)^{-1}.
\]
Consequently $(pq)^{-1}u^2$ commutes with $p$ and $v$, and $v$
commutes with $p$. Every peripheral lift of $u^2$ centralizes $p$.
Since the centralizer of $p$ in the free fiber group is $\langle
p\rangle$, any two lifts centralizing $p$ differ by a power of $p$. A
change of normal framing realizes the corresponding meridional
adjustment. The same argument applies to the lift of $v$.
\end{proof}

For $\beta_{m,n}$, the boundary lifts of base loops can
differ from the chosen lifts in the bundle group by words
in the fiber group.

\begin{lemma}\label{lem:corrected-lifts}
For every model in Proposition~\ref{prop:general-model}, each tangent
loop on $T_2,T_y,T_z$ has a representative of the form
$c^{-1}u^a v^b$, where $c$ is a word in $p,q,y,z$. Each representative
commutes with the corresponding normal meridian. If the four fiber
meridians represent the identity in a quotient of
$\pi_1(M_{m,n})$, then $c^{-1}u^a v^b$ and $u^a v^b$ have the same image
in the quotient.
\end{lemma}

\begin{proof}
A tangent loop projects to a word $u^av^b$ in the covering
subgroup. The return path in the punctured fiber determines $c^{-1}$.
The tangent loop commutes with the normal meridian since the peripheral
group is abelian. The relations $p=q=y=z=1$ imply $c=1$.
\end{proof}

\section{Gluings along three-tori}
\label{sec:closures}

First consider all three choices of the capped boundary component. When
the cap is attached meridionally at $T_2$, the meridian rows of the two
exterior gluing matrices determine the fundamental group. For a simply
connected closure the compatibility of the boundary spin structures
then determines the parity of the intersection form.

Let $V=T^2\times D^2$, with boundary basis $(m_V,A,B)$, where
$m_V$ bounds a disk. Let $E_1,E_2$ be marked $\Z$-torus exteriors.
For an ordered peripheral basis $(x_0,x_1,x_2)$ on a boundary
component of $M_{2,1,1}$, define two gluing maps by the matrices
\begin{equation}\label{eq:PQ-matrices}
 P=\begin{pmatrix}0&1&0\\1&0&0\\0&0&1\end{pmatrix},
 \qquad
 Q=\begin{pmatrix}0&0&1\\-1&0&0\\0&1&0\end{pmatrix}.
\end{equation}
Rows are ordered as $(m,\lambda_1,\lambda_2)$ on the target exterior
and columns as $(x_0,x_1,x_2)$ on the source. In the exterior group,
$P$ induces the relations $x_0=x_2=1$ and identifies $x_1$ with the
exterior meridian. Similarly, $Q$ induces $x_0=x_1=1$ and identifies
$x_2$ with the exterior meridian.
Both matrices have determinant $-1$.

The cap map sends the ordered product basis to $(m_V,A,B)$. The
identity matrix has determinant $+1$ in product coordinates, so the
cap map reverses orientation by the convention of
Section~\ref{sec:preliminaries}.

\begin{figure}[t]
\centering
\begin{tikzpicture}[>=Latex,node distance=17mm]
 \node[draw,rounded corners,minimum width=36mm,minimum height=18mm]
   (M) {$M_{2,1,1}$};
 \node[draw,rounded corners,left=of M] (Ey) {$E_y$};
 \node[draw,rounded corners,right=of M] (Ez) {$E_z$};
 \node[draw,rounded corners,below=of M] (V) {$T^2\times D^2$};
 \draw[thick] (Ey)--node[above] {$T_y$} (M);
 \draw[thick] (M)--node[above] {$T_z$} (Ez);
 \draw[thick] (M)--node[right] {$T_2$} (V);
\end{tikzpicture}
\caption{The closure with the cap at $T_2$ and the exteriors
at $T_y$ and $T_z$. Table~\ref{tab:all-cap-choices} gives
the gluings for each cap location.}
\label{fig:closure}
\end{figure}
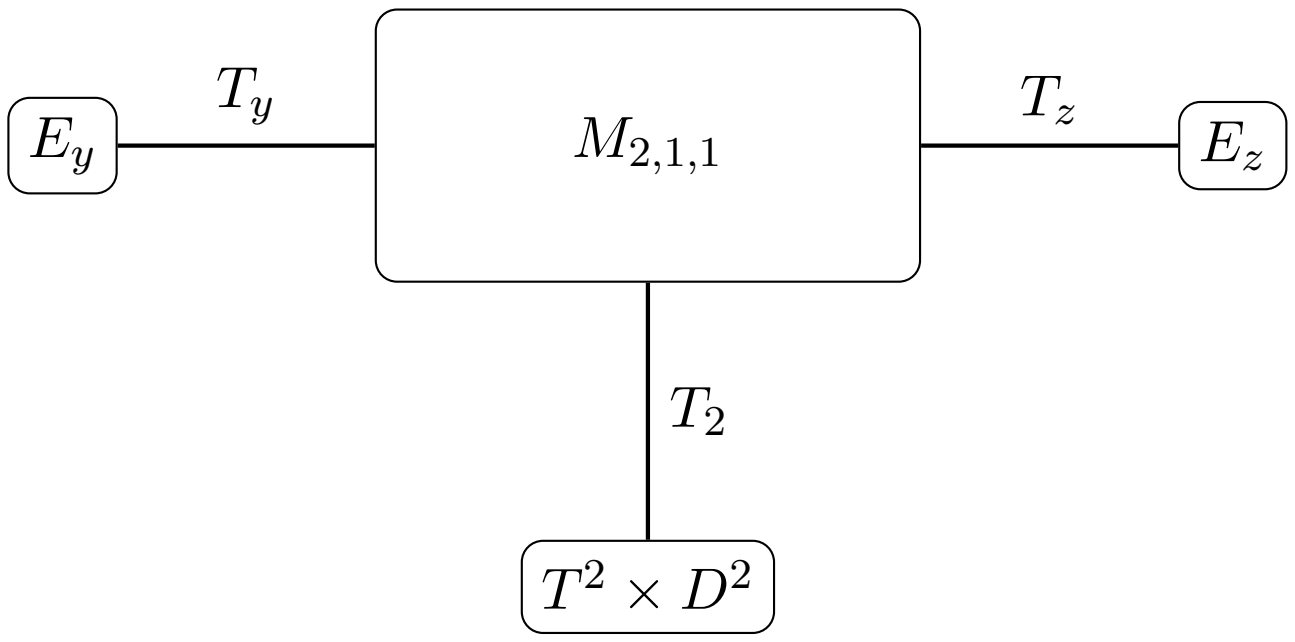

\begin{table}[!ht]
\centering
\begin{tabular}{@{}ccll@{}}
\toprule
Capped end & First exterior & Second exterior & Relations\\
\midrule
$T_2$ & $P$ on $T_y$ & $Q$ on $T_z$
  & $p;\ y,v;\ z,u$\\
$T_y$ & $P$ on $T_2$ & $Q$ on $T_z$
  & $y;\ p,v;\ z,u$\\
$T_z$ & $P$ on $T_2$ & $Q$ on $T_y$
  & $z;\ p,v;\ y,u$\\
\bottomrule
\end{tabular}
\caption{The three choices of cap. The last column lists the elements made trivial by the cap and the first and second exterior gluings, respectively.}
\label{tab:all-cap-choices}
\end{table}

\begin{theorem}\label{thm:all-pi1}
Each row of Table~\ref{tab:all-cap-choices} defines an oriented closed
four-manifold with trivial fundamental group. The conclusion remains
valid for every commuting model in Proposition~\ref{prop:general-model}
after replacing the base loops by the tangent lifts of
Lemma~\ref{lem:corrected-lifts}.
\end{theorem}

\begin{proof}
In every row of Table~\ref{tab:all-cap-choices}, the cap and the two
exterior gluings give $p=y=z=1$. The relation $upu^{-1}=pqp^{-1}$ then
gives $q=1$. By Lemma~\ref{lem:corrected-lifts}, every tangent lift now
represents its projection to the base. Thus the same calculation
applies to all the commuting models.

The map $P$ kills the third basis element, which projects to $v$ on
both $T_2$ and $T_y$. The map $Q$ kills the second basis element, which
projects to $u$ on both $T_y$ and $T_z$. Hence $u=v=1$. The two
exterior meridians are identified with tangent lifts and are therefore
trivial. Since the boundary of the cap surjects onto its fundamental
group, no further generators remain.
\end{proof}

\subsection{The lattice criterion}

Meridional capping of $T_2$ gives $p=q=1$ and $z=y^{-1}$ in the
quotient of $\pi_1(M_{2,1,1})$. Thus
\begin{equation}\label{eq:post-cap-group}
 \pi_1(M_{2,1,1})/\langle\!\langle p\rangle\!\rangle
       \cong\Z^3=\langle y,u,v\rangle.
\end{equation}

An exterior gluing is determined at the group level by
the primitive row recording the exterior meridian coefficient
of the image of each basis element. Let
$\mathbf r=(r_0,r_1,r_2)$ be the row for $T_y$ in the basis
$(y,u,v)$. If the row on $T_z$ is
$(t_0,t_1,t_2)$ in the basis $(z,u,v)$, set
\[
                    \mathbf s=(-t_0,t_1,t_2)
\]
in the global basis $(y,u,v)$.

\begin{proposition}\label{prop:lattice-criterion}
The group of the closed manifold is
\[
 \Z^3/(\ker\mathbf r+\ker\mathbf s).
\]
For $\mathbf r\times\mathbf s=0$ the group is infinite cyclic. For
$\mathbf r\times\mathbf s\ne0$ the group is cyclic of order equal to
the content of $\mathbf r\times\mathbf s$. In particular, the
fundamental group is trivial if and only if $\mathbf r\times\mathbf s$
is primitive.
\end{proposition}

\begin{proof}
The preimages of the two zero-linking longitudes generate the kernel of
each meridian row. Since each row is primitive, the corresponding
boundary group surjects onto the exterior group. Van Kampen's theorem
therefore gives the displayed quotient.

Quotienting first by $\ker\mathbf r$ identifies the group with
$\Z/\mathbf r(\ker\mathbf s)$. Choose an integral basis with $\mathbf
s=(0,0,1)$ and write $\mathbf r=(a,b,c)$ in this basis. Then $\mathbf
r(\ker\mathbf s)=a\Z+b\Z$ and the cross product is $(b,-a,0)$. A
unimodular change of basis preserves the ideal generated by the
$2\times2$ minors of the two rows. Thus the quotient is infinite cyclic
if all minors vanish. Otherwise its order is their greatest common
divisor.
\end{proof}

Each primitive row extends to an integer matrix of determinant
$-1$. The resulting linear diffeomorphisms of $T^3$ realize the
prescribed rows.

\subsection{A two-parameter family}

Take the exterior matrices
\begin{equation}\label{eq:two-parameter-matrices}
 A_y(k)=\begin{pmatrix}k&1&0\\1&0&0\\0&0&1\end{pmatrix},
 \qquad
 A_z(\ell)=\begin{pmatrix}\ell&0&1\\-1&0&0\\0&1&0\end{pmatrix}.
\end{equation}
Both matrices have determinant $-1$. The global meridian rows
$(k,1,0)$ and $(-\ell,0,1)$ have cross product $(1,-k,\ell)$, a
primitive vector for all $k,\ell\in\Z$.

\begin{corollary}\label{cor:two-parameter-pi1}
The closed manifolds $Z_{k,\ell}$ obtained from
\eqref{eq:two-parameter-matrices} are simply connected for all
$k,\ell\in\Z$.
\end{corollary}

Meridional capping restores the neighborhood of the double section,
leaving the product of $T^2$ with the annulus between the two constant
sections. Thus $M_{2,1,1}\cup V$ is a collar on $T^3$ with coordinates
$(c,u,v)$, where $c=y=-z$. The transition matrix
$A_z(\ell)\operatorname{diag}(-1,1,1)A_y(k)^{-1}$ gives
\[
 (m_y,\lambda_{y,1},\lambda_{y,2})\longmapsto
 (\lambda_{z,2},\,\lambda_{z,1}-\ell m_z-k\lambda_{z,2},\,m_z).
\]
For identical marked exteriors, exchanging the two copies
inverts the transition matrix and gives
$Z_{k,\ell}\cong Z_{-\ell,-k}$.

\subsection{Signature and parity}
\label{sec:topology}

\begin{lemma}\label{lem:chi-signature}
Every simply connected closure constructed in
Section~\ref{sec:closures} satisfies
\[
 \chi(Z)=4,\qquad \sigma(Z)=0,\qquad
 H_2(Z;\Z)\cong\Z^2.
\]
\end{lemma}

\begin{proof}
Every $M_{m,n}$ is a $\Sigma_{0,4}$-bundle over $T^2$, so
\[
                         \chi(M_{m,n})=0.
\]
Each $\Z$-torus exterior has Euler characteristic two by
Lemma~\ref{lem:exterior-homology}, and $T^2\times D^2$ has Euler
characteristic zero. All gluing boundaries have Euler characteristic
zero, so $\chi(Z)=4$.

Capping $M_{m,n}$ with the three original torus neighborhoods
recovers $T^2\times S^2$. The neighborhoods have signature zero, so
$\sigma(M_{m,n})=0$. The other pieces also have signature zero.
Novikov additivity gives $\sigma(Z)=0$.

For a closed simply connected four-manifold, $H_1=H_3=0$. The Euler
characteristic calculation gives $b_2=2$. Poincar\'e duality and the
universal coefficient theorem imply that $H_2$ is free and the
intersection pairing is unimodular.
\end{proof}

The two unimodular forms of rank two and signature zero are the
even hyperbolic form
\[
 H=\begin{pmatrix}0&1\\1&0\end{pmatrix}
\]
and the odd form $\langle1\rangle\oplus\langle-1\rangle$.

\subsubsection{Topological classification from spin}

\begin{theorem}\label{thm:even-homeomorphism}
Every spin-compatible simply connected closure constructed above is
homeomorphic to $S^2\times S^2$.
\end{theorem}

\begin{proof}
The even unimodular form of rank two and signature zero is $H$.
Smoothness implies the vanishing of the Kirby-Siebenmann invariant.
The asserted homeomorphism follows from Freedman's classification
theorem~\cite{Freedman}.
\end{proof}

\subsubsection{Parity in the two-parameter family}

Let both exteriors carry parity-adapted markings and cap $T_2$
meridionally. Only the boundary spin vectors of the two exteriors enter
the parity calculation.

\begin{proposition}\label{prop:parameter-parity}
The manifold $Z_{k,\ell}$ is spin if and only if
\begin{equation}\label{eq:parameter-parity}
                         k\equiv\ell\pmod2.
\end{equation}
\end{proposition}

\begin{proof}
Write the extending spin vectors on the two exterior boundaries as
$(x,0,1)$ and $(x',0,1)$ in the bases
$(m,\lambda_1,\lambda_2)$. In the bases $(y,u,v)$ and $(z,u,v)$, respectively, the pullbacks under
the maps in~\eqref{eq:two-parameter-matrices} are
\begin{equation}\label{eq:spin-pullbacks}
 \begin{aligned}
 A_y(k)^T(x,0,1)&=(kx,x,1),\\
 A_z(\ell)^T(x',0,1)&=(\ell x',1,x').
 \end{aligned}
\end{equation}

The capped middle piece is the collar described above. Transport across
the collar sends $y$ to $-z$ and fixes $u,v$. Modulo two the sign
disappears, so a spin structure exists on the closure exactly when the
two vectors in~\eqref{eq:spin-pullbacks} agree. The last two entries
force $x=x'=1$. The first entries then agree exactly when
$k\equiv\ell\pmod2$.
\end{proof}

\begin{corollary}\label{cor:parameter-homeomorphism}
For parity-adapted exterior pieces,
\[
 Z_{k,\ell}\simeqtop
 \begin{cases}
 S^2\times S^2,&k\equiv\ell\pmod2,\\
 \CP^2\#\CPb{}^2,&k\not\equiv\ell\pmod2.
 \end{cases}
\]
\end{corollary}

\begin{proof}
By Corollary~\ref{cor:two-parameter-pi1} and
Lemma~\ref{lem:chi-signature}, $Z_{k,\ell}$ is simply connected and
has a unimodular intersection form of rank two and signature zero. By
Proposition~\ref{prop:parameter-parity}, the form is $H$ for
$k\equiv\ell\pmod2$ and $\langle1\rangle\oplus\langle-1\rangle$
otherwise. The two homeomorphisms follow from Freedman's
theorem~\cite{Freedman}.
\end{proof}

\begin{proposition}\label{prop:one-unknotted}
Assume the two exteriors defining $Z_{k,\ell}$ lie in standard
four-spheres and carry the parity-adapted markings above.
If either outer torus is smoothly unknotted, then
\[
 Z_{k,\ell}\cong
 \begin{cases}
 S^2\times S^2,& k\equiv\ell\pmod2,\\
 \CP^2\#\CPb{}^2,& k\not\equiv\ell\pmod2 .
 \end{cases}
\]
\end{proposition}

\begin{proof}
Use coordinates $(c,u,v)$ with $c=y=-z$ on the collar obtained by
meridional capping of $T_2$. The exterior of the spun unknot has the
presentation
\[
 \bigl((S^1\times D^2)\setminus\Int B^3\bigr)\times S^1
 \ \cup_{S^2\times S^1}\ (S^2\times D^2).
\]
On the outer boundary let $\lambda$ be the meridian of the solid torus
and let $s_0$ denote the spinning direction. Both circles carry the
bounding spin structure in the product framing. Choose
$\lambda_1=s_0+\lambda$ and $\lambda_2=\pm\lambda$, with
the sign giving the orientation of the marking. Any other
oriented parity-adapted marking with the same positive normal
meridian differs by a boundary map extending across the
exterior. In fact, the longitude block in the basis $(\lambda,s_0)$
preserves the spin character $(1,1)$ and hence satisfies the extension
criterion of Montesinos~\cite{Montesinos}. For the description of the
spun exterior, see the proof of~\cite[Theorem~5.2]{Larson}.

Suppose first that the standard exterior is at $T_z$. The
$z$-matrix in~\eqref{eq:two-parameter-matrices} sends $u$
to $\lambda_2$. Replace the $S^2\times D^2$ cap of the spun exterior
by $B^3\times S^1$. The resulting $T^2\times D^2$ has meridian $u$ in
the collar coordinates. Since the $y$-matrix sends $u$ to $m_y$, the
replacement gives the meridional filling $S^4$ of the exterior at
$T_y$. If the standard exterior is at $T_y$, the disk slope is $v$ in
the collar coordinates and the $z$-matrix sends $v$ to $m_z$. In
either case the original manifold is
obtained by framed circle surgery on $S^4$. An embedded
circle in $S^4$ is isotopic to the standard circle by
general position, and the two framings give the two
$S^2$-bundles over $S^2$. Proposition~\ref{prop:parameter-parity}
determines the framing.
\end{proof}

\subsection{The symmetric pure companion}
\label{sec:symmetric}

To extend $A_{23}=\sigma_2^2$ to a pure companion commuting
with $\alpha=\sigma_1$, use the product
\begin{equation}\label{eq:beta-hat}
 \widehat\beta=A_{13}A_{23}=A_{12}^{-1}\Delta^2
                    =\sigma_1^{-2}\Delta^2.
\end{equation}
The representation
\[
                   \rho(u)=\alpha,\qquad
                   \rho(v)=\widehat\beta
\]
gives a $2+1+1$ model over $T^2$ involving the two twists $A_{23}$ and
$A_{13}$.

Set
\begin{equation}\label{eq:dew-words}
                   d=pq,\qquad e=pqy,\qquad w=ed^{-1}.
\end{equation}

\begin{proposition}\label{prop:symmetric-action}
With compatible Artin paths, the action of $\widehat\beta$ is
\[
 p\longmapsto wpw^{-1},\qquad
 q\longmapsto wqw^{-1},\qquad
 y\longmapsto eye^{-1},\qquad z\longmapsto z.
\]
The peripheral bases may be chosen to be
\begin{equation}\label{eq:symmetric-peripherals}
 \begin{aligned}
 T_2&:\quad (p,d^{-1}u^2,w^{-1}v),\\
 T_y&:\quad (y,u,e^{-1}v),\\
 T_z&:\quad (z,u,v).
 \end{aligned}
\end{equation}
\end{proposition}

\begin{proof}
The full twist conjugates $p,q,y$ by $e=pqy$ and fixes $z$. Since
$A_{12}^{-1}$ conjugates $p,q$ by $d^{-1}$ and fixes $y,z$, the product
$\Delta^2 A_{12}^{-1}$ sends $p$ to $ed^{-1}pde^{-1}=wpw^{-1}$ and
similarly for $q$. The indicated tangent lifts centralize the
respective normal meridians and project to bases of the covering
subgroups. A change of framing realizes these lifts as in
Proposition~\ref{prop:middle-group}.
\end{proof}

\begin{theorem}\label{thm:symmetric-closures}
For the model $M_{-1,1}$ with the peripheral bases
\eqref{eq:symmetric-peripherals}, the gluings in
Table~\ref{tab:all-cap-choices} give closures with
\[
                         \pi_1=1,\qquad \chi=4,
                         \qquad \sigma=0.
\]
Every spin closure is homeomorphic to $S^2\times S^2$, and every
nonspin closure is homeomorphic to $\CP^2\#\CPb{}^2$.
\end{theorem}

\begin{proof}
The braid $\widehat\beta$ is $\beta_{-1,1}$. Thus
Theorem~\ref{thm:all-pi1} applies to the lifts
in~\eqref{eq:symmetric-peripherals}. More explicitly, the relations
$p=q=y=z=1$ give $d=e=w=1$, so the tangent lifts reduce to the base
loops used in Table~\ref{tab:all-cap-choices}.
Lemma~\ref{lem:chi-signature} gives the Euler characteristic and
signature. The intersection form is determined by its parity, and
Freedman's theorem~\cite{Freedman} gives the stated homeomorphism
types.
\end{proof}

\begin{remark}\label{rem:not-original-block}
In the abelianization of the pure braid group, conjugation by
$\sigma_1$ exchanges the $py$- and $qy$-linking coordinates.
Commutativity of the two monodromies over $T^2$ requires equality of
the two linking numbers. For the pair-of-pants monodromy $A_{23}$ the
linking numbers are distinct. The product
$A_{13}A_{23}=\sigma_1^{-2}\Delta^2$ has equal linking numbers and
commutes with $\sigma_1$.
\end{remark}

\section{The \texorpdfstring{$3+1$}{3+1} braids over the torus}
\label{sec:31-torus}

Let $\beta$ be a three-strand braid in a disk $D\subset S^2$ whose
permutation is a three-cycle. Extend the braid by the identity outside
$D$ and fix $z=\infty$ in the complementary disk. Use $\beta$ along $u$
and the identity along $v$. The two orbits give a connected
degree-three multisection $B_3$ and a section $S_z$ of $T^2\times
S^2\to T^2$. Both are square-zero tori. Write $M_\beta$ for the
exterior of $B_3\sqcup S_z$ and $T_3,T_1$ for the respective boundary
components.

For the trefoil and figure-eight double covers~\cite[Theorem~1.1]{AkBraids}, fix the image of the origin in
$\R^2/\Z^2$ under the elliptic quotient. The horizontal curve
at height $1/2$ and the vertical curve at width $1/2$ descend
to two arcs joining the three nonzero two-torsion points.
A regular neighborhood of the two arcs is a disk disjoint
from the fixed point. The positive half-twists about the
arcs lift to the right-handed Dehn twists on the corresponding
horizontal and vertical curves~\cite{Birman}. The product of the
vertical twist and the horizontal twist gives the capped trefoil
monodromy. The product of the horizontal twist and the inverse
vertical twist gives the capped figure-eight monodromy. The
corresponding braids are $\sigma_1\sigma_2$ up to conjugacy and
$\sigma_1\sigma_2^{-1}$, respectively. In both cases the restriction
of $M_K\times S^1\to T^2\times S^2$ over $M_\beta$ is a free double
cover, where $M_K$ denotes zero surgery on $K$.

Any commuting pair of disk braids with orbit partition $3+1$ and the
singleton outside the disk reduces to this model after changes of base
generators and peripheral framings. Indeed, the images of the two
braids in $B_3/\langle\Delta^2\rangle\cong\mathrm{PSL}_2(\Z)$ generate
a cyclic group. If the group is infinite, B\'ezout's identity gives an
oriented integral basis of the base in which the second image is
trivial. In the finite case the image has order three, since the
transitive permutation action on the three moving strands factors
through this cyclic subgroup. After interchanging the generators by
$(u,v)\mapsto(v,-u)$ if necessary, the first image generates the
subgroup. Subtracting a suitable multiple of $u$ from $v$ makes the
second image trivial.

In either case the second braid is $(\Delta^2)^n$. Writing $v\in\R/\Z$,
rotation through $-2\pi n v$ in the affine sphere coordinate removes
these full twists. The link description below fixes the peripheral
framings.

\subsection{Peripheral markings}

Let $J_\beta$ be the closure of $\beta$ in a solid torus $V\subset
S^3$, and let $A$ be the core of the complementary solid torus. Orient
$A$ and $J_\beta$ so that $\lk(A,J_\beta)=3$. Set
\[
 C_\beta=S^3\setminus\Int\nuu(A\sqcup J_\beta).
\]
The mapping torus over $u$ of the punctured disk is $C_\beta$, so
$M_\beta=C_\beta\times S^1_v$, as in the braid-axis description of the
product torus exterior in~\cite[Section~4]{FSTori}. The fiber of
$M_\beta\to T^2$ is $\Sigma_{0,4}$. Write $(z,u,v)$ on $T_1$, with
$u=\mu_A$ and $z=-\lambda_A$, and $(p,L,v)$ on $T_3$, with
$p=\mu_{J_\beta}$ and $L=\lambda_{J_\beta}$. The curves $\lambda_A$
and $\lambda_{J_\beta}$ are the preferred longitudes in $S^3$. The
linking number calculation in $H_1(M_\beta;\Z)=\Z\langle p,u,v\rangle$
gives
\begin{equation}\label{eq:31-periph}
                       z=-3p,\qquad L=3u .
\end{equation}
The preferred longitude is the lift of $u^3$ with zero meridional
coefficient. For the trefoil and figure-eight double covers, the
covering homomorphism $\pi_1(M_\beta)\to\Z/2$ sends $p$ to $1$. It
cannot extend across the exterior attached at $T_3$ in
Table~\ref{tab:31-gluings}, since the gluing sends $p$ to a
zero-linking longitude, trivial in the exterior group.

Let $p,q,r$ be based meridians of the moving punctures and put $d=pqr$.
Write $\beta_*$ for conjugation by $u$ on the free fiber group. Then
\[
 \pi_1(M_\beta)
  =\bigl(F(p,q,r)\rtimes_{\beta_*}\langle u\rangle\bigr)
       \times\langle v\rangle .
\]
The sphere relation gives $z=d^{-1}$. The longitude $L$ commutes with
$p$ and projects to $u^3$. Since $\beta$ denotes the geometric braid,
conjugation by $u$ induces the inverse of the geometric return map on
the fiber group. For a positive half-twist the inverse
of~\eqref{eq:artin-action} is given by
\[
                  p\longmapsto q,\qquad
                  q\longmapsto q^{-1}pq .
\]
For example, if $\beta=\sigma_1\sigma_2$, the cube of the
geometric braid is the full twist, so
$\beta_*^3=\operatorname{Ad}(d^{-1})$. Thus $du^3$ centralizes
$p$. Since $[d]=3[p]$, the preferred lift is $L=p^{-3}du^3$.
The description by preferred longitudes in~\eqref{eq:31-periph}
is independent of the Artin paths.

The spin structure induced from $S^3$ is bounding on the meridians and
on the preferred longitudes in the Seifert framings. Taking the product
with a spin structure on $S^1_v$ gives the same vector $(1,1,e)$ on
$T_1$ and $T_3$, in the ordered bases $(z,u,v)$ and $(p,L,v)$,
respectively. By~\eqref{eq:31-periph}, $z=p$ and $L=u$ in homology
modulo two. Thus both ordered triples give the same basis of
$H_1(M_\beta;\F_2)$. Varying the spin structure by $H^1(M_\beta;\F_2)$
realizes every common boundary vector.

\subsection{Two-exterior closures}

Let $E_1,E_3$ be parity-adapted $\Z$-torus exteriors with
meridian $m_i$ and zero-linking longitudes $\lambda_{i,1}$ and
$\lambda_{i,2}$. Define $X_{\beta,j}$ by the maps in
Table~\ref{tab:31-gluings}. In the indicated product
coordinates, both gluing matrices have determinant $-1$.

\begin{table}[t]
\centering
\begin{tabular}{@{}cclll@{}}
\toprule
End & Source basis & First image & Second image & Third image\\
\midrule
$T_1$ & $(z,u,v)$ & $m_1$ & $\lambda_{1,2}$
    & $\lambda_{1,1}+\lambda_{1,2}$\\
$T_3$ & $(p,L,v)$ & $-\lambda_{3,2}$ & $m_3$
    & $\lambda_{3,1}+(1-j)\lambda_{3,2}$\\
\bottomrule
\end{tabular}
\caption{Two-exterior gluings for the $3+1$ braid.}
\label{tab:31-gluings}
\end{table}

\begin{theorem}\label{thm:31-intro}
Let $\beta$ be a three-strand disk braid inducing a three-cycle. Use
$\beta$ and the identity as the monodromies over $T^2$. With the two
parity-adapted
$\Z$-torus exteriors and the identifications of
Table~\ref{tab:31-gluings}, the closure $X_{\beta,j}$ is
simply connected and has Euler characteristic four and
signature zero. The manifold $X_{\beta,j}$ is homeomorphic to
$S^2\times S^2$ for
even $j$ and to $\CP^2\#\CPb{}^2$ for odd $j$.
\end{theorem}

\begin{proof}
The first gluing gives $u=v=1$, and the second gives $p=1$.
Since $\beta$ permutes the three meridians transitively up to
conjugacy, the normal closure of $p$ in the mapping-torus
group contains $q,r$. The relations at $z$ and $L$ imply that both
exterior meridians are trivial. Hence $X_{\beta,j}$ is simply
connected. The surface bundle $M_\beta$ over $T^2$ has Euler
characteristic zero. The image of $H_2(M_\beta;\Q)$ in $H_2(T^2\times
S^2;\Q)$ is orthogonal to the square-zero section $S_z$ and hence lies
in $\Q[S_z]$. Thus the absolute intersection form of $M_\beta$ is
zero. Each exterior has Euler characteristic two and zero intersection
form. Additivity gives $\chi(X_{\beta,j})=4$ and
$\sigma(X_{\beta,j})=0$.

By Table~\ref{tab:31-gluings}, the restrictions of extending
spin structures on the outer pieces, in the corresponding
source bases, are
\[
              (x,1,1)\qquad\text{and}\qquad(1,x',1-j)
              \quad\text{over }\F_2 .
\]
The two vectors are restrictions of a single spin structure on
$M_\beta$ if and only if $x=x'=1$ and $j$ is even.
The parity and the numerical invariants determine the claimed
homeomorphism types by Freedman's theorem.
\end{proof}

\begin{proposition}\label{prop:31-more-rotations}
For either of the two braids from~\cite{AkBraids}, fix the
$T_1$ map in Table~\ref{tab:31-gluings} and let the meridian row
on $T_3$ in the basis $(p,L,v)$ be $(a,b,c)$. The closure has
fundamental group $\Z/\gcd(b,c)$, with $\Z/0=\Z$.
\end{proposition}

\begin{proof}
At $T_1$ the gluing relations give $u=v=1$ and identify $z$ with the
first exterior generator. The relation $u=\mu_A=1$ corresponds to
meridional filling of the axis in $S^3$. Successive Markov
destabilizations reduce both closed three-braids $J_\beta$ to the
unknot. Consequently the knot group is infinite cyclic with generator
$p$, and $L=1$.
If $e_3$ denotes the second exterior generator, the remaining
relations are $p=e_3^a$ and $e_3^b=e_3^c=1$.
\end{proof}

In both examples the closed braid $J_\beta$ is the unknot, although the
knot $K$ defining the branched double cover is the trefoil or the
figure-eight knot. The two links $A\sqcup J_\beta$ can nevertheless be
distinguished without markings. Indeed, the center of
$F_3\rtimes_{\beta_*}\Z$ injects into $\Z$ since $F_3$ has trivial
center. The image consists of the integers $n$ for which $\beta_*^n$ is
inner. To see the converse, if $\beta_*^n$ is conjugation by $g$, then
$\beta_*(g)=g$ by uniqueness of the conjugating element. Thus
$g^{-1}u^n$ is central.

For $\sigma_1\sigma_2$ the third power acts by an inner automorphism.
For $\sigma_1\sigma_2^{-1}$ no nonzero power does. Impose
$p^2=q^2=r^2=1$ and consider the subgroup of even words. This is the
fundamental group of the once-punctured torus obtained as the double
cover of the disk branched at the three points. On its first homology,
conjugation by an even word acts by $I$, and conjugation by an odd word
induces the deck action $-I$. The two lifted twists for the mixed braid
give a matrix of determinant one and trace three. Its eigenvalues are
$(3\pm\sqrt5)/2$, so no nonzero power equals $\pm I$. The link groups
thus have centers of ranks one and zero. Taking the product with
$\langle v\rangle$ gives centers of ranks two and one for
$\pi_1(M_\beta)$, distinguishing the splittings with $M_\beta$
specified.

\subsection{Caps and an unknotted exterior}

With one exterior and one torus cap, the closure has Euler
characteristic two. The choice of slope determines which filling of the
exterior occurs.

Capping $T_3$ along $p$ restores the braid neighborhood. Thus
$C_\beta(p)=V$, and the meridian on the remaining boundary is $z$. The
$T_1$ map in Table~\ref{tab:31-gluings} gives $E_1(m_1)$.

At $T_1$ the slopes $z$ and $u$ have different effects. Capping along
$z$ leaves a $\Z/3$ quotient for any exterior gluing at $T_3$. Indeed,
by~\eqref{eq:31-periph} the homomorphism $u\mapsto1$, $p,v\mapsto0$ to
$\Z/3$ vanishes on $z$ and on the entire $T_3$ peripheral subgroup.
Capping along $u$ restores the braid axis. For either braid
of~\cite{AkBraids}, the exterior $C_\beta(u)$ of the unknot $J_\beta$
is a solid torus with meridian $L$. The $T_3$ map in
Table~\ref{tab:31-gluings} then gives $E_3(m_3)$.

In either solid-torus case, sending the disk meridian to any prescribed
primitive slope realizes the corresponding torus filling, for example
$W(m+\lambda)$ in Section~\ref{sec:open}.

\begin{proposition}\label{prop:31-unknotted}
Suppose both meridional fillings of the outer exteriors are
standard four-spheres. If $E_3$ is the unknotted exterior,
then $X_{\beta,j}$ is the standard $S^2$-bundle of the prescribed parity
for every three-cycle braid $\beta$. For either braid of~\cite{AkBraids},
the same conclusion holds if $E_1$ is the
unknotted exterior.
\end{proposition}

\begin{proof}
By Proposition~\ref{prop:one-unknotted}, the disk slope in the spun
presentation of the unknotted exterior is $\lambda_{i,2}$. Replacing
the $S^2\times D^2$ cap by $S^1\times B^3$ gives a torus cap with
meridian $p$ for $i=3$ and $u$ for $i=1$. The preceding calculation
gives $S^4$ in each case. The inverse operation is framed circle
surgery on $S^4$ and gives the standard bundle of the required parity.
\end{proof}

Since $X_{\beta,j}$ is simply connected, framed circle surgery
gives a connected sum with an $S^2$-bundle over $S^2$. Surgery
on the product-framed $p$-circle in $T_3$ admits a second
description. Cutting along the surgered three-torus and capping
the two sides gives the meridional filling of $E_1$ and a
longitude filling of $E_3$.

\begin{proposition}\label{prop:31-stable}
If $E_i(m_i)\cong S^4$ for $i=1,3$, then for every three-cycle
braid $\beta$ and every $j$,
\[
 X_{\beta,j}\#(S^2\times S^2)\cong
 \begin{cases}
 (S^2\times S^2)\#(S^2\times S^2),& j\text{ even},\\
 (\CP^2\#\CPb{}^2)\#(S^2\times S^2),& j\text{ odd}.
 \end{cases}
\]
\end{proposition}

\begin{proof}
Perform circle surgery on the product-framed $p$-circle in $T_3$. On
each side of $T_3$ the surgery attaches the first two-handle of the
filling with meridian $p$. Decompose the $(L,v)$-torus into a disk and
a punctured torus $F$. The product of the disk with $D^2_p$ is the
two-handle, and $H=F\times D^2_p$ is a genus-two one-handlebody. The
common boundary after surgery is $\partial H=\#_2(S^1\times S^2)$.
Capping both boundary components of the cut manifold by copies of $H$
gives $E_3(\lambda_{3,2})$ and $E_1\cup(C_\beta(p)\times S^1)$. The
first identification follows from $p\mapsto-\lambda_{3,2}$. For the
second, the $p$-filling restores the braid neighborhood and hence
gives $E_1(m_1)\cong S^4$.

To recover the surgered manifold, attach $H\times I$ along the two
copies of $H$. For a related argument for sums along surfaces,
see~\cite[Lemma~4 and Corollary~5]{GompfSums}. Relative to
$H\times\partial I$, the product contributes one five-dimensional
one-handle and two two-handles. The one-handle joins the two manifolds.
Since one summand is $S^4$, the resulting connected sum is
$E_3(\lambda_{3,2})$. The two attaching circles pair the $L$-circles
and the $v$-circles of the two caps, respectively. By
Table~\ref{tab:31-gluings}, the first represents $m_3$ and the second
represents the identity in $\pi_1(E_3(\lambda_{3,2}))$. General
position gives a simultaneous isotopy to the $m_3$-core and a circle in
a disjoint ball.

To determine the framing of the first circle, choose the spin
structure on $E_3(\lambda_{3,2})$ with vector $(1,0,1)$ in the basis
$(m_3,\lambda_{3,1},\lambda_{3,2})$. The restriction to the
product-framed $m_3$-core is bounding. On $E_1(m_1)\cong S^4$ the spin
vector on $T_1$ is $(1,1,1)$, since $z$ bounds in the meridional cap
of $E_1$ and the other entries follow from Table~\ref{tab:31-gluings}.
Restricting the same spin structure to $M_\beta$ gives $(1,1,1)$
on $T_3$ in the basis $(p,L,v)$. Thus the product-framed
$L$-circle has bounding spin structure.

Choose a regular neighborhood $S^1\times D^3$ of the $L$-circle in $H$
and attach $S^1\times D^3\times I$ first. Agreement on the framed core
implies agreement on the entire neighborhood. The two spin structures
therefore extend over the one-handle and the first two-handle. A full
twist interchanges the two spin structures on the core. Thus exactly
one normal framing of the $m_3$-core permits extension across the
two-handle. The bounding restriction implies
that the framing is the product framing. By
Lemma~\ref{lem:two-framed-meridian-surgeries}, surgery on the
$m_3$-core gives $S^2\times S^2$. Surgery on the small circle gives a
connected sum with a standard $S^2$-bundle over $S^2$.

For even $j$ the restriction vectors give the bounding spin structure
on the product-framed $p$-circle. The original circle surgery
therefore gives
$X_{\beta,j}\#(S^2\times S^2)$, and both of the resulting
standard summands must be even. In the odd case the two
stabilizing bundles give diffeomorphic connected sums with
the simply connected nonspin
$X_{\beta,j}$~\cite[Proposition~5.2.4]{GompfStipsicz}. The same
equivalence for the
standard odd bundle identifies the resulting connected sum
of standard bundles with the claimed stabilization.
\end{proof}

The diffeomorphism type of $X_{\beta,j}$ before stabilization remains
open in general when both outer tori are knotted.

\subsection{Closed twist braids with one singleton}
\label{subsec:closed-twist-braids}

Write $K_n=J(2,2n)$ in the convention of~\cite[Section~2]{MPvL}. Thus
$K_1$ is the trefoil, $K_{-1}$ is the figure-eight knot, $K_2$ is $5_2$
and $K_{-2}$ is the stevedore knot $6_1$. In the examples above the
twist knot determines the branched double cover and $J_\beta$ is
unknotted. In the construction below the closed braid itself is the
twist knot $J_\beta=K_n$.

Murasugi's formula for the braid index of a two-bridge
knot gives
\begin{equation}\label{eq:twist-braid-index}
 b(K_n)=
 \begin{cases}
 n+1,&n>0,\\
 |n|+2,&n<0.
 \end{cases}
\end{equation}
In the subtractive convention of~\cite[Theorem~B]{MurasugiBraid}, the
two-bridge fraction has the even expansion $[2,2n]$ up to mirror
image. The sum of the absolute half-coefficients is $1+|n|$, and the
length is two. The number of sign blocks is one for $n>0$ and two for
$n<0$. Adding the number of sign blocks and one to $(1+|n|)-2$
gives~\eqref{eq:twist-braid-index}.
The underlying two-bridge fraction for $J(2,2n)$ follows
from~\cite[Section~2]{MPvL}.

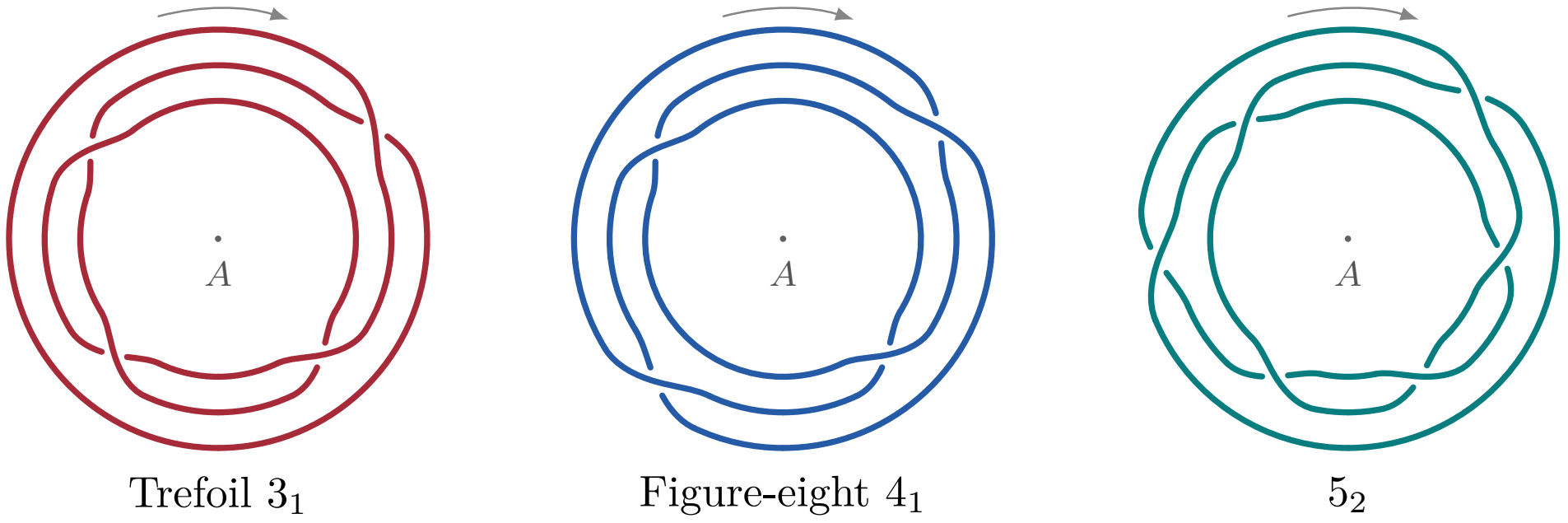
\begin{figure}[htbp]
\centering
\begin{tikzpicture}[line cap=round,line join=round,line width=1.38pt]
\begin{scope}[shift={(-4.54,0)},draw={knotRuby}]
  \draw (-257.0000:1.1080) arc[start angle=-257.0000,end angle=-283.0000,radius=1.1080cm];
  \draw (-257.0000:1.3940) arc[start angle=-257.0000,end angle=-283.0000,radius=1.3940cm];
  \draw (-257.0000:1.6800) arc[start angle=-257.0000,end angle=-283.0000,radius=1.6800cm];
  \draw (77.0000:1.1080) arc[start angle=77.0000,end angle=-6.5000,radius=1.1080cm];
  \draw (77.0000:1.3940) arc[start angle=77.0000,end angle=51.7500,radius=1.3940cm];
  \draw (18.7500:1.3940) arc[start angle=18.7500,end angle=-6.5000,radius=1.3940cm];
  \draw (77.0000:1.6800) arc[start angle=77.0000,end angle=51.7500,radius=1.6800cm];
  \draw (18.7500:1.6800) arc[start angle=18.7500,end angle=-6.5000,radius=1.6800cm];
  \draw (0.8630,1.0947) .. controls (0.9024,1.0637) and (0.9465,1.0383) .. (0.9945,1.0142) .. controls (1.0424,0.9900) and (1.0942,0.9671) .. (1.1475,0.9418);
  \draw (1.3607,0.8216) .. controls (1.4118,0.7856) and (1.4595,0.7443) .. (1.4994,0.6972) .. controls (1.5394,0.6501) and (1.5714,0.5973) .. (1.5908,0.5400);
  \draw (1.0401,1.3193) .. controls (1.1667,1.2195) and (1.2284,1.0488) .. (1.2552,0.8871) .. controls (1.2819,0.7253) and (1.2770,0.5748) .. (1.3200,0.4481);
  \draw (-6.5000:1.1080) arc[start angle=-6.5000,end angle=-31.7500,radius=1.1080cm];
  \draw (-64.7500:1.1080) arc[start angle=-64.7500,end angle=-90.0000,radius=1.1080cm];
  \draw (-6.5000:1.3940) arc[start angle=-6.5000,end angle=-31.7500,radius=1.3940cm];
  \draw (-64.7500:1.3940) arc[start angle=-64.7500,end angle=-90.0000,radius=1.3940cm];
  \draw (-6.5000:1.6800) arc[start angle=-6.5000,end angle=-90.0000,radius=1.6800cm];
  \draw (0.9422,-0.5830) .. controls (0.9212,-0.6170) and (0.9069,-0.6552) .. (0.8947,-0.6974) .. controls (0.8825,-0.7397) and (0.8723,-0.7860) .. (0.8603,-0.8344);
  \draw (0.7958,-1.0324) .. controls (0.7740,-1.0810) and (0.7468,-1.1272) .. (0.7133,-1.1669) .. controls (0.6798,-1.2065) and (0.6400,-1.2394) .. (0.5946,-1.2608);
  \draw (1.1854,-0.7335) .. controls (1.1150,-0.8473) and (0.9702,-0.9067) .. (0.8330,-0.9333) .. controls (0.6958,-0.9599) and (0.5688,-0.9568) .. (0.4726,-1.0021);
  \draw (-90.0000:1.1080) arc[start angle=-90.0000,end angle=-115.2500,radius=1.1080cm];
  \draw (-148.2500:1.1080) arc[start angle=-148.2500,end angle=-173.5000,radius=1.1080cm];
  \draw (-90.0000:1.3940) arc[start angle=-90.0000,end angle=-115.2500,radius=1.3940cm];
  \draw (-148.2500:1.3940) arc[start angle=-148.2500,end angle=-173.5000,radius=1.3940cm];
  \draw (-90.0000:1.6800) arc[start angle=-90.0000,end angle=-173.5000,radius=1.6800cm];
  \draw (-0.4726,-1.0021) .. controls (-0.5087,-0.9851) and (-0.5483,-0.9752) .. (-0.5917,-0.9679) .. controls (-0.6350,-0.9605) and (-0.6822,-0.9557) .. (-0.7317,-0.9492);
  \draw (-0.9357,-0.9075) .. controls (-0.9864,-0.8914) and (-1.0355,-0.8696) .. (-1.0786,-0.8408) .. controls (-1.1218,-0.8120) and (-1.1590,-0.7762) .. (-1.1854,-0.7335);
  \draw (-0.5946,-1.2608) .. controls (-0.7157,-1.2037) and (-0.7910,-1.0666) .. (-0.8330,-0.9333) .. controls (-0.8750,-0.8000) and (-0.8862,-0.6735) .. (-0.9422,-0.5830);
  \draw (-173.5000:1.1080) arc[start angle=-173.5000,end angle=-198.7500,radius=1.1080cm];
  \draw (-231.7500:1.1080) arc[start angle=-231.7500,end angle=-257.0000,radius=1.1080cm];
  \draw (-173.5000:1.3940) arc[start angle=-173.5000,end angle=-198.7500,radius=1.3940cm];
  \draw (-231.7500:1.3940) arc[start angle=-231.7500,end angle=-257.0000,radius=1.3940cm];
  \draw (-173.5000:1.6800) arc[start angle=-173.5000,end angle=-257.0000,radius=1.6800cm];
  \draw (-1.0492,0.3562) .. controls (-1.0364,0.3939) and (-1.0310,0.4344) .. (-1.0286,0.4783) .. controls (-1.0262,0.5222) and (-1.0267,0.5696) .. (-1.0260,0.6195);
  \draw (-1.0076,0.8269) .. controls (-0.9973,0.8792) and (-0.9812,0.9304) .. (-0.9575,0.9765) .. controls (-0.9338,1.0226) and (-0.9024,1.0637) .. (-0.8630,1.0947);
  \draw (-1.3200,0.4481) .. controls (-1.2770,0.5748) and (-1.1493,0.6652) .. (-1.0216,0.7220) .. controls (-0.8939,0.7788) and (-0.7695,0.8043) .. (-0.6860,0.8701);
  \fill[black!62] (0,0) circle[radius=0.72pt];
  \node[font=\scriptsize,text=black!68,below=1pt] at (0,0) {$A$};
  \node[font=\small,text=black] at (0,-2.06) {Trefoil $3_1$};
  \draw[black!48,line width=0.48pt,-{Latex[length=1.5mm]}] (105.0000:1.8500) arc[start angle=105.0000,end angle=72.0000,radius=1.8500cm];
\end{scope}
\begin{scope}[shift={(0.0,0)},draw={knotBlue}]
  \draw (-257.0000:1.1080) arc[start angle=-257.0000,end angle=-283.0000,radius=1.1080cm];
  \draw (-257.0000:1.3940) arc[start angle=-257.0000,end angle=-283.0000,radius=1.3940cm];
  \draw (-257.0000:1.6800) arc[start angle=-257.0000,end angle=-283.0000,radius=1.6800cm];
  \draw (77.0000:1.1080) arc[start angle=77.0000,end angle=-6.5000,radius=1.1080cm];
  \draw (77.0000:1.3940) arc[start angle=77.0000,end angle=51.7500,radius=1.3940cm];
  \draw (18.7500:1.3940) arc[start angle=18.7500,end angle=-6.5000,radius=1.3940cm];
  \draw (77.0000:1.6800) arc[start angle=77.0000,end angle=51.7500,radius=1.6800cm];
  \draw (18.7500:1.6800) arc[start angle=18.7500,end angle=-6.5000,radius=1.6800cm];
  \draw (1.0401,1.3193) .. controls (1.0876,1.2819) and (1.1267,1.2340) .. (1.1577,1.1807) .. controls (1.1888,1.1274) and (1.2118,1.0685) .. (1.2287,1.0084);
  \draw (1.2708,0.7673) .. controls (1.2769,0.7086) and (1.2812,0.6521) .. (1.2880,0.5989) .. controls (1.2947,0.5456) and (1.3039,0.4956) .. (1.3200,0.4481);
  \draw (0.8630,1.0947) .. controls (0.9681,1.0119) and (1.1116,0.9663) .. (1.2552,0.8871) .. controls (1.3987,0.8078) and (1.5390,0.6927) .. (1.5908,0.5400);
  \draw (-6.5000:1.1080) arc[start angle=-6.5000,end angle=-31.7500,radius=1.1080cm];
  \draw (-64.7500:1.1080) arc[start angle=-64.7500,end angle=-90.0000,radius=1.1080cm];
  \draw (-6.5000:1.3940) arc[start angle=-6.5000,end angle=-31.7500,radius=1.3940cm];
  \draw (-64.7500:1.3940) arc[start angle=-64.7500,end angle=-90.0000,radius=1.3940cm];
  \draw (-6.5000:1.6800) arc[start angle=-6.5000,end angle=-90.0000,radius=1.6800cm];
  \draw (0.9422,-0.5830) .. controls (0.9212,-0.6170) and (0.9069,-0.6552) .. (0.8947,-0.6974) .. controls (0.8825,-0.7397) and (0.8723,-0.7860) .. (0.8603,-0.8344);
  \draw (0.7958,-1.0324) .. controls (0.7740,-1.0810) and (0.7468,-1.1272) .. (0.7133,-1.1669) .. controls (0.6798,-1.2065) and (0.6400,-1.2394) .. (0.5946,-1.2608);
  \draw (1.1854,-0.7335) .. controls (1.1150,-0.8473) and (0.9702,-0.9067) .. (0.8330,-0.9333) .. controls (0.6958,-0.9599) and (0.5688,-0.9568) .. (0.4726,-1.0021);
  \draw (-90.0000:1.1080) arc[start angle=-90.0000,end angle=-173.5000,radius=1.1080cm];
  \draw (-90.0000:1.3940) arc[start angle=-90.0000,end angle=-115.2500,radius=1.3940cm];
  \draw (-148.2500:1.3940) arc[start angle=-148.2500,end angle=-173.5000,radius=1.3940cm];
  \draw (-90.0000:1.6800) arc[start angle=-90.0000,end angle=-115.2500,radius=1.6800cm];
  \draw (-148.2500:1.6800) arc[start angle=-148.2500,end angle=-173.5000,radius=1.6800cm];
  \draw (-0.7166,-1.5195) .. controls (-0.7713,-1.4937) and (-0.8202,-1.4559) .. (-0.8625,-1.4109) .. controls (-0.9047,-1.3659) and (-0.9404,-1.3138) .. (-0.9704,-1.2589);
  \draw (-1.0656,-1.0335) .. controls (-1.0848,-0.9777) and (-1.1017,-0.9236) .. (-1.1202,-0.8733) .. controls (-1.1388,-0.8229) and (-1.1590,-0.7762) .. (-1.1854,-0.7335);
  \draw (-0.5946,-1.2608) .. controls (-0.7157,-1.2037) and (-0.8658,-1.1916) .. (-1.0235,-1.1467) .. controls (-1.1811,-1.1018) and (-1.3437,-1.0212) .. (-1.4286,-0.8840);
  \draw (-173.5000:1.1080) arc[start angle=-173.5000,end angle=-198.7500,radius=1.1080cm];
  \draw (-231.7500:1.1080) arc[start angle=-231.7500,end angle=-257.0000,radius=1.1080cm];
  \draw (-173.5000:1.3940) arc[start angle=-173.5000,end angle=-198.7500,radius=1.3940cm];
  \draw (-231.7500:1.3940) arc[start angle=-231.7500,end angle=-257.0000,radius=1.3940cm];
  \draw (-173.5000:1.6800) arc[start angle=-173.5000,end angle=-257.0000,radius=1.6800cm];
  \draw (-1.0492,0.3562) .. controls (-1.0364,0.3939) and (-1.0310,0.4344) .. (-1.0286,0.4783) .. controls (-1.0262,0.5222) and (-1.0267,0.5696) .. (-1.0260,0.6195);
  \draw (-1.0076,0.8269) .. controls (-0.9973,0.8792) and (-0.9812,0.9304) .. (-0.9575,0.9765) .. controls (-0.9338,1.0226) and (-0.9024,1.0637) .. (-0.8630,1.0947);
  \draw (-1.3200,0.4481) .. controls (-1.2770,0.5748) and (-1.1493,0.6652) .. (-1.0216,0.7220) .. controls (-0.8939,0.7788) and (-0.7695,0.8043) .. (-0.6860,0.8701);
  \fill[black!62] (0,0) circle[radius=0.72pt];
  \node[font=\scriptsize,text=black!68,below=1pt] at (0,0) {$A$};
  \node[font=\small,text=black] at (0,-2.06) {Figure-eight $4_1$};
  \draw[black!48,line width=0.48pt,-{Latex[length=1.5mm]}] (105.0000:1.8500) arc[start angle=105.0000,end angle=72.0000,radius=1.8500cm];
\end{scope}
\begin{scope}[shift={(4.54,0)},draw={knotTeal}]
  \draw (-257.0000:1.1080) arc[start angle=-257.0000,end angle=-283.0000,radius=1.1080cm];
  \draw (-257.0000:1.3940) arc[start angle=-257.0000,end angle=-283.0000,radius=1.3940cm];
  \draw (-257.0000:1.6800) arc[start angle=-257.0000,end angle=-283.0000,radius=1.6800cm];
  \draw (77.0000:1.1080) arc[start angle=77.0000,end angle=21.3333,radius=1.1080cm];
  \draw (77.0000:1.3940) arc[start angle=77.0000,end angle=65.6667,radius=1.3940cm];
  \draw (32.6667:1.3940) arc[start angle=32.6667,end angle=21.3333,radius=1.3940cm];
  \draw (77.0000:1.6800) arc[start angle=77.0000,end angle=65.6667,radius=1.6800cm];
  \draw (32.6667:1.6800) arc[start angle=32.6667,end angle=21.3333,radius=1.6800cm];
  \draw (0.5744,1.2702) .. controls (0.6201,1.2495) and (0.6690,1.2355) .. (0.7213,1.2236) .. controls (0.7737,1.2117) and (0.8295,1.2019) .. (0.8873,1.1901);
  \draw (1.1231,1.1248) .. controls (1.1814,1.1021) and (1.2377,1.0735) .. (1.2877,1.0374) .. controls (1.3378,1.0013) and (1.3816,0.9577) .. (1.4143,0.9068);
  \draw (0.6922,1.5308) .. controls (0.8392,1.4643) and (0.9401,1.3135) .. (1.0050,1.1629) .. controls (1.0699,1.0123) and (1.1013,0.8651) .. (1.1735,0.7524);
  \draw (21.3333:1.1080) arc[start angle=21.3333,end angle=10.0000,radius=1.1080cm];
  \draw (-23.0000:1.1080) arc[start angle=-23.0000,end angle=-34.3333,radius=1.1080cm];
  \draw (21.3333:1.3940) arc[start angle=21.3333,end angle=10.0000,radius=1.3940cm];
  \draw (-23.0000:1.3940) arc[start angle=-23.0000,end angle=-34.3333,radius=1.3940cm];
  \draw (21.3333:1.6800) arc[start angle=21.3333,end angle=-34.3333,radius=1.6800cm];
  \draw (1.0912,0.1924) .. controls (1.0981,0.1531) and (1.1129,0.1151) .. (1.1319,0.0754) .. controls (1.1509,0.0358) and (1.1741,-0.0055) .. (1.1975,-0.0497);
  \draw (1.2812,-0.2403) .. controls (1.2972,-0.2911) and (1.3077,-0.3437) .. (1.3092,-0.3956) .. controls (1.3106,-0.4474) and (1.3028,-0.4985) .. (1.2832,-0.5447);
  \draw (1.3728,0.2421) .. controls (1.3961,0.1103) and (1.3276,-0.0304) .. (1.2430,-0.1416) .. controls (1.1583,-0.2528) and (1.0615,-0.3350) .. (1.0199,-0.4329);
  \draw (-34.3333:1.1080) arc[start angle=-34.3333,end angle=-45.6667,radius=1.1080cm];
  \draw (-78.6667:1.1080) arc[start angle=-78.6667,end angle=-90.0000,radius=1.1080cm];
  \draw (-34.3333:1.3940) arc[start angle=-34.3333,end angle=-45.6667,radius=1.3940cm];
  \draw (-78.6667:1.3940) arc[start angle=-78.6667,end angle=-90.0000,radius=1.3940cm];
  \draw (-34.3333:1.6800) arc[start angle=-34.3333,end angle=-90.0000,radius=1.6800cm];
  \draw (0.7743,-0.7925) .. controls (0.7458,-0.8204) and (0.7227,-0.8541) .. (0.7007,-0.8921) .. controls (0.6787,-0.9302) and (0.6577,-0.9727) .. (0.6344,-1.0168);
  \draw (0.5241,-1.1935) .. controls (0.4913,-1.2354) and (0.4537,-1.2738) .. (0.4117,-1.3042) .. controls (0.3697,-1.3346) and (0.3231,-1.3570) .. (0.2739,-1.3668);
  \draw (0.9742,-0.9971) .. controls (0.8785,-1.0906) and (0.7237,-1.1134) .. (0.5841,-1.1063) .. controls (0.4445,-1.0991) and (0.3220,-1.0655) .. (0.2177,-1.0864);
  \draw (-90.0000:1.1080) arc[start angle=-90.0000,end angle=-101.3333,radius=1.1080cm];
  \draw (-134.3333:1.1080) arc[start angle=-134.3333,end angle=-145.6667,radius=1.1080cm];
  \draw (-90.0000:1.3940) arc[start angle=-90.0000,end angle=-101.3333,radius=1.3940cm];
  \draw (-134.3333:1.3940) arc[start angle=-134.3333,end angle=-145.6667,radius=1.3940cm];
  \draw (-90.0000:1.6800) arc[start angle=-90.0000,end angle=-145.6667,radius=1.6800cm];
  \draw (-0.2177,-1.0864) .. controls (-0.2568,-1.0786) and (-0.2977,-1.0785) .. (-0.3415,-1.0818) .. controls (-0.3854,-1.0851) and (-0.4323,-1.0917) .. (-0.4819,-1.0973);
  \draw (-0.6899,-1.1059) .. controls (-0.7431,-1.1024) and (-0.7959,-1.0931) .. (-0.8447,-1.0755) .. controls (-0.8935,-1.0580) and (-0.9383,-1.0322) .. (-0.9742,-0.9971);
  \draw (-0.2739,-1.3668) .. controls (-0.4051,-1.3405) and (-0.5113,-1.2256) .. (-0.5841,-1.1063) .. controls (-0.6569,-0.9870) and (-0.6982,-0.8669) .. (-0.7743,-0.7925);
  \draw (-145.6667:1.1080) arc[start angle=-145.6667,end angle=-201.3333,radius=1.1080cm];
  \draw (-145.6667:1.3940) arc[start angle=-145.6667,end angle=-157.0000,radius=1.3940cm];
  \draw (-190.0000:1.3940) arc[start angle=-190.0000,end angle=-201.3333,radius=1.3940cm];
  \draw (-145.6667:1.6800) arc[start angle=-145.6667,end angle=-157.0000,radius=1.6800cm];
  \draw (-190.0000:1.6800) arc[start angle=-190.0000,end angle=-201.3333,radius=1.6800cm];
  \draw (-1.2832,-0.5447) .. controls (-1.3028,-0.4985) and (-1.3293,-0.4551) .. (-1.3597,-0.4108) .. controls (-1.3901,-0.3666) and (-1.4245,-0.3216) .. (-1.4590,-0.2737);
  \draw (-1.5881,-0.0659) .. controls (-1.6156,-0.0097) and (-1.6376,0.0495) .. (-1.6499,0.1100) .. controls (-1.6623,0.1704) and (-1.6650,0.2322) .. (-1.6545,0.2917);
  \draw (-1.5464,-0.6564) .. controls (-1.6095,-0.5080) and (-1.5815,-0.3287) .. (-1.5271,-0.1740) .. controls (-1.4728,-0.0193) and (-1.3961,0.1103) .. (-1.3728,0.2421);
  \draw (-201.3333:1.1080) arc[start angle=-201.3333,end angle=-212.6667,radius=1.1080cm];
  \draw (-245.6667:1.1080) arc[start angle=-245.6667,end angle=-257.0000,radius=1.1080cm];
  \draw (-201.3333:1.3940) arc[start angle=-201.3333,end angle=-212.6667,radius=1.3940cm];
  \draw (-245.6667:1.3940) arc[start angle=-245.6667,end angle=-257.0000,radius=1.3940cm];
  \draw (-201.3333:1.6800) arc[start angle=-201.3333,end angle=-257.0000,radius=1.6800cm];
  \draw (-1.1735,0.7524) .. controls (-1.1464,0.7947) and (-1.1086,0.8299) .. (-1.0650,0.8580) .. controls (-1.0214,0.8860) and (-0.9720,0.9070) .. (-0.9210,0.9224);
  \draw (-0.7164,0.9608) .. controls (-0.6668,0.9665) and (-0.6196,0.9706) .. (-0.5761,0.9772) .. controls (-0.5326,0.9839) and (-0.4929,0.9931) .. (-0.4565,1.0096);
  \draw (-0.9327,0.5980) .. controls (-0.8753,0.6876) and (-0.8621,0.8139) .. (-0.8180,0.9465) .. controls (-0.7739,1.0791) and (-0.6963,1.2150) .. (-0.5744,1.2702);
  \fill[black!62] (0,0) circle[radius=0.72pt];
  \node[font=\scriptsize,text=black!68,below=1pt] at (0,0) {$A$};
  \node[font=\small,text=black] at (0,-2.06) {$5_2$};
  \draw[black!48,line width=0.48pt,-{Latex[length=1.5mm]}] (105.0000:1.8500) arc[start angle=105.0000,end angle=72.0000,radius=1.8500cm];
\end{scope}
\end{tikzpicture}
\caption{Three-strand representatives of $K_1$, $K_{-1}$ and $K_2$.
The axis $A$ meets the projection plane at the dot. Read clockwise from
the top and number the strands from the axis outward. In a positive
crossing $\sigma_i$, incoming strand $i+1$ passes over strand $i$.}
\label{fig:knot-gallery}
\end{figure}

For explicit representatives, set $A_r=\sigma_2\cdots\sigma_r$
and $D_r=\sigma_r\cdots\sigma_1$. Up to mirror, the words
\[
 \begin{aligned}
  &\sigma_1 A_r\sigma_rD_r A_r^{-1}
      &&\text{for }K_r,\\
  &\sigma_1 A_r\sigma_{r+1}^{-1}D_r A_r^{-1}
       \sigma_{r+1}^{-1}
      &&\text{for }K_{-r}
 \end{aligned}
 \qquad (r\geq2)
\]
are the odd- and even-crossing twist-knot braids of~\cite[Equations~(3.1)
and (4.1)]{Suffczynski}. In particular,
$5_2$ has the three-strand representative
$\sigma_1^{-1}\sigma_2\sigma_1^3\sigma_2$.
The four-strand word
$\sigma_3^{-1}\sigma_1\sigma_2\sigma_1^{-1}
\sigma_3^{-1}\sigma_2\sigma_1$ gives $6_1$ and the
$4+1$ pattern~\cite{DennisBode}.
The words $\sigma_1^3\sigma_2$ and $(\sigma_1\sigma_2^{-1})^2$
represent $K_1$ and $K_{-1}$, respectively. The strand permutation of
each word is a single cycle. Figure~\ref{fig:knot-gallery} shows the
closures for $K_1$, $K_{-1}$ and $K_2$.

\begin{samepage}
\begin{proposition}\label{prop:twist-braid-closures}
Let $\beta$ be a $d$-strand braid with knot closure $J_\beta$, where $d\geq2$.
Use $\beta$ along $u$, the identity along $v$, and a fixed
singleton in $T^2\times S^2$. The resulting tori are a connected
degree-$d$ multisection and a section. The exterior
$M_\beta=C_\beta\times S^1_v$ has fiber $\Sigma_{0,d+1}$ and two
boundary components diffeomorphic to $T^3$. Use parity-adapted
exteriors $E_1,E_d$ in Table~\ref{tab:31-gluings}, replacing
the subscript $3$ by $d$. The resulting closures are
simply connected with Euler characteristic four and signature
zero. The closures are spin if and only if $j$ is even. The
small-chamber Seiberg-Witten invariants vanish.

Suppose in addition that both outer meridional fillings are
diffeomorphic to $S^4$. Then the closures become standard after one
stabilization by $S^2\times S^2$. If the exterior attached to the
multisection is unknotted, the closures are standard before
stabilization for every $j$. If the exterior attached to the
section is unknotted and $J_\beta$ is a twist knot, the closures
are standard before stabilization for odd $j$.
\end{proposition}
\end{samepage}

\begin{proof}
Write $C_\beta$ for the exterior of $J_\beta\sqcup A$ in $S^3$, where
$A$ is the braid axis. The single cycle of the braid permutation gives
a connected multisection of degree $d$. Removing small open disks
about the $d$ moving points and the fixed point gives the fiber
$\Sigma_{0,d+1}$. The exterior is $C_\beta\times S^1_v$. Since
$\lk(A,J_\beta)=d$, the preferred longitude marking gives
\[
 H_1(M_\beta)=\Z\langle p,u,v\rangle,\qquad z=-dp,\qquad L=du.
\]
The two gluings impose $u=v=p=1$. Since $\beta$ permutes the moving
meridians in a single cycle up to conjugacy, all the moving meridians
represent the identity. Hence the image of $\pi_1(M_\beta)$ is trivial.
The relations at $z,L$ give trivial exterior generators, proving simple
connectivity.
The pieces have the Euler characteristics and zero intersection
forms used in Theorem~\ref{thm:31-intro}. Theorem~\ref{thm:sw-intro}
gives small-chamber vanishing.

Start with the product of the spin structure induced from $S^3$ and a
spin structure on $S^1_v$. The meridians and preferred longitudes have
value $1$. Let $P,U$ be the values of a change of spin structure on
$p,u$, respectively, and let $e$ be the resulting value on $v$. The
boundary vectors in the two bases of Table~\ref{tab:31-gluings} are
\[
 (1+dP,1+U,e)\qquad\text{and}\qquad(1+P,1+dU,e),
 \qquad P,U,e\in\F_2 .
\]
The exterior vectors are $(x,1,1)$ and $(1,x',1-j)$.
The $u$ and $p$ entries force $U=P=0$, respectively.
The $z$ and $L$ entries then give $x=x'=1$. The remaining
condition $e=1=1-j$ holds for some $e$ if and only if $j$ is even,
independently of $d$.

Now assume $E_1(m_1)\cong E_d(m_d)\cong S^4$. Filling along $p$
restores the braid neighborhood, so $C_\beta(p)=V$. To apply the proof
of Proposition~\ref{prop:31-stable}, only the framing of the $L$-circle
needs to be checked for general $d$. The spin vector induced by
$E_1(m_1)$ has $u$-entry $1$, so $U=0$ and the $L$-entry is $1+dU=1$.
Thus the two restrictions to the framed $L$-circle agree.
Product-framed surgery on the $m_d$-core gives $S^2\times S^2$, and the
stabilization argument applies unchanged. If the exterior at the
multisection is unknotted, replacing the cap as in
Proposition~\ref{prop:31-unknotted} gives $E_1(m_1)\cong S^4$ before
the inverse circle surgery.

Suppose next that $j$ is odd, $J_\beta$ is a twist knot and
the exterior at the section is unknotted. Replacing the cap gives
the filling along $u$,
\[
    \Sigma=E_d\cup(S^1_v\times(S^3\setminus\Int\nuu J_\beta)).
\]
The gluing relations give $p=v=1$. Since the
meridian normally generates the knot group, the preferred longitude
and hence the exterior generator are also trivial. Thus $\Sigma$
is simply connected. Since $\chi(\Sigma)=2$, the manifold $\Sigma$
is a homotopy four-sphere.

A crossing change at the clasp unknots $J_\beta$. For a crossing circle $D$ with $\lk(D,J_\beta)=0$,
the crossing change is given by filling along $\mu_D\pm\lambda_D$ in
place of $\mu_D$~\cite[Section~3]{FSKnots}. The meridian and preferred
longitude of the knot are preserved. On the product of
the crossing-circle boundary with $S^1_v$ the two slopes
form a basis together with $v$, so~\eqref{eq:two-slope-trace}
gives a trace to $E_d(m_d)\cong S^4$.

Before the crossing change the meridian $\mu_D$ bounds a normal disk
and hence has spin value $1$. Since $\lk(D,J_\beta)=0$, the circle $D$
bounds a Seifert surface disjoint from $J_\beta$. The preferred
longitude $\lambda_D$ therefore has value $1$ in the Seifert framing.
The slope
$\mu_D\pm\lambda_D$ thus has value $0$. By the framing calculation
in Subsection~\ref{subsec:circle-surgery}, the intermediate level
of the trace is nonspin. The two descriptions of the intermediate
level give
\[
       (\CP^2\#\CPb{}^2)\#\Sigma\cong\CP^2\#\CPb{}^2.
\]
Reversing the cap replacement amounts to framed circle surgery
on $\Sigma$. Since $\Sigma$ is simply connected, the result is
$\Sigma$ summed with an $S^2$-bundle over $S^2$. For odd $j$
the closure is nonspin, so the bundle is $\CP^2\#\CPb{}^2$.
The displayed diffeomorphism proves the assertion.
\end{proof}

The image of the first homology of each boundary component in $H_1(M_\beta;\Z)$ has index
$d$. With $u,v$ marked, the quotient of $\pi_1(M_\beta)$ by the normal
closure of $u,v$ is the group of $J_\beta$ with meridian $p$. For
$J_\beta=K_n$, the determinants $|4n-1|$
from~\eqref{eq:twist-Alexander} distinguish the marked exteriors.

The homomorphism $p\mapsto1$, $u,v\mapsto0$ to $\F_2$ sends $z$ to
$d\bmod 2$. For odd $d$ it defines a fiberwise double cover of
$T^2\times S^2$ branched along the multisection and the section. Each
fiber is a double cover of $S^2$ branched at $d+1$ points, so its genus
is $(d-1)/2$. For even $d$ every homomorphism to $\F_2$ vanishes on $z$
because $[z]=-d[p]=0$ modulo two. One Markov stabilization reverses the
parity of $d$ and changes the axis marking while preserving the knot
closure.

A nonfibered twist knot cannot occur as $K$ in a fiberwise
double cover with total space $S^3_0(K)\times S^1$.
Indeed, the total space of the cover would be a surface bundle over
$T^2$. Since $H_1(S^3_0(K)\times S^1;\Z)=\Z^2$, the induced
epimorphism onto $\Z^2$ would be the abelianization up to a change of
basis. Consequently the commutator subgroup of $\pi_1(S^3_0(K))$ would
be finitely generated. By Gabai's theorem, zero surgery on a
nontrivial knot is irreducible. Stallings' theorem would imply that
$S^3_0(K)$ fibers over $S^1$, and Gabai's zero-surgery criterion would
imply that $K$ is fibered~\cite{Stallings,GabaiIII}. The only
nontrivial fibered twist knots are the trefoil and the figure-eight
knot~\cite[Lemma~7.3]{MPvL}.

\subsection{Higher twists with one singleton}
\label{subsec:higher-twist-braids}

Table~\ref{tab:higher-twist-words} gives minimal-strand
representatives for the next four classical twist knots,
using the two preceding formulas. The entries $i$ and $-i$ denote
$\sigma_i$ and $\sigma_i^{-1}$, respectively.
The representatives are given up to mirror image.

\begin{table}[ht]
\centering
\begin{tabular}{@{}ccclc@{}}
\toprule
$n$ & $K_n$ & Orbits & Braid word & $\lvert\Delta_{K_n}(-1)\rvert$\\
\midrule
$3$  & $7_2$  & $4+1$ & $(1,2,3,3,3,2,1,-3,-2)$ & $11$\\
$-3$ & $8_1$  & $5+1$ & $(1,2,3,-4,3,2,1,-3,-2,-4)$ & $13$\\
$4$  & $9_2$  & $5+1$ & $(1,2,3,4,4,4,3,2,1,-4,-3,-2)$ & $15$\\
$-4$ & $10_1$ & $6+1$ & $(1,2,3,4,-5,4,3,2,1,-4,-3,-2,-5)$ & $17$\\
\bottomrule
\end{tabular}
\caption{Higher classical twist knots with a fixed additional strand.}
\label{tab:higher-twist-words}
\end{table}

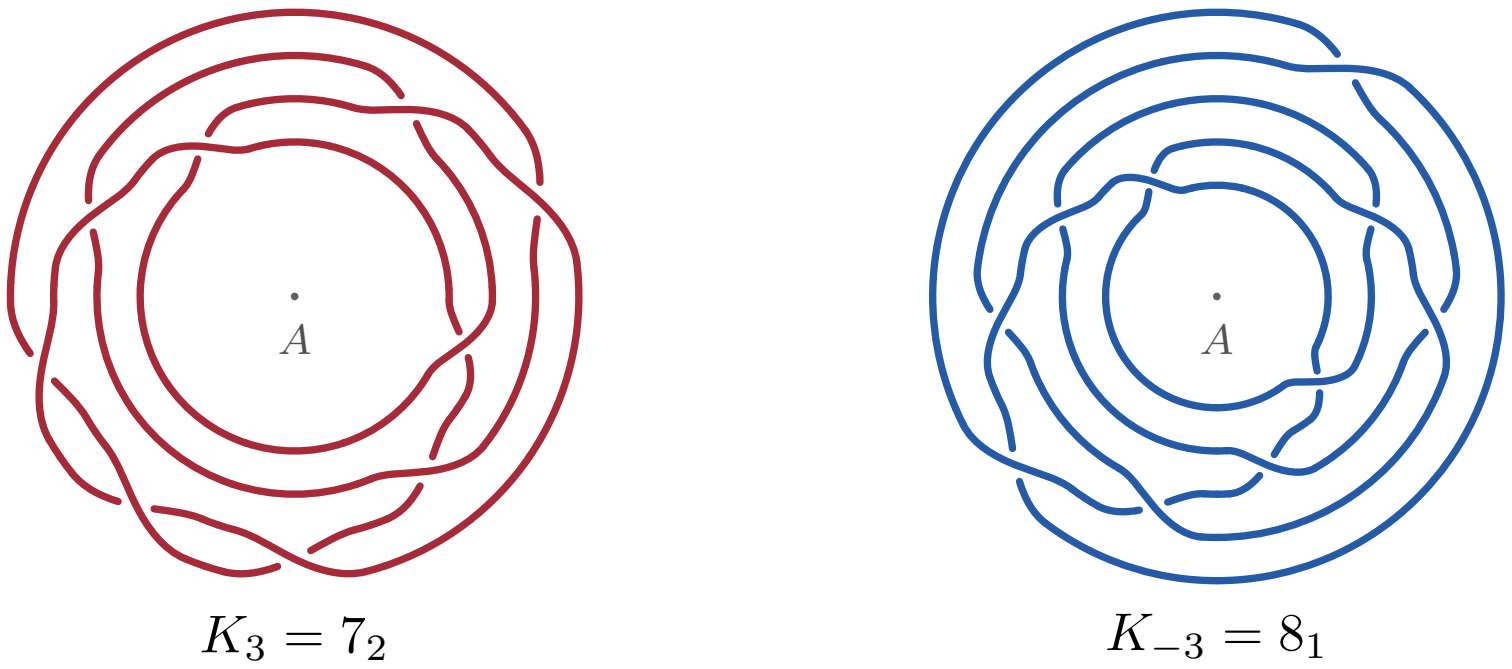
\begin{figure}[bp]
\centering
\begin{tikzpicture}[line cap=round,line join=round,line width=1.38pt]
\begin{scope}[shift={(-3.05,0)},draw={knotRuby}]
  \draw (-257.0000:1.0220) arc[start angle=-257.0000,end angle=-283.0000,radius=1.0220cm];
  \draw (-257.0000:1.3080) arc[start angle=-257.0000,end angle=-283.0000,radius=1.3080cm];
  \draw (-257.0000:1.5940) arc[start angle=-257.0000,end angle=-283.0000,radius=1.5940cm];
  \draw (-257.0000:1.8800) arc[start angle=-257.0000,end angle=-283.0000,radius=1.8800cm];
  \draw (77.0000:1.0220) arc[start angle=77.0000,end angle=39.8889,radius=1.0220cm];
  \draw (77.0000:1.3080) arc[start angle=77.0000,end angle=72.9178,radius=1.3080cm];
  \draw (43.9711:1.3080) arc[start angle=43.9711,end angle=39.8889,radius=1.3080cm];
  \draw (77.0000:1.5940) arc[start angle=77.0000,end angle=72.9178,radius=1.5940cm];
  \draw (43.9711:1.5940) arc[start angle=43.9711,end angle=39.8889,radius=1.5940cm];
  \draw (77.0000:1.8800) arc[start angle=77.0000,end angle=39.8889,radius=1.8800cm];
  \draw (0.4682,1.5237) .. controls (0.5163,1.5089) and (0.5607,1.4822) .. (0.6001,1.4482) .. controls (0.6396,1.4141) and (0.6742,1.3727) .. (0.7044,1.3283);
  \draw (0.8056,1.1431) .. controls (0.8272,1.0972) and (0.8471,1.0530) .. (0.8684,1.0131) .. controls (0.8898,0.9733) and (0.9127,0.9379) .. (0.9414,0.9081);
  \draw (0.3842,1.2503) .. controls (0.4895,1.2179) and (0.6178,1.2395) .. (0.7593,1.2364) .. controls (0.9009,1.2334) and (1.0540,1.2033) .. (1.1472,1.1067);
  \draw (39.8889:1.0220) arc[start angle=39.8889,end angle=2.7778,radius=1.0220cm];
  \draw (39.8889:1.3080) arc[start angle=39.8889,end angle=2.7778,radius=1.3080cm];
  \draw (39.8889:1.5940) arc[start angle=39.8889,end angle=35.8067,radius=1.5940cm];
  \draw (6.8600:1.5940) arc[start angle=6.8600,end angle=2.7778,radius=1.5940cm];
  \draw (39.8889:1.8800) arc[start angle=39.8889,end angle=35.8067,radius=1.8800cm];
  \draw (6.8600:1.8800) arc[start angle=6.8600,end angle=2.7778,radius=1.8800cm];
  \draw (1.5247,1.0999) .. controls (1.5594,1.0518) and (1.5836,0.9962) .. (1.5991,0.9374) .. controls (1.6146,0.8787) and (1.6214,0.8167) .. (1.6225,0.7549);
  \draw (1.6046,0.5126) .. controls (1.5969,0.4542) and (1.5883,0.3983) .. (1.5833,0.3448) .. controls (1.5782,0.2914) and (1.5766,0.2404) .. (1.5826,0.1904);
  \draw (1.2927,0.9326) .. controls (1.3713,0.8237) and (1.4982,0.7421) .. (1.6180,0.6319) .. controls (1.7378,0.5217) and (1.8476,0.3817) .. (1.8665,0.2246);
  \draw (2.7778:1.0220) arc[start angle=2.7778,end angle=-1.3044,radius=1.0220cm];
  \draw (-30.2511:1.0220) arc[start angle=-30.2511,end angle=-34.3333,radius=1.0220cm];
  \draw (2.7778:1.3080) arc[start angle=2.7778,end angle=-1.3044,radius=1.3080cm];
  \draw (-30.2511:1.3080) arc[start angle=-30.2511,end angle=-34.3333,radius=1.3080cm];
  \draw (2.7778:1.5940) arc[start angle=2.7778,end angle=-34.3333,radius=1.5940cm];
  \draw (2.7778:1.8800) arc[start angle=2.7778,end angle=-34.3333,radius=1.8800cm];
  \draw (1.0217,-0.0233) .. controls (1.0210,-0.0555) and (1.0288,-0.0881) .. (1.0412,-0.1229) .. controls (1.0535,-0.1577) and (1.0704,-0.1947) .. (1.0875,-0.2343);
  \draw (1.1484,-0.4043) .. controls (1.1594,-0.4489) and (1.1654,-0.4945) .. (1.1632,-0.5381) .. controls (1.1610,-0.5816) and (1.1507,-0.6233) .. (1.1299,-0.6590);
  \draw (1.3077,-0.0298) .. controls (1.3052,-0.1399) and (1.2166,-0.2418) .. (1.1211,-0.3168) .. controls (1.0256,-0.3917) and (0.9262,-0.4405) .. (0.8828,-0.5149);
  \draw (-34.3333:1.0220) arc[start angle=-34.3333,end angle=-71.4444,radius=1.0220cm];
  \draw (-34.3333:1.3080) arc[start angle=-34.3333,end angle=-38.4156,radius=1.3080cm];
  \draw (-67.3622:1.3080) arc[start angle=-67.3622,end angle=-71.4444,radius=1.3080cm];
  \draw (-34.3333:1.5940) arc[start angle=-34.3333,end angle=-38.4156,radius=1.5940cm];
  \draw (-67.3622:1.5940) arc[start angle=-67.3622,end angle=-71.4444,radius=1.5940cm];
  \draw (-34.3333:1.8800) arc[start angle=-34.3333,end angle=-71.4444,radius=1.8800cm];
  \draw (1.0249,-0.8127) .. controls (0.9992,-0.8451) and (0.9798,-0.8826) .. (0.9624,-0.9243) .. controls (0.9450,-0.9660) and (0.9296,-1.0119) .. (0.9125,-1.0598);
  \draw (0.8297,-1.2539) .. controls (0.8040,-1.3010) and (0.7735,-1.3456) .. (0.7375,-1.3833) .. controls (0.7015,-1.4210) and (0.6600,-1.4518) .. (0.6135,-1.4712);
  \draw (1.2489,-0.9904) .. controls (1.1655,-1.0956) and (1.0161,-1.1404) .. (0.8755,-1.1571) .. controls (0.7349,-1.1738) and (0.6051,-1.1648) .. (0.5035,-1.2072);
  \draw (-71.4444:1.0220) arc[start angle=-71.4444,end angle=-108.5556,radius=1.0220cm];
  \draw (-71.4444:1.3080) arc[start angle=-71.4444,end angle=-108.5556,radius=1.3080cm];
  \draw (-71.4444:1.5940) arc[start angle=-71.4444,end angle=-75.5267,radius=1.5940cm];
  \draw (-104.4733:1.5940) arc[start angle=-104.4733,end angle=-108.5556,radius=1.5940cm];
  \draw (-71.4444:1.8800) arc[start angle=-71.4444,end angle=-75.5267,radius=1.8800cm];
  \draw (-104.4733:1.8800) arc[start angle=-104.4733,end angle=-108.5556,radius=1.8800cm];
  \draw (0.3984,-1.5434) .. controls (0.3497,-1.5560) and (0.3027,-1.5761) .. (0.2548,-1.6002) .. controls (0.2068,-1.6244) and (0.1578,-1.6527) .. (0.1063,-1.6811);
  \draw (-0.1129,-1.7859) .. controls (-0.1709,-1.8075) and (-0.2311,-1.8236) .. (-0.2914,-1.8306) .. controls (-0.3518,-1.8375) and (-0.4124,-1.8352) .. (-0.4699,-1.8203);
  \draw (0.4699,-1.8203) .. controls (0.3166,-1.8599) and (0.1463,-1.8085) .. (-0.0000,-1.7370) .. controls (-0.1463,-1.6655) and (-0.2684,-1.5770) .. (-0.3984,-1.5434);
  \draw (-108.5556:1.0220) arc[start angle=-108.5556,end angle=-145.6667,radius=1.0220cm];
  \draw (-108.5556:1.3080) arc[start angle=-108.5556,end angle=-145.6667,radius=1.3080cm];
  \draw (-108.5556:1.5940) arc[start angle=-108.5556,end angle=-112.6378,radius=1.5940cm];
  \draw (-141.5844:1.5940) arc[start angle=-141.5844,end angle=-145.6667,radius=1.5940cm];
  \draw (-108.5556:1.8800) arc[start angle=-108.5556,end angle=-112.6378,radius=1.8800cm];
  \draw (-141.5844:1.8800) arc[start angle=-141.5844,end angle=-145.6667,radius=1.8800cm];
  \draw (-0.6135,-1.4712) .. controls (-0.6600,-1.4518) and (-0.7095,-1.4395) .. (-0.7624,-1.4299) .. controls (-0.8152,-1.4202) and (-0.8713,-1.4132) .. (-0.9296,-1.4048);
  \draw (-1.1676,-1.3561) .. controls (-1.2269,-1.3383) and (-1.2846,-1.3149) .. (-1.3369,-1.2840) .. controls (-1.3892,-1.2531) and (-1.4361,-1.2147) .. (-1.4730,-1.1682);
  \draw (-0.7236,-1.7352) .. controls (-0.8697,-1.6742) and (-0.9745,-1.5305) .. (-1.0480,-1.3852) .. controls (-1.1215,-1.2399) and (-1.1655,-1.0956) .. (-1.2489,-0.9904);
  \draw (-145.6667:1.0220) arc[start angle=-145.6667,end angle=-182.7778,radius=1.0220cm];
  \draw (-145.6667:1.3080) arc[start angle=-145.6667,end angle=-182.7778,radius=1.3080cm];
  \draw (-145.6667:1.5940) arc[start angle=-145.6667,end angle=-149.7489,radius=1.5940cm];
  \draw (-178.6956:1.5940) arc[start angle=-178.6956,end angle=-182.7778,radius=1.5940cm];
  \draw (-145.6667:1.8800) arc[start angle=-145.6667,end angle=-149.7489,radius=1.8800cm];
  \draw (-178.6956:1.8800) arc[start angle=-178.6956,end angle=-182.7778,radius=1.8800cm];
  \draw (-1.3769,-0.8030) .. controls (-1.4023,-0.7596) and (-1.4344,-0.7199) .. (-1.4707,-0.6803) .. controls (-1.5070,-0.6407) and (-1.5475,-0.6012) .. (-1.5889,-0.5594);
  \draw (-1.7494,-0.3769) .. controls (-1.7858,-0.3270) and (-1.8177,-0.2735) .. (-1.8408,-0.2173) .. controls (-1.8639,-0.1611) and (-1.8782,-0.1021) .. (-1.8795,-0.0428);
  \draw (-1.6240,-0.9471) .. controls (-1.7037,-0.8104) and (-1.7006,-0.6325) .. (-1.6716,-0.4723) .. controls (-1.6425,-0.3121) and (-1.5905,-0.1705) .. (-1.5936,-0.0363);
  \draw (-182.7778:1.0220) arc[start angle=-182.7778,end angle=-219.8889,radius=1.0220cm];
  \draw (-182.7778:1.3080) arc[start angle=-182.7778,end angle=-186.8600,radius=1.3080cm];
  \draw (-215.8067:1.3080) arc[start angle=-215.8067,end angle=-219.8889,radius=1.3080cm];
  \draw (-182.7778:1.5940) arc[start angle=-182.7778,end angle=-186.8600,radius=1.5940cm];
  \draw (-215.8067:1.5940) arc[start angle=-215.8067,end angle=-219.8889,radius=1.5940cm];
  \draw (-182.7778:1.8800) arc[start angle=-182.7778,end angle=-219.8889,radius=1.8800cm];
  \draw (-1.2986,0.1562) .. controls (-1.2937,0.1972) and (-1.2968,0.2393) .. (-1.3038,0.2840) .. controls (-1.3108,0.3286) and (-1.3217,0.3758) .. (-1.3322,0.4255);
  \draw (-1.3632,0.6343) .. controls (-1.3659,0.6879) and (-1.3633,0.7418) .. (-1.3524,0.7928) .. controls (-1.3414,0.8437) and (-1.3222,0.8918) .. (-1.2927,0.9326);
  \draw (-1.5826,0.1904) .. controls (-1.5666,0.3237) and (-1.4626,0.4401) .. (-1.3516,0.5279) .. controls (-1.2405,0.6157) and (-1.1252,0.6759) .. (-1.0608,0.7652);
  \draw (-219.8889:1.0220) arc[start angle=-219.8889,end angle=-223.9711,radius=1.0220cm];
  \draw (-252.9178:1.0220) arc[start angle=-252.9178,end angle=-257.0000,radius=1.0220cm];
  \draw (-219.8889:1.3080) arc[start angle=-219.8889,end angle=-223.9711,radius=1.3080cm];
  \draw (-252.9178:1.3080) arc[start angle=-252.9178,end angle=-257.0000,radius=1.3080cm];
  \draw (-219.8889:1.5940) arc[start angle=-219.8889,end angle=-257.0000,radius=1.5940cm];
  \draw (-219.8889:1.8800) arc[start angle=-219.8889,end angle=-257.0000,radius=1.8800cm];
  \draw (-0.7355,0.7096) .. controls (-0.7131,0.7328) and (-0.6968,0.7620) .. (-0.6823,0.7960) .. controls (-0.6678,0.8299) and (-0.6551,0.8686) .. (-0.6409,0.9094);
  \draw (-0.5704,1.0756) .. controls (-0.5482,1.1158) and (-0.5218,1.1534) .. (-0.4907,1.1840) .. controls (-0.4595,1.2146) and (-0.4237,1.2382) .. (-0.3842,1.2503);
  \draw (-0.9414,0.9081) .. controls (-0.8649,0.9874) and (-0.7307,1.0023) .. (-0.6097,0.9927) .. controls (-0.4887,0.9831) and (-0.3825,0.9516) .. (-0.3002,0.9769);
  \fill[black!62] (0,0) circle[radius=0.72pt];
  \node[font=\scriptsize,text=black!68,below=1pt] at (0,0) {$A$};
  \node[font=\small,text=black] at (0,-2.26) {$K_3=7_2$};
\end{scope}
\begin{scope}[shift={(3.05,0)},draw={knotBlue}]
  \draw (-257.0000:0.7360) arc[start angle=-257.0000,end angle=-283.0000,radius=0.7360cm];
  \draw (-257.0000:1.0220) arc[start angle=-257.0000,end angle=-283.0000,radius=1.0220cm];
  \draw (-257.0000:1.3080) arc[start angle=-257.0000,end angle=-283.0000,radius=1.3080cm];
  \draw (-257.0000:1.5940) arc[start angle=-257.0000,end angle=-283.0000,radius=1.5940cm];
  \draw (-257.0000:1.8800) arc[start angle=-257.0000,end angle=-283.0000,radius=1.8800cm];
  \draw (77.0000:0.7360) arc[start angle=77.0000,end angle=43.6000,radius=0.7360cm];
  \draw (77.0000:1.0220) arc[start angle=77.0000,end angle=43.6000,radius=1.0220cm];
  \draw (77.0000:1.3080) arc[start angle=77.0000,end angle=43.6000,radius=1.3080cm];
  \draw (77.0000:1.5940) arc[start angle=77.0000,end angle=73.3260,radius=1.5940cm];
  \draw (47.2740:1.5940) arc[start angle=47.2740,end angle=43.6000,radius=1.5940cm];
  \draw (77.0000:1.8800) arc[start angle=77.0000,end angle=73.3260,radius=1.8800cm];
  \draw (47.2740:1.8800) arc[start angle=47.2740,end angle=43.6000,radius=1.8800cm];
  \draw (0.5394,1.8010) .. controls (0.5906,1.7856) and (0.6381,1.7585) .. (0.6811,1.7239) .. controls (0.7241,1.6894) and (0.7626,1.6474) .. (0.7969,1.6023);
  \draw (0.9164,1.4134) .. controls (0.9429,1.3663) and (0.9677,1.3208) .. (0.9941,1.2796) .. controls (1.0204,1.2385) and (1.0482,1.2017) .. (1.0815,1.1710);
  \draw (0.4574,1.5270) .. controls (0.5731,1.4923) and (0.7108,1.5119) .. (0.8606,1.5088) .. controls (1.0104,1.5057) and (1.1709,1.4777) .. (1.2756,1.3811);
  \draw (43.6000:0.7360) arc[start angle=43.6000,end angle=10.2000,radius=0.7360cm];
  \draw (43.6000:1.0220) arc[start angle=43.6000,end angle=39.9260,radius=1.0220cm];
  \draw (13.8740:1.0220) arc[start angle=13.8740,end angle=10.2000,radius=1.0220cm];
  \draw (43.6000:1.3080) arc[start angle=43.6000,end angle=39.9260,radius=1.3080cm];
  \draw (13.8740:1.3080) arc[start angle=13.8740,end angle=10.2000,radius=1.3080cm];
  \draw (43.6000:1.5940) arc[start angle=43.6000,end angle=10.2000,radius=1.5940cm];
  \draw (43.6000:1.8800) arc[start angle=43.6000,end angle=10.2000,radius=1.8800cm];
  \draw (1.0031,0.8395) .. controls (1.0269,0.8110) and (1.0418,0.7751) .. (1.0493,0.7359) .. controls (1.0568,0.6967) and (1.0571,0.6542) .. (1.0527,0.6116);
  \draw (1.0191,0.4462) .. controls (1.0088,0.4071) and (0.9986,0.3706) .. (0.9927,0.3371) .. controls (0.9868,0.3037) and (0.9852,0.2733) .. (0.9922,0.2451);
  \draw (0.7837,0.6559) .. controls (0.8335,0.5965) and (0.9352,0.5735) .. (1.0389,0.5271) .. controls (1.1427,0.4807) and (1.2461,0.4099) .. (1.2698,0.3136);
  \draw (10.2000:0.7360) arc[start angle=10.2000,end angle=-23.2000,radius=0.7360cm];
  \draw (10.2000:1.0220) arc[start angle=10.2000,end angle=-23.2000,radius=1.0220cm];
  \draw (10.2000:1.3080) arc[start angle=10.2000,end angle=6.5260,radius=1.3080cm];
  \draw (-19.5260:1.3080) arc[start angle=-19.5260,end angle=-23.2000,radius=1.3080cm];
  \draw (10.2000:1.5940) arc[start angle=10.2000,end angle=6.5260,radius=1.5940cm];
  \draw (-19.5260:1.5940) arc[start angle=-19.5260,end angle=-23.2000,radius=1.5940cm];
  \draw (10.2000:1.8800) arc[start angle=10.2000,end angle=-23.2000,radius=1.8800cm];
  \draw (1.5837,0.1812) .. controls (1.5888,0.1362) and (1.5820,0.0899) .. (1.5670,0.0449) .. controls (1.5519,-0.0001) and (1.5286,-0.0438) .. (1.5011,-0.0851);
  \draw (1.3783,-0.2370) .. controls (1.3468,-0.2719) and (1.3165,-0.3047) .. (1.2911,-0.3373) .. controls (1.2657,-0.3698) and (1.2452,-0.4021) .. (1.2328,-0.4372);
  \draw (1.2995,0.1487) .. controls (1.3108,0.0502) and (1.3831,-0.0469) .. (1.4417,-0.1643) .. controls (1.5003,-0.2816) and (1.5427,-0.4189) .. (1.5023,-0.5328);
  \draw (-23.2000:0.7360) arc[start angle=-23.2000,end angle=-26.8740,radius=0.7360cm];
  \draw (-52.9260:0.7360) arc[start angle=-52.9260,end angle=-56.6000,radius=0.7360cm];
  \draw (-23.2000:1.0220) arc[start angle=-23.2000,end angle=-26.8740,radius=1.0220cm];
  \draw (-52.9260:1.0220) arc[start angle=-52.9260,end angle=-56.6000,radius=1.0220cm];
  \draw (-23.2000:1.3080) arc[start angle=-23.2000,end angle=-56.6000,radius=1.3080cm];
  \draw (-23.2000:1.5940) arc[start angle=-23.2000,end angle=-56.6000,radius=1.5940cm];
  \draw (-23.2000:1.8800) arc[start angle=-23.2000,end angle=-56.6000,radius=1.8800cm];
  \draw (0.6565,-0.3327) .. controls (0.6471,-0.3514) and (0.6458,-0.3743) .. (0.6482,-0.4013) .. controls (0.6507,-0.4283) and (0.6570,-0.4594) .. (0.6631,-0.4933);
  \draw (0.6795,-0.6371) .. controls (0.6798,-0.6736) and (0.6758,-0.7093) .. (0.6657,-0.7404) .. controls (0.6555,-0.7714) and (0.6393,-0.7979) .. (0.6161,-0.8154);
  \draw (0.9116,-0.4620) .. controls (0.8766,-0.5311) and (0.7719,-0.5586) .. (0.6743,-0.5638) .. controls (0.5768,-0.5691) and (0.4882,-0.5536) .. (0.4437,-0.5872);
  \draw (-56.6000:0.7360) arc[start angle=-56.6000,end angle=-90.0000,radius=0.7360cm];
  \draw (-56.6000:1.0220) arc[start angle=-56.6000,end angle=-60.2740,radius=1.0220cm];
  \draw (-86.3260:1.0220) arc[start angle=-86.3260,end angle=-90.0000,radius=1.0220cm];
  \draw (-56.6000:1.3080) arc[start angle=-56.6000,end angle=-60.2740,radius=1.3080cm];
  \draw (-86.3260:1.3080) arc[start angle=-86.3260,end angle=-90.0000,radius=1.3080cm];
  \draw (-56.6000:1.5940) arc[start angle=-56.6000,end angle=-90.0000,radius=1.5940cm];
  \draw (-56.6000:1.8800) arc[start angle=-56.6000,end angle=-90.0000,radius=1.8800cm];
  \draw (0.5068,-0.8875) .. controls (0.4815,-0.9019) and (0.4606,-0.9240) .. (0.4404,-0.9514) .. controls (0.4203,-0.9787) and (0.4008,-1.0113) .. (0.3797,-1.0457);
  \draw (0.2831,-1.1841) .. controls (0.2552,-1.2166) and (0.2243,-1.2458) .. (0.1907,-1.2673) .. controls (0.1571,-1.2889) and (0.1209,-1.3029) .. (0.0838,-1.3053);
  \draw (0.6486,-1.1359) .. controls (0.5625,-1.1850) and (0.4399,-1.1590) .. (0.3348,-1.1159) .. controls (0.2297,-1.0727) and (0.1428,-1.0149) .. (0.0655,-1.0199);
  \draw (-90.0000:0.7360) arc[start angle=-90.0000,end angle=-123.4000,radius=0.7360cm];
  \draw (-90.0000:1.0220) arc[start angle=-90.0000,end angle=-123.4000,radius=1.0220cm];
  \draw (-90.0000:1.3080) arc[start angle=-90.0000,end angle=-93.6740,radius=1.3080cm];
  \draw (-119.7260:1.3080) arc[start angle=-119.7260,end angle=-123.4000,radius=1.3080cm];
  \draw (-90.0000:1.5940) arc[start angle=-90.0000,end angle=-93.6740,radius=1.5940cm];
  \draw (-119.7260:1.5940) arc[start angle=-119.7260,end angle=-123.4000,radius=1.5940cm];
  \draw (-90.0000:1.8800) arc[start angle=-90.0000,end angle=-123.4000,radius=1.8800cm];
  \draw (-0.0838,-1.3053) .. controls (-0.1209,-1.3029) and (-0.1587,-1.3090) .. (-0.1986,-1.3195) .. controls (-0.2385,-1.3300) and (-0.2806,-1.3450) .. (-0.3251,-1.3602);
  \draw (-0.5132,-1.4132) .. controls (-0.5619,-1.4223) and (-0.6113,-1.4265) .. (-0.6586,-1.4226) .. controls (-0.7059,-1.4187) and (-0.7511,-1.4067) .. (-0.7904,-1.3842);
  \draw (-0.1021,-1.5907) .. controls (-0.2227,-1.5830) and (-0.3322,-1.4899) .. (-0.4170,-1.3898) .. controls (-0.5017,-1.2897) and (-0.5625,-1.1850) .. (-0.6486,-1.1359);
  \draw (-123.4000:0.7360) arc[start angle=-123.4000,end angle=-156.8000,radius=0.7360cm];
  \draw (-123.4000:1.0220) arc[start angle=-123.4000,end angle=-156.8000,radius=1.0220cm];
  \draw (-123.4000:1.3080) arc[start angle=-123.4000,end angle=-156.8000,radius=1.3080cm];
  \draw (-123.4000:1.5940) arc[start angle=-123.4000,end angle=-127.0740,radius=1.5940cm];
  \draw (-153.1260:1.5940) arc[start angle=-153.1260,end angle=-156.8000,radius=1.5940cm];
  \draw (-123.4000:1.8800) arc[start angle=-123.4000,end angle=-127.0740,radius=1.8800cm];
  \draw (-153.1260:1.8800) arc[start angle=-153.1260,end angle=-156.8000,radius=1.8800cm];
  \draw (-1.1334,-1.5000) .. controls (-1.1760,-1.4678) and (-1.2111,-1.4258) .. (-1.2393,-1.3784) .. controls (-1.2676,-1.3310) and (-1.2890,-1.2783) .. (-1.3054,-1.2240);
  \draw (-1.3516,-1.0054) .. controls (-1.3600,-0.9520) and (-1.3674,-0.9006) .. (-1.3778,-0.8529) .. controls (-1.3881,-0.8051) and (-1.4014,-0.7609) .. (-1.4219,-0.7205);
  \draw (-0.9609,-1.2718) .. controls (-1.0573,-1.1990) and (-1.1933,-1.1693) .. (-1.3326,-1.1142) .. controls (-1.4719,-1.0591) and (-1.6126,-0.9769) .. (-1.6770,-0.8498);
  \draw (-156.8000:0.7360) arc[start angle=-156.8000,end angle=-190.2000,radius=0.7360cm];
  \draw (-156.8000:1.0220) arc[start angle=-156.8000,end angle=-190.2000,radius=1.0220cm];
  \draw (-156.8000:1.3080) arc[start angle=-156.8000,end angle=-160.4740,radius=1.3080cm];
  \draw (-186.5260:1.3080) arc[start angle=-186.5260,end angle=-190.2000,radius=1.3080cm];
  \draw (-156.8000:1.5940) arc[start angle=-156.8000,end angle=-160.4740,radius=1.5940cm];
  \draw (-186.5260:1.5940) arc[start angle=-186.5260,end angle=-190.2000,radius=1.5940cm];
  \draw (-156.8000:1.8800) arc[start angle=-156.8000,end angle=-190.2000,radius=1.8800cm];
  \draw (-1.2328,-0.4372) .. controls (-1.2452,-0.4021) and (-1.2657,-0.3698) .. (-1.2911,-0.3373) .. controls (-1.3165,-0.3047) and (-1.3468,-0.2719) .. (-1.3783,-0.2370);
  \draw (-1.5011,-0.0851) .. controls (-1.5286,-0.0438) and (-1.5519,-0.0001) .. (-1.5670,0.0449) .. controls (-1.5820,0.0899) and (-1.5888,0.1362) .. (-1.5837,0.1812);
  \draw (-1.5023,-0.5328) .. controls (-1.5427,-0.4189) and (-1.5003,-0.2816) .. (-1.4417,-0.1643) .. controls (-1.3831,-0.0469) and (-1.3108,0.0502) .. (-1.2995,0.1487);
  \draw (-190.2000:0.7360) arc[start angle=-190.2000,end angle=-223.6000,radius=0.7360cm];
  \draw (-190.2000:1.0220) arc[start angle=-190.2000,end angle=-193.8740,radius=1.0220cm];
  \draw (-219.9260:1.0220) arc[start angle=-219.9260,end angle=-223.6000,radius=1.0220cm];
  \draw (-190.2000:1.3080) arc[start angle=-190.2000,end angle=-193.8740,radius=1.3080cm];
  \draw (-219.9260:1.3080) arc[start angle=-219.9260,end angle=-223.6000,radius=1.3080cm];
  \draw (-190.2000:1.5940) arc[start angle=-190.2000,end angle=-223.6000,radius=1.5940cm];
  \draw (-190.2000:1.8800) arc[start angle=-190.2000,end angle=-223.6000,radius=1.8800cm];
  \draw (-0.9922,0.2451) .. controls (-0.9852,0.2733) and (-0.9868,0.3037) .. (-0.9927,0.3371) .. controls (-0.9986,0.3706) and (-1.0088,0.4071) .. (-1.0191,0.4462);
  \draw (-1.0527,0.6116) .. controls (-1.0571,0.6542) and (-1.0568,0.6967) .. (-1.0493,0.7359) .. controls (-1.0418,0.7751) and (-1.0269,0.8110) .. (-1.0031,0.8395);
  \draw (-1.2698,0.3136) .. controls (-1.2461,0.4099) and (-1.1427,0.4807) .. (-1.0389,0.5271) .. controls (-0.9352,0.5735) and (-0.8335,0.5965) .. (-0.7837,0.6559);
  \draw (-223.6000:0.7360) arc[start angle=-223.6000,end angle=-227.2740,radius=0.7360cm];
  \draw (-253.3260:0.7360) arc[start angle=-253.3260,end angle=-257.0000,radius=0.7360cm];
  \draw (-223.6000:1.0220) arc[start angle=-223.6000,end angle=-227.2740,radius=1.0220cm];
  \draw (-253.3260:1.0220) arc[start angle=-253.3260,end angle=-257.0000,radius=1.0220cm];
  \draw (-223.6000:1.3080) arc[start angle=-223.6000,end angle=-257.0000,radius=1.3080cm];
  \draw (-223.6000:1.5940) arc[start angle=-223.6000,end angle=-257.0000,radius=1.5940cm];
  \draw (-223.6000:1.8800) arc[start angle=-223.6000,end angle=-257.0000,radius=1.8800cm];
  \draw (-0.4994,0.5407) .. controls (-0.4840,0.5549) and (-0.4748,0.5759) .. (-0.4677,0.6021) .. controls (-0.4606,0.6283) and (-0.4556,0.6596) .. (-0.4496,0.6935);
  \draw (-0.4148,0.8340) .. controls (-0.4023,0.8683) and (-0.3862,0.9004) .. (-0.3658,0.9260) .. controls (-0.3455,0.9515) and (-0.3211,0.9707) .. (-0.2932,0.9790);
  \draw (-0.6934,0.7508) .. controls (-0.6365,0.8033) and (-0.5288,0.7926) .. (-0.4355,0.7635) .. controls (-0.3422,0.7344) and (-0.2646,0.6890) .. (-0.2112,0.7051);
  \fill[black!62] (0,0) circle[radius=0.72pt];
  \node[font=\scriptsize,text=black!68,below=1pt] at (0,0) {$A$};
  \node[font=\small,text=black] at (0,-2.26) {$K_{-3}=8_1$};
\end{scope}
\end{tikzpicture}
\caption{The closures representing $7_2$ and $8_1$ use four and five
moving strands, respectively. The representatives are shown up to
mirror image, with the crossing convention of Figure~\ref{fig:knot-gallery}.}
\label{fig:higher-classical-knots}
\end{figure}

Figure~\ref{fig:higher-classical-knots} shows the four-strand
and five-strand representatives of $K_3$ and $K_{-3}$.

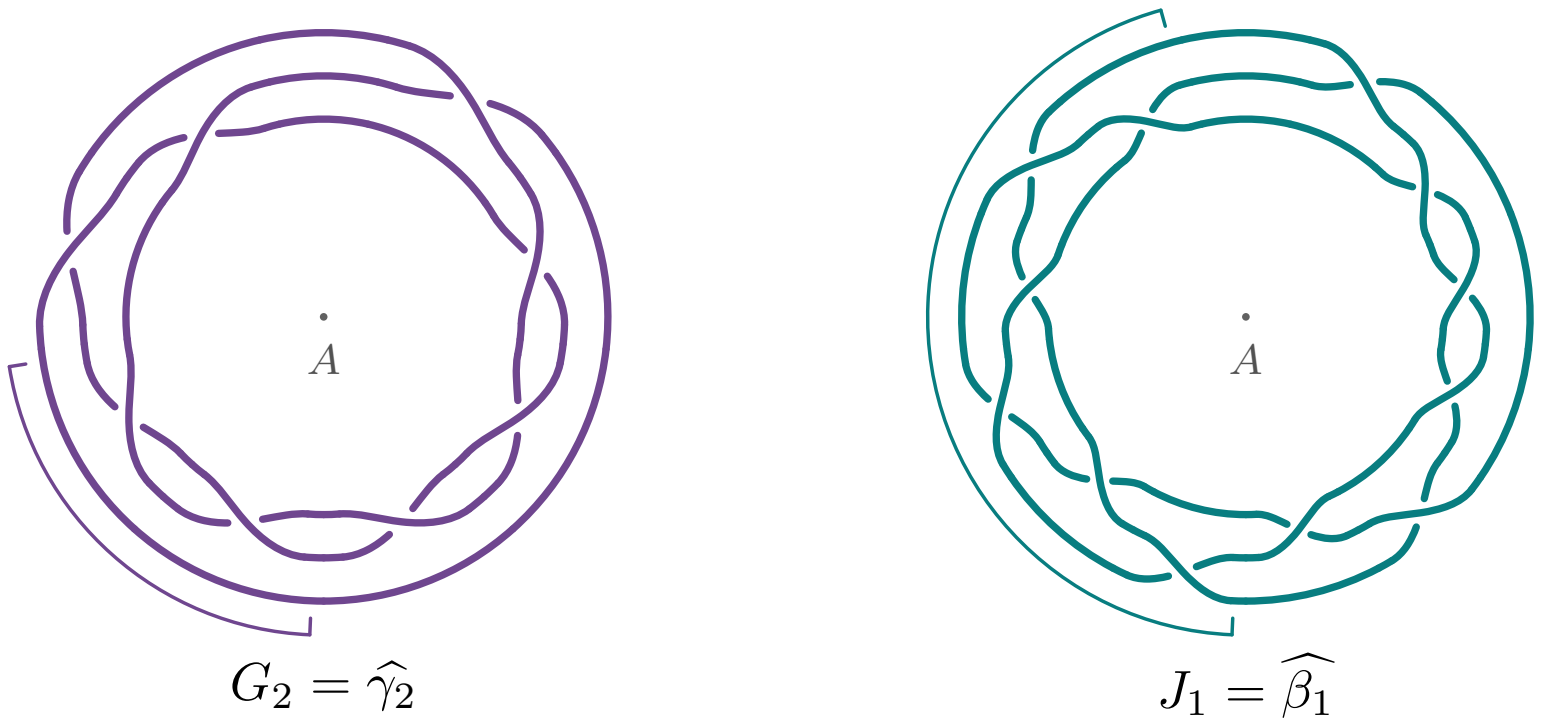
\begin{figure}[htbp]
\centering
\begin{tikzpicture}[line cap=round,line join=round,line width=1.38pt]
\begin{scope}[shift={(-3.05,0)},draw={knotPurple}]
  \draw (-257.0000:1.3080) arc[start angle=-257.0000,end angle=-283.0000,radius=1.3080cm];
  \draw (-257.0000:1.5940) arc[start angle=-257.0000,end angle=-283.0000,radius=1.5940cm];
  \draw (-257.0000:1.8800) arc[start angle=-257.0000,end angle=-283.0000,radius=1.8800cm];
  \draw (77.0000:1.3080) arc[start angle=77.0000,end angle=35.2500,radius=1.3080cm];
  \draw (77.0000:1.5940) arc[start angle=77.0000,end angle=72.4075,radius=1.5940cm];
  \draw (39.8425:1.5940) arc[start angle=39.8425,end angle=35.2500,radius=1.5940cm];
  \draw (77.0000:1.8800) arc[start angle=77.0000,end angle=72.4075,radius=1.8800cm];
  \draw (39.8425:1.8800) arc[start angle=39.8425,end angle=35.2500,radius=1.8800cm];
  \draw (0.4818,1.5194) .. controls (0.5358,1.5023) and (0.5920,1.4919) .. (0.6513,1.4838) .. controls (0.7105,1.4756) and (0.7728,1.4696) .. (0.8373,1.4617);
  \draw (1.1004,1.4112) .. controls (1.1660,1.3919) and (1.2301,1.3663) .. (1.2888,1.3322) .. controls (1.3475,1.2982) and (1.4007,1.2558) .. (1.4435,1.2045);
  \draw (0.5682,1.7921) .. controls (0.7380,1.7382) and (0.8714,1.5932) .. (0.9682,1.4422) .. controls (1.0649,1.2911) and (1.1271,1.1372) .. (1.2239,1.0212);
  \draw (35.2500:1.3080) arc[start angle=35.2500,end angle=30.6575,radius=1.3080cm];
  \draw (-1.9075:1.3080) arc[start angle=-1.9075,end angle=-6.5000,radius=1.3080cm];
  \draw (35.2500:1.5940) arc[start angle=35.2500,end angle=30.6575,radius=1.5940cm];
  \draw (-1.9075:1.5940) arc[start angle=-1.9075,end angle=-6.5000,radius=1.5940cm];
  \draw (35.2500:1.8800) arc[start angle=35.2500,end angle=-6.5000,radius=1.8800cm];
  \draw (1.1252,0.6670) .. controls (1.1489,0.6270) and (1.1792,0.5908) .. (1.2137,0.5545) .. controls (1.2483,0.5181) and (1.2871,0.4817) .. (1.3266,0.4425);
  \draw (1.4793,0.2689) .. controls (1.5135,0.2209) and (1.5430,0.1691) .. (1.5634,0.1148) .. controls (1.5838,0.0604) and (1.5950,0.0035) .. (1.5931,-0.0531);
  \draw (1.3712,0.8128) .. controls (1.4482,0.6829) and (1.4407,0.5111) .. (1.4056,0.3602) .. controls (1.3704,0.2093) and (1.3114,0.0803) .. (1.3073,-0.0435);
  \draw (-6.5000:1.3080) arc[start angle=-6.5000,end angle=-11.0925,radius=1.3080cm];
  \draw (-43.6575:1.3080) arc[start angle=-43.6575,end angle=-48.2500,radius=1.3080cm];
  \draw (-6.5000:1.5940) arc[start angle=-6.5000,end angle=-11.0925,radius=1.5940cm];
  \draw (-43.6575:1.5940) arc[start angle=-43.6575,end angle=-48.2500,radius=1.5940cm];
  \draw (-6.5000:1.8800) arc[start angle=-6.5000,end angle=-48.2500,radius=1.8800cm];
  \draw (1.2836,-0.2517) .. controls (1.2746,-0.2972) and (1.2731,-0.3444) .. (1.2747,-0.3946) .. controls (1.2763,-0.4447) and (1.2810,-0.4977) .. (1.2844,-0.5533);
  \draw (1.2827,-0.7844) .. controls (1.2763,-0.8430) and (1.2638,-0.9013) .. (1.2428,-0.9554) .. controls (1.2218,-1.0095) and (1.1923,-1.0594) .. (1.1532,-1.1004);
  \draw (1.5642,-0.3067) .. controls (1.5352,-0.4549) and (1.4152,-0.5780) .. (1.2885,-0.6672) .. controls (1.1618,-0.7564) and (1.0318,-0.8133) .. (0.9463,-0.9030);
  \draw (-48.2500:1.3080) arc[start angle=-48.2500,end angle=-52.8425,radius=1.3080cm];
  \draw (-85.4075:1.3080) arc[start angle=-85.4075,end angle=-90.0000,radius=1.3080cm];
  \draw (-48.2500:1.5940) arc[start angle=-48.2500,end angle=-52.8425,radius=1.5940cm];
  \draw (-85.4075:1.5940) arc[start angle=-85.4075,end angle=-90.0000,radius=1.5940cm];
  \draw (-48.2500:1.8800) arc[start angle=-48.2500,end angle=-90.0000,radius=1.8800cm];
  \draw (0.7900,-1.0424) .. controls (0.7530,-1.0705) and (0.7205,-1.1047) .. (0.6883,-1.1432) .. controls (0.6561,-1.1816) and (0.6243,-1.2243) .. (0.5898,-1.2680);
  \draw (0.4347,-1.4393) .. controls (0.3908,-1.4788) and (0.3427,-1.5140) .. (0.2910,-1.5404) .. controls (0.2393,-1.5668) and (0.1841,-1.5843) .. (0.1276,-1.5889);
  \draw (0.9628,-1.2704) .. controls (0.8424,-1.3616) and (0.6709,-1.3736) .. (0.5170,-1.3558) .. controls (0.3631,-1.3379) and (0.2282,-1.2939) .. (0.1047,-1.3038);
  \draw (-90.0000:1.3080) arc[start angle=-90.0000,end angle=-94.5925,radius=1.3080cm];
  \draw (-127.1575:1.3080) arc[start angle=-127.1575,end angle=-131.7500,radius=1.3080cm];
  \draw (-90.0000:1.5940) arc[start angle=-90.0000,end angle=-94.5925,radius=1.5940cm];
  \draw (-127.1575:1.5940) arc[start angle=-127.1575,end angle=-131.7500,radius=1.5940cm];
  \draw (-90.0000:1.8800) arc[start angle=-90.0000,end angle=-131.7500,radius=1.8800cm];
  \draw (-0.1047,-1.3038) .. controls (-0.1510,-1.3001) and (-0.1981,-1.3039) .. (-0.2477,-1.3112) .. controls (-0.2973,-1.3185) and (-0.3495,-1.3291) .. (-0.4043,-1.3388);
  \draw (-0.6341,-1.3632) .. controls (-0.6931,-1.3635) and (-0.7525,-1.3577) .. (-0.8086,-1.3430) .. controls (-0.8647,-1.3282) and (-0.9177,-1.3046) .. (-0.9628,-1.2704);
  \draw (-0.1276,-1.5889) .. controls (-0.2781,-1.5768) and (-0.4141,-1.4715) .. (-0.5170,-1.3558) .. controls (-0.6200,-1.2400) and (-0.6913,-1.1173) .. (-0.7900,-1.0424);
  \draw (-131.7500:1.3080) arc[start angle=-131.7500,end angle=-136.3425,radius=1.3080cm];
  \draw (-168.9075:1.3080) arc[start angle=-168.9075,end angle=-173.5000,radius=1.3080cm];
  \draw (-131.7500:1.5940) arc[start angle=-131.7500,end angle=-136.3425,radius=1.5940cm];
  \draw (-168.9075:1.5940) arc[start angle=-168.9075,end angle=-173.5000,radius=1.5940cm];
  \draw (-131.7500:1.8800) arc[start angle=-131.7500,end angle=-173.5000,radius=1.8800cm];
  \draw (-0.9463,-0.9030) .. controls (-0.9784,-0.8694) and (-1.0161,-0.8409) .. (-1.0579,-0.8133) .. controls (-1.0998,-0.7857) and (-1.1457,-0.7588) .. (-1.1931,-0.7296);
  \draw (-1.3808,-0.5948) .. controls (-1.4251,-0.5557) and (-1.4654,-0.5119) .. (-1.4975,-0.4635) .. controls (-1.5296,-0.4151) and (-1.5533,-0.3622) .. (-1.5642,-0.3067);
  \draw (-1.1532,-1.1004) .. controls (-1.2575,-0.9912) and (-1.2888,-0.8221) .. (-1.2885,-0.6672) .. controls (-1.2882,-0.5123) and (-1.2597,-0.3732) .. (-1.2836,-0.2517);
  \draw (-173.5000:1.3080) arc[start angle=-173.5000,end angle=-215.2500,radius=1.3080cm];
  \draw (-173.5000:1.5940) arc[start angle=-173.5000,end angle=-178.0925,radius=1.5940cm];
  \draw (-210.6575:1.5940) arc[start angle=-210.6575,end angle=-215.2500,radius=1.5940cm];
  \draw (-173.5000:1.8800) arc[start angle=-173.5000,end angle=-178.0925,radius=1.8800cm];
  \draw (-210.6575:1.8800) arc[start angle=-210.6575,end angle=-215.2500,radius=1.8800cm];
  \draw (-1.5931,-0.0531) .. controls (-1.5950,0.0035) and (-1.6040,0.0600) .. (-1.6160,0.1186) .. controls (-1.6281,0.1772) and (-1.6433,0.2379) .. (-1.6573,0.3013);
  \draw (-1.6976,0.5662) .. controls (-1.7013,0.6345) and (-1.6985,0.7035) .. (-1.6860,0.7702) .. controls (-1.6735,0.8369) and (-1.6513,0.9012) .. (-1.6172,0.9586);
  \draw (-1.8790,-0.0626) .. controls (-1.8849,0.1154) and (-1.7927,0.2896) .. (-1.6826,0.4312) .. controls (-1.5725,0.5729) and (-1.4482,0.6829) .. (-1.3712,0.8128);
  \draw (-215.2500:1.3080) arc[start angle=-215.2500,end angle=-219.8425,radius=1.3080cm];
  \draw (-252.4075:1.3080) arc[start angle=-252.4075,end angle=-257.0000,radius=1.3080cm];
  \draw (-215.2500:1.5940) arc[start angle=-215.2500,end angle=-219.8425,radius=1.5940cm];
  \draw (-252.4075:1.5940) arc[start angle=-252.4075,end angle=-257.0000,radius=1.5940cm];
  \draw (-215.2500:1.8800) arc[start angle=-215.2500,end angle=-257.0000,radius=1.8800cm];
  \draw (-1.2239,1.0212) .. controls (-1.1876,1.0647) and (-1.1413,1.0997) .. (-1.0900,1.1267) .. controls (-1.0386,1.1536) and (-0.9821,1.1726) .. (-0.9245,1.1857);
  \draw (-0.6951,1.2135) .. controls (-0.6395,1.2164) and (-0.5863,1.2178) .. (-0.5363,1.2219) .. controls (-0.4864,1.2260) and (-0.4396,1.2328) .. (-0.3953,1.2468);
  \draw (-1.0043,0.8380) .. controls (-0.9249,0.9331) and (-0.8830,1.0687) .. (-0.8088,1.2047) .. controls (-0.7345,1.3407) and (-0.6257,1.4738) .. (-0.4818,1.5194);
  \fill[black!62] (0,0) circle[radius=0.72pt];
  \node[font=\scriptsize,text=black!68,below=1pt] at (0,0) {$A$};
  \node[font=\small,text=black] at (0,-2.44) {$G_2=\widehat{\gamma_2}$};
  \draw[knotPurple,line width=0.65pt] (-92.5000:2.1050) arc[start angle=-92.5000,end angle=-171.0000,radius=2.1050cm];
  \draw[knotPurple,line width=0.65pt] (-92.5000:1.9950) -- (-92.5000:2.1050);
  \draw[knotPurple,line width=0.65pt] (-171.0000:1.9950) -- (-171.0000:2.1050);
\end{scope}
\begin{scope}[shift={(3.05,0)},draw={knotTeal}]
  \draw (-257.0000:1.3080) arc[start angle=-257.0000,end angle=-283.0000,radius=1.3080cm];
  \draw (-257.0000:1.5940) arc[start angle=-257.0000,end angle=-283.0000,radius=1.5940cm];
  \draw (-257.0000:1.8800) arc[start angle=-257.0000,end angle=-283.0000,radius=1.8800cm];
  \draw (77.0000:1.3080) arc[start angle=77.0000,end angle=49.1667,radius=1.3080cm];
  \draw (77.0000:1.5940) arc[start angle=77.0000,end angle=73.9383,radius=1.5940cm];
  \draw (52.2283:1.5940) arc[start angle=52.2283,end angle=49.1667,radius=1.5940cm];
  \draw (77.0000:1.8800) arc[start angle=77.0000,end angle=73.9383,radius=1.8800cm];
  \draw (52.2283:1.8800) arc[start angle=52.2283,end angle=49.1667,radius=1.8800cm];
  \draw (0.4410,1.5318) .. controls (0.4773,1.5213) and (0.5161,1.5193) .. (0.5577,1.5214) .. controls (0.5994,1.5235) and (0.6439,1.5299) .. (0.6906,1.5364);
  \draw (0.8847,1.5555) .. controls (0.9340,1.5564) and (0.9829,1.5529) .. (1.0285,1.5421) .. controls (1.0741,1.5313) and (1.1163,1.5133) .. (1.1515,1.4861);
  \draw (0.5201,1.8066) .. controls (0.6342,1.7738) and (0.7209,1.6622) .. (0.7863,1.5488) .. controls (0.8518,1.4354) and (0.8968,1.3216) .. (0.9764,1.2600);
  \draw (49.1667:1.3080) arc[start angle=49.1667,end angle=46.1050,radius=1.3080cm];
  \draw (24.3950:1.3080) arc[start angle=24.3950,end angle=21.3333,radius=1.3080cm];
  \draw (49.1667:1.5940) arc[start angle=49.1667,end angle=46.1050,radius=1.5940cm];
  \draw (24.3950:1.5940) arc[start angle=24.3950,end angle=21.3333,radius=1.5940cm];
  \draw (49.1667:1.8800) arc[start angle=49.1667,end angle=21.3333,radius=1.8800cm];
  \draw (0.9069,0.9426) .. controls (0.9292,0.9211) and (0.9578,0.9060) .. (0.9911,0.8935) .. controls (1.0244,0.8809) and (1.0624,0.8709) .. (1.1026,0.8603);
  \draw (1.2675,0.8086) .. controls (1.3079,0.7921) and (1.3460,0.7720) .. (1.3781,0.7472) .. controls (1.4101,0.7223) and (1.4361,0.6927) .. (1.4517,0.6584);
  \draw (1.1052,1.1487) .. controls (1.1777,1.0789) and (1.1905,0.9535) .. (1.1849,0.8374) .. controls (1.1794,0.7213) and (1.1571,0.6155) .. (1.1912,0.5402);
  \draw (21.3333:1.3080) arc[start angle=21.3333,end angle=18.2717,radius=1.3080cm];
  \draw (-3.4383:1.3080) arc[start angle=-3.4383,end angle=-6.5000,radius=1.3080cm];
  \draw (21.3333:1.5940) arc[start angle=21.3333,end angle=18.2717,radius=1.5940cm];
  \draw (-3.4383:1.5940) arc[start angle=-3.4383,end angle=-6.5000,radius=1.5940cm];
  \draw (21.3333:1.8800) arc[start angle=21.3333,end angle=-6.5000,radius=1.8800cm];
  \draw (1.2421,0.4101) .. controls (1.2518,0.3807) and (1.2700,0.3540) .. (1.2936,0.3274) .. controls (1.3172,0.3007) and (1.3461,0.2742) .. (1.3767,0.2460);
  \draw (1.4984,0.1233) .. controls (1.5264,0.0898) and (1.5508,0.0542) .. (1.5675,0.0173) .. controls (1.5843,-0.0196) and (1.5934,-0.0579) .. (1.5911,-0.0956);
  \draw (1.5136,0.4998) .. controls (1.5452,0.4042) and (1.4979,0.2874) .. (1.4389,0.1873) .. controls (1.3798,0.0872) and (1.3106,0.0040) .. (1.3056,-0.0784);
  \draw (-6.5000:1.3080) arc[start angle=-6.5000,end angle=-9.5617,radius=1.3080cm];
  \draw (-31.2717:1.3080) arc[start angle=-31.2717,end angle=-34.3333,radius=1.3080cm];
  \draw (-6.5000:1.5940) arc[start angle=-6.5000,end angle=-9.5617,radius=1.5940cm];
  \draw (-31.2717:1.5940) arc[start angle=-31.2717,end angle=-34.3333,radius=1.5940cm];
  \draw (-6.5000:1.8800) arc[start angle=-6.5000,end angle=-34.3333,radius=1.8800cm];
  \draw (1.2898,-0.2173) .. controls (1.2847,-0.2478) and (1.2884,-0.2799) .. (1.2968,-0.3145) .. controls (1.3052,-0.3491) and (1.3184,-0.3861) .. (1.3323,-0.4253);
  \draw (1.3826,-0.5906) .. controls (1.3918,-0.6332) and (1.3967,-0.6761) .. (1.3942,-0.7166) .. controls (1.3918,-0.7571) and (1.3820,-0.7952) .. (1.3624,-0.8274);
  \draw (1.5719,-0.2648) .. controls (1.5551,-0.3640) and (1.4588,-0.4452) .. (1.3598,-0.5062) .. controls (1.2609,-0.5671) and (1.1608,-0.6084) .. (1.1180,-0.6790);
  \draw (-34.3333:1.3080) arc[start angle=-34.3333,end angle=-62.1667,radius=1.3080cm];
  \draw (-34.3333:1.5940) arc[start angle=-34.3333,end angle=-37.3950,radius=1.5940cm];
  \draw (-59.1050:1.5940) arc[start angle=-59.1050,end angle=-62.1667,radius=1.5940cm];
  \draw (-34.3333:1.8800) arc[start angle=-34.3333,end angle=-37.3950,radius=1.8800cm];
  \draw (-59.1050:1.8800) arc[start angle=-59.1050,end angle=-62.1667,radius=1.8800cm];
  \draw (1.2664,-0.9680) .. controls (1.2435,-0.9980) and (1.2274,-1.0334) .. (1.2142,-1.0730) .. controls (1.2011,-1.1126) and (1.1908,-1.1563) .. (1.1799,-1.2022);
  \draw (1.1271,-1.3900) .. controls (1.1100,-1.4362) and (1.0889,-1.4805) .. (1.0623,-1.5190) .. controls (1.0357,-1.5576) and (1.0035,-1.5904) .. (0.9653,-1.6132);
  \draw (1.4936,-1.1417) .. controls (1.4215,-1.2361) and (1.2861,-1.2762) .. (1.1566,-1.2959) .. controls (1.0272,-1.3156) and (0.9048,-1.3161) .. (0.8185,-1.3678);
  \draw (-62.1667:1.3080) arc[start angle=-62.1667,end angle=-65.2283,radius=1.3080cm];
  \draw (-86.9383:1.3080) arc[start angle=-86.9383,end angle=-90.0000,radius=1.3080cm];
  \draw (-62.1667:1.5940) arc[start angle=-62.1667,end angle=-65.2283,radius=1.5940cm];
  \draw (-86.9383:1.5940) arc[start angle=-86.9383,end angle=-90.0000,radius=1.5940cm];
  \draw (-62.1667:1.8800) arc[start angle=-62.1667,end angle=-90.0000,radius=1.8800cm];
  \draw (0.6679,-1.4473) .. controls (0.6336,-1.4631) and (0.5946,-1.4686) .. (0.5541,-1.4664) .. controls (0.5136,-1.4642) and (0.4716,-1.4545) .. (0.4303,-1.4406);
  \draw (0.2717,-1.3718) .. controls (0.2343,-1.3536) and (0.1991,-1.3364) .. (0.1657,-1.3241) .. controls (0.1323,-1.3118) and (0.1008,-1.3045) .. (0.0699,-1.3061);
  \draw (0.5481,-1.1876) .. controls (0.4731,-1.2223) and (0.4207,-1.3170) .. (0.3490,-1.4084) .. controls (0.2772,-1.4998) and (0.1857,-1.5863) .. (0.0851,-1.5917);
  \draw (-90.0000:1.3080) arc[start angle=-90.0000,end angle=-117.8333,radius=1.3080cm];
  \draw (-90.0000:1.5940) arc[start angle=-90.0000,end angle=-93.0617,radius=1.5940cm];
  \draw (-114.7717:1.5940) arc[start angle=-114.7717,end angle=-117.8333,radius=1.5940cm];
  \draw (-90.0000:1.8800) arc[start angle=-90.0000,end angle=-93.0617,radius=1.8800cm];
  \draw (-114.7717:1.8800) arc[start angle=-114.7717,end angle=-117.8333,radius=1.8800cm];
  \draw (-0.0851,-1.5917) .. controls (-0.1228,-1.5897) and (-0.1611,-1.5964) .. (-0.2012,-1.6079) .. controls (-0.2413,-1.6193) and (-0.2833,-1.6355) .. (-0.3273,-1.6524);
  \draw (-0.5122,-1.7147) .. controls (-0.5600,-1.7266) and (-0.6084,-1.7342) .. (-0.6552,-1.7339) .. controls (-0.7021,-1.7337) and (-0.7473,-1.7257) .. (-0.7877,-1.7070);
  \draw (-0.1004,-1.8773) .. controls (-0.2190,-1.8710) and (-0.3285,-1.7818) .. (-0.4178,-1.6860) .. controls (-0.5070,-1.5902) and (-0.5765,-1.4895) .. (-0.6679,-1.4473);
  \draw (-117.8333:1.3080) arc[start angle=-117.8333,end angle=-120.8950,radius=1.3080cm];
  \draw (-142.6050:1.3080) arc[start angle=-142.6050,end angle=-145.6667,radius=1.3080cm];
  \draw (-117.8333:1.5940) arc[start angle=-117.8333,end angle=-120.8950,radius=1.5940cm];
  \draw (-142.6050:1.5940) arc[start angle=-142.6050,end angle=-145.6667,radius=1.5940cm];
  \draw (-117.8333:1.8800) arc[start angle=-117.8333,end angle=-145.6667,radius=1.8800cm];
  \draw (-0.6716,-1.1224) .. controls (-0.6982,-1.1065) and (-0.7295,-1.0983) .. (-0.7647,-1.0935) .. controls (-0.8000,-1.0888) and (-0.8392,-1.0876) .. (-0.8808,-1.0863);
  \draw (-1.0531,-1.0730) .. controls (-1.0962,-1.0660) and (-1.1379,-1.0550) .. (-1.1747,-1.0380) .. controls (-1.2115,-1.0210) and (-1.2435,-0.9980) .. (-1.2664,-0.9680);
  \draw (-0.8185,-1.3678) .. controls (-0.9048,-1.3161) and (-0.9454,-1.1969) .. (-0.9662,-1.0825) .. controls (-0.9869,-0.9682) and (-0.9890,-0.8600) .. (-1.0392,-0.7944);
  \draw (-145.6667:1.3080) arc[start angle=-145.6667,end angle=-173.5000,radius=1.3080cm];
  \draw (-145.6667:1.5940) arc[start angle=-145.6667,end angle=-148.7283,radius=1.5940cm];
  \draw (-170.4383:1.5940) arc[start angle=-170.4383,end angle=-173.5000,radius=1.5940cm];
  \draw (-145.6667:1.8800) arc[start angle=-145.6667,end angle=-148.7283,radius=1.8800cm];
  \draw (-170.4383:1.8800) arc[start angle=-170.4383,end angle=-173.5000,radius=1.8800cm];
  \draw (-1.3624,-0.8274) .. controls (-1.3820,-0.7952) and (-1.4091,-0.7674) .. (-1.4412,-0.7407) .. controls (-1.4733,-0.7140) and (-1.5103,-0.6885) .. (-1.5491,-0.6617);
  \draw (-1.7048,-0.5442) .. controls (-1.7416,-0.5114) and (-1.7752,-0.4757) .. (-1.8014,-0.4369) .. controls (-1.8276,-0.3981) and (-1.8465,-0.3562) .. (-1.8539,-0.3123);
  \draw (-1.6069,-0.9759) .. controls (-1.6685,-0.8744) and (-1.6566,-0.7337) .. (-1.6279,-0.6059) .. controls (-1.5991,-0.4782) and (-1.5551,-0.3640) .. (-1.5719,-0.2648);
  \draw (-173.5000:1.3080) arc[start angle=-173.5000,end angle=-176.5617,radius=1.3080cm];
  \draw (-198.2717:1.3080) arc[start angle=-198.2717,end angle=-201.3333,radius=1.3080cm];
  \draw (-173.5000:1.5940) arc[start angle=-173.5000,end angle=-176.5617,radius=1.5940cm];
  \draw (-198.2717:1.5940) arc[start angle=-198.2717,end angle=-201.3333,radius=1.5940cm];
  \draw (-173.5000:1.8800) arc[start angle=-173.5000,end angle=-201.3333,radius=1.8800cm];
  \draw (-1.3056,-0.0784) .. controls (-1.3075,-0.0475) and (-1.3183,-0.0171) .. (-1.3343,0.0147) .. controls (-1.3503,0.0465) and (-1.3714,0.0796) .. (-1.3938,0.1147);
  \draw (-1.4801,0.2645) .. controls (-1.4986,0.3039) and (-1.5130,0.3446) .. (-1.5197,0.3846) .. controls (-1.5264,0.4246) and (-1.5255,0.4639) .. (-1.5136,0.4998);
  \draw (-1.5911,-0.0956) .. controls (-1.5972,0.0049) and (-1.5216,0.1057) .. (-1.4389,0.1873) .. controls (-1.3561,0.2689) and (-1.2679,0.3317) .. (-1.2421,0.4101);
  \draw (-201.3333:1.3080) arc[start angle=-201.3333,end angle=-229.1667,radius=1.3080cm];
  \draw (-201.3333:1.5940) arc[start angle=-201.3333,end angle=-204.3950,radius=1.5940cm];
  \draw (-226.1050:1.5940) arc[start angle=-226.1050,end angle=-229.1667,radius=1.5940cm];
  \draw (-201.3333:1.8800) arc[start angle=-201.3333,end angle=-204.3950,radius=1.8800cm];
  \draw (-226.1050:1.8800) arc[start angle=-226.1050,end angle=-229.1667,radius=1.8800cm];
  \draw (-1.4517,0.6584) .. controls (-1.4361,0.6927) and (-1.4284,0.7308) .. (-1.4245,0.7723) .. controls (-1.4206,0.8139) and (-1.4204,0.8588) .. (-1.4201,0.9060);
  \draw (-1.4108,1.1008) .. controls (-1.4046,1.1497) and (-1.3940,1.1976) .. (-1.3768,1.2411) .. controls (-1.3595,1.2847) and (-1.3356,1.3239) .. (-1.3035,1.3547);
  \draw (-1.7122,0.7765) .. controls (-1.6631,0.8846) and (-1.5402,0.9542) .. (-1.4185,1.0025) .. controls (-1.2968,1.0508) and (-1.1777,1.0789) .. (-1.1052,1.1487);
  \draw (-229.1667:1.3080) arc[start angle=-229.1667,end angle=-232.2283,radius=1.3080cm];
  \draw (-253.9383:1.3080) arc[start angle=-253.9383,end angle=-257.0000,radius=1.3080cm];
  \draw (-229.1667:1.5940) arc[start angle=-229.1667,end angle=-232.2283,radius=1.5940cm];
  \draw (-253.9383:1.5940) arc[start angle=-253.9383,end angle=-257.0000,radius=1.5940cm];
  \draw (-229.1667:1.8800) arc[start angle=-229.1667,end angle=-257.0000,radius=1.8800cm];
  \draw (-0.8012,1.0339) .. controls (-0.7767,1.0529) and (-0.7576,1.0790) .. (-0.7404,1.1101) .. controls (-0.7232,1.1413) and (-0.7078,1.1774) .. (-0.6914,1.2156);
  \draw (-0.6164,1.3713) .. controls (-0.5942,1.4089) and (-0.5688,1.4437) .. (-0.5396,1.4718) .. controls (-0.5103,1.4999) and (-0.4773,1.5213) .. (-0.4410,1.5318);
  \draw (-0.9764,1.2600) .. controls (-0.8968,1.3216) and (-0.7709,1.3161) .. (-0.6569,1.2938) .. controls (-0.5428,1.2715) and (-0.4413,1.2341) .. (-0.3619,1.2569);
  \fill[black!62] (0,0) circle[radius=0.72pt];
  \node[font=\scriptsize,text=black!68,below=1pt] at (0,0) {$A$};
  \node[font=\small,text=black] at (0,-2.44) {$J_1=\widehat{\beta_1}$};
  \draw[knotTeal,line width=0.65pt] (-92.5000:2.1050) arc[start angle=-92.5000,end angle=-254.5000,radius=2.1050cm];
  \draw[knotTeal,line width=0.65pt] (-92.5000:1.9950) -- (-92.5000:2.1050);
  \draw[knotTeal,line width=0.65pt] (-254.5000:1.9950) -- (-254.5000:2.1050);
\end{scope}
\end{tikzpicture}
\caption{The closures $G_2$ and $J_1$, with the crossing convention
of Figure~\ref{fig:knot-gallery}. The outer arcs mark the added
factors $\sigma_1^2$ and $(\sigma_1\sigma_2)^3$, respectively.}
\label{fig:local-and-full-twists}
\end{figure}

For the $5_2$ braid $\beta=\sigma_1^{-1}\sigma_2\sigma_1^3\sigma_2$,
varying the exponent of the middle $\sigma_1$ block gives $\gamma_q$
and adding full twists gives $\beta_k$. More precisely,
\begin{equation}\label{eq:higher-twist-families}
 \gamma_q=\sigma_1^{-1}\sigma_2\sigma_1^{2q+1}\sigma_2
       \quad(q\geq1),\qquad
 \beta_k=(\sigma_1\sigma_2)^{3k}\beta
       \quad(k\geq0).
\end{equation}
The strand permutations of $\gamma_q$ and $\beta_k$ coincide with the
permutation of $\beta$. Adjoining the fixed point gives the orbit
pattern $3+1$. Denote the closures of $\gamma_q$ and $\beta_k$ by
$G_q$ and $J_k$, respectively. Figure~\ref{fig:local-and-full-twists}
shows an example from each family.

\begin{proposition}\label{prop:higher-twist-alexander}
Up to multiplication by a unit in $\Z[t^{\pm1}]$,
\begin{align*}
 \Delta_{G_q}(t)&=2+3\sum_{i=1}^{2q-1}(-t)^i+2t^{2q},\\
 \Delta_{J_k}(t)&=
 \frac{1+t^{3k}(1-t+t^2-t^3+t^4)+t^{6k+4}}{1+t+t^2}.
\end{align*}
The knots in either sequence are pairwise distinct, with
Alexander breadths $2q$ and $6k+2$, respectively.
\end{proposition}

\begin{proof}
In the reduced Burau representation set
\[
 U=\begin{pmatrix}-t&1\\0&1\end{pmatrix},\qquad
 V=\begin{pmatrix}1&0\\t&-t\end{pmatrix},\qquad
 C_a=\frac{1+t^a}{1+t},\qquad a=2q+1.
\]
The matrix $U^a$ has diagonal entries $-t^a,1$ and
upper right entry $C_a$. Thus $U^{-1}VU^aV$ has determinant
$t^{a+1}$ and trace
$-C_a(t^2-t+1)-t^a+t^{a-1}+t^2-t$.
For $\beta$ the trace is $-(1-t+t^2-t^3+t^4)$ and
the determinant is $t^4$. Since $(UV)^3=t^3I$, the
corresponding quantities for $\beta_k$ are multiplied by
$t^{3k}$ and $t^{6k}$, respectively.
By the braid-axis formula~\cite[Theorem~1]{MortonBurau} and the
specialization formula of Torres~\cite[Theorem~3]{Torres}, the
Alexander polynomial for either word is
\[
  \frac{\det(I-\overline{\rho})}{1+t+t^2}
  =\frac{1-\operatorname{tr}(\overline{\rho})+\det(\overline{\rho})}
         {1+t+t^2},
\]
where $\overline{\rho}$ is the reduced Burau matrix. Substitution,
using $C_a=\sum_{i=0}^{2q}(-t)^i$, gives the two formulas.
The nonzero extreme coefficients give the stated breadths, which
distinguish the knots within each sequence.
\end{proof}

The $2+1+1$ pattern also allows higher twists directly on
the moving pair. Use $\sigma_1^{2s+1}$ along $u$ for $s\geq1$,
with $y,z$ fixed and trivial monodromy along $v$. Cap the $y$-section
meridionally. Filling the remaining section boundary along the axis
meridian $u$ gives the product of $S^1_v$ with the exterior of the
$(2,2s+1)$
torus knot. Thus the torus knots from
Theorem~\ref{thm:trefoil-test} can also be realized by
varying the braid before taking either cap.

\section{Seiberg-Witten vanishing for braided closures}
\label{sec:sw}

For a compact oriented four-manifold, let $b^\pm$ be the indices
of the absolute intersection form over $\Q$. For a $\Spin^c$
structure $\mathfrak s$ of expected dimension $2j\geq0$, the Seiberg-Witten
point evaluation is the invariant evaluated on $U^j$, where $U$
is the degree-two point class. In odd expected dimension the point evaluation
vanishes by degree~\cite[p.~924]{MMS}. For $b^+=1$ and
$c_1(\mathfrak s)^2>0$, the small chamber contains the zero perturbation.

The proof of Theorem~\ref{thm:sw-intro} uses the adjunction
inequality for tori of square zero. The following lemma ensures
that every class $K\in H^2(X;\Z)$ with $K^2>0$ pairs nontrivially
with at least one coordinate torus in a gluing three-torus.

\begin{lemma}\label{lem:torus-interface}
Let $X$ be a closed oriented four-manifold cut along a disjoint union
$Y$ of three-tori. Suppose each cut piece has zero intersection form.
Then the image $L$ of the cut pieces in $H_2(X;\Q)$ satisfies
\[
 L=L^\perp=\im\bigl(H_2(Y;\Q)\longrightarrow H_2(X;\Q)\bigr).
\]
In particular, $L$ is spanned by classes of embedded square-zero
tori in collars of $Y$.
\end{lemma}

\begin{proof}
The intersection form vanishes on each piece by hypothesis, and classes
supported in distinct pieces pair trivially. Hence $L\subset L^\perp$.
The exact sequence of $(X,X\setminus Y)$ and excision in oriented
collars give
\[
 L=\ker\bigl[H_2(X;\Q)\longrightarrow H_1(Y;\Q)\bigr].
\]
The map to $H_1(Y;\Q)$ is transverse intersection with $Y$. Its adjoint
under the intersection pairings on $X$ and $Y$ is induced by inclusion.
Thus the image of $H_2(Y;\Q)$ is $L^\perp$. Pushing cycles on $Y$ into
an adjacent piece gives $L^\perp\subset L$, proving both equalities.
The coordinate two-tori generate the second homology of each
three-torus and have trivial normal bundles. Push-offs to distinct
collar levels give disjoint representatives.
\end{proof}

\begin{proof}[Proof of Theorem~\ref{thm:sw-intro}]
By Lemma~\ref{lem:torus-interface}, $L=L^\perp$. Hence the
signature is zero and $\dim L=b^+(X)$. With $b_1=0$,
the Euler characteristic is positive. For a $\Spin^c$
structure $\mathfrak s$ of nonnegative expected dimension,
the first Chern class $K=c_1(\mathfrak s)$ satisfies
$K^2\geq 2\chi(X)+3\sigma(X)=2\chi(X)>0$.
Choose a basis of $L$ from the classes of the collar tori,
so that every torus used below is homologically essential.
If $b^+(X)>1$, the adjunction inequality~\cite[Theorem~1.1]{OSAdj}
implies that every basic class $K$ pairs trivially with each of the
chosen tori. Hence $\PD(K)\in L^\perp=L$, contradicting $K^2>0$.

If $b^+(X)=1$, the form has type $(1,1)$, and one of
the collar tori represents a nonzero square-zero class.
The expected dimension is
\[
 d(\mathfrak s)=\tfrac14(K^2-8).
\]
If $d(\mathfrak s)\geq0$, then $K^2>0$, so $K$ pairs
nontrivially with an essential collar torus $T$. Orient $T$
so that $K\cdot[T]<0$. Choose the component of the positive cone with $\PD[T]$ in the closure.
Every period point $H$ in the chosen component satisfies $-2\pi K\cdot
H>0$ and $\PD[T]\cdot H>0$. Hence the zero perturbation belongs to the
chamber of~\cite[Theorem~1.1]{OSAdj}. A nonzero invariant in the small
chamber would imply
\[
 0<-K\cdot[T]\leq -K\cdot[T]+2d(\mathfrak s)
              \leq 2g(T)-2=0,
\]
a contradiction.
For the simply connected case see also~\cite[Lemma~1]{FSNull}.
Wall crossing for $b_1=0$ gives the other count~\cite[Proposition~1.1]{LiLiu}.
In the convention of~\cite[Section~2.1]{FSDouble}, if $H$ is in the
chosen positive cone, the opposite count is
$\operatorname{sgn}(K\cdot H)(-1)^{d(\mathfrak s)/2}$,
with the insertion $U^{d(\mathfrak s)/2}$.
\end{proof}

In the two-exterior closures of Sections~\ref{sec:closures}
and~\ref{sec:31-torus}, the outer exteriors lie in homology
four-spheres and have zero intersection forms, as does any torus cap.
The image of the second homology of the braided exterior in
$H_2(T^2\times S^2;\Q)$ is orthogonal to the removed section and
hence lies in the isotropic line spanned by its class.
Since $\chi=4$ and $\sigma=0$, the condition $b_1=0$ gives $b^+=1$,
so Theorem~\ref{thm:sw-intro} applies.

\begin{corollary}\label{cor:rank-two-symplectic}
Let $X$ be a simply connected closed smooth four-manifold with
$b_2(X)=2$. Suppose $X$ splits along three-tori into pieces with
zero absolute intersection forms. If $X$ admits a symplectic form
in either orientation, then $X$ is diffeomorphic to the standard
$S^2$-bundle over $S^2$ of the corresponding parity.
\end{corollary}

\begin{proof}
Orient $X$ by a symplectic form $\omega$ and let $K$ denote the
symplectic canonical class. The absolute intersection forms of
the pieces vanish for either choice of orientation. Since
$b^+(X)>0$, Theorem~\ref{thm:sw-intro} gives $\sigma(X)=0$ and an
essential square-zero torus $T$. Thus $b^+(X)=1$ and
$K^2=2\chi(X)+3\sigma(X)=8$. Orient $T$ so that
$T\cdot[\omega]>0$, since the orthogonal complement of a positive-square
class is negative definite. The symplectic adjunction
inequality for $b^+=1$ gives $K\cdot T\leq0$~\cite[Theorem~E]{LiLiuAdj}. Since $K^2=8$, equality is
impossible. Two classes in the same component of the positive cone
pair with the nonzero isotropic class $[T]$ with equal signs. Since
$K\cdot T<0$ and $T\cdot[\omega]>0$, the classes $K$ and $[\omega]$
belong to opposite components. Hence $K\cdot[\omega]<0$. Liu's
classification~\cite[Theorem~B]{LiuWall} gives a rational or ruled manifold.
Simple connectivity excludes an irrational ruled surface. In rank
two the only possibilities are $S^2\times S^2$ in even parity and
$\CP^2\#\CPb{}^2$ in odd parity.
\end{proof}

\subsection{The longitude shear in the \texorpdfstring{$3+1$}{3+1} family}

In Table~\ref{tab:31-gluings} the parameter $j$ corresponds to the
shear $v\mapsto v+jp$ on $T_3$. Remove a tubular neighborhood of an
interior torus $T^2_{p,L}$ in a collar of $T_3$. The remaining
manifold in the collar is
$T^2_{p,L}\times P$, with $P$ a pair of pants. Translating
the torus fibers by a map $P\to T^2_{p,L}$ with boundary
degrees $0,jp,-jp$ realizes the shear by filling along the slope
$\mu-jp$ in the compatible boundary orientation. The common exterior
is simply connected. Indeed, the gluing at the section gives $u=1$ and
$v=1$ in $\pi_1(M_\beta)$, and the gluing at the multisection gives
$p=1$. Hence all the moving meridians, $L$, and the second exterior
generator are trivial. The second boundary copy of $v$ is therefore
trivial as well. The two boundary copies of $v$ generate $\pi_1(P)$,
so the third boundary loop is trivial.

All the pieces have zero absolute intersection forms. For $T^2\times P$
this follows because the boundary generates $H_2(T^2\times P;\Q)$.
Every primitive filling is therefore simply connected of rank two, and
Theorem~\ref{thm:sw-intro} gives an essential square-zero torus and
small-chamber vanishing. The calculation for the filling core in the
next subsection also shows that $b^+$ of the common exterior is zero.

\subsection{The two-parameter surgeries}

In the coordinate model the meridional cap on $T_2$ restores the
neighborhood of $B_2$. The capped exterior is the product of
$T^2_{u,v}$ with an annulus. Remove a tubular neighborhood of an
interior product torus and attach the outer exteriors by $A_y(0)$ and
$A_z(0)$. Denote the resulting manifold with boundary $T^3$ by $W_0$.
The region between the two exteriors is $T^2_{u,v}\times P$, where $P$
is a pair of pants. Denote the boundary classes of $P$ by $y,z,\mu$,
with $y+z+\mu=0$.

For a primitive slope $\gamma$, write $W_0(\gamma)$ for the filling
with meridian $\gamma$. The two parameters are realized by
\begin{equation}\label{eq:sw-main-slope}
 Z_{k,\ell}\cong W_0(\mu-ku-\ell v).
\end{equation}
Translate the $T^2$-fibers by a map $P\to T^2$ of boundary degrees
$ku,\ell v$ on $y,z$, respectively. Composing the translations with
$A_y(0),A_z(0)$ gives $A_y(k),A_z(\ell)$. On the third boundary
component the degree is $-ku-\ell v$.

The outer gluings give $y=z=u=v=1$ in $\pi_1(W_0)$, so the boundary
relation in $\pi_1(P)$ gives $\mu=1$. Hence $\pi_1(W_0)=1$. For any
primitive filling, the intersection map from $H_2(W_0(\gamma);\Z)$ to
$H_2(W_0(\gamma),W_0;\Z)\cong\Z$ is surjective because $H_1(W_0;\Z)=0$.
Thus the core torus represents a primitive nonzero class. Its
orthogonal complement in the rank-two form is the isotropic line
spanned by the core class. The image of $H_2(W_0;\Q)$ lies in this
line, so $b^+(W_0)=0$. This excludes a direct application of the torus
surgery formula, which requires $b^+\geq1$ for the common
exterior~\cite[Theorem~1.1]{MMS}.

\subsection{A nullhomologous surgery torus}

A different choice of surgery torus preserves the positive direction in
the intersection form. Let $X$ be a simply connected rank-two closure
whose pieces have zero absolute intersection forms. On the boundary of
an outer exterior $E_i$, let $L_0$ be the torus spanned by the two
zero-linking longitudes. The meridian covector in $H^1(E_i;\Z)$ has
relative Poincar\'e dual with boundary $[L_0]$ up to sign. Hence
$[L_0]=0$ in $H_2(E_i;\Z)$.

Push $L_0$ into the collar and set $W=X\setminus\Int\nuu L_0$.
Intersection with $[L_0]$ is zero, so the exact sequence of $(X,W)$
gives a surjection $H_2(W;\Q)\to H_2(X;\Q)$ and
$H_1(W;\Z)=\Z\langle\mu_0\rangle$, where $\mu_0$ is the meridian. The
pairing on $W$ is induced from $X$, so $b^+(W)=1$. Choose the normal
framing so that the tangent push-offs $a,b$ represent zero in
$H_1(W;\Z)$.

Both $W(a)$ and $W(b)$ have $b_1=1$, $\chi=4$, $\sigma=0$ and
$b^+=b^-=2$. In each filling the core torus is essential by the
exact sequence of the pair. Choose an essential torus $S$ from
Lemma~\ref{lem:torus-interface} at a collar level disjoint from $L_0$.
A class pairing nontrivially with $[S]$ lifts to $H_2(W;\Q)$. The
image of the lift pairs trivially with the new core. Thus $S$ and the
core represent independent classes and span a maximal isotropic plane.
Apply~\cite[Theorem~1.4]{OSAdj} to both tori with surface insertion
$1$ and the full insertion from the ambient manifold. Every basic
class is orthogonal to the plane and hence has square zero, whereas
the dimension formula requires square at least eight. Thus all
Seiberg-Witten invariants of $W(a)$ and $W(b)$ vanish.

For a $\Spin^c$ structure $\mathfrak t$ on $W$ with trivial boundary
restriction, let $\mathcal S_{\gamma}(\mathfrak t)$ denote the sum of
the invariants over its extensions to $W(\gamma)$. The fillings with
meridian $\mu_0+na+jb$ have $b_1=0$ and integrally nullhomologous
cores. The common positive cone in $W$ identifies the small chambers.
Since $W(\mu_0)=X$, Theorem~\ref{thm:sw-intro} gives $\mathcal
S_{\mu_0}(\mathfrak t)=0$. Together with vanishing for $W(a)$ and
$W(b)$, the torus surgery formula~\cite[Theorem~1.1 and
Remark~1.2]{MMS} gives
\begin{equation}\label{eq:sw-aux-formula}
 \mathcal S_{\mu_0+na+jb}(\mathfrak t)
 =\mathcal S_{\mu_0}(\mathfrak t)
   +n\,\mathcal S_a(\mathfrak t)+j\,\mathcal S_b(\mathfrak t)=0 .
\end{equation}
For meridional coefficient one, the kernel of the restriction map on
integral second cohomology is generated by the dual of the
nullhomologous core and hence is zero. Thus a given $\Spin^c$
structure on $W$ has at most one extension to the filling.

\subsection{Regluing along a connected boundary}
\label{sec:connected-regluing}

The same closure also admits a decomposition along a single copy of
$S^1\times\Sigma_2$. Start with $Z_{0,0}$ and identify the collar
obtained by meridionally capping the double section with $S^1_c\times
T^2_{u,v}\times I$, where $c=y=-z$ in homology. Use $A_y(0)$ and
$A_z(0)$ at the two ends.

Choose a disk $D\subset T^2_{u,v}$ disjoint from the two chosen
generating loops and set $F=T^2_{u,v}\setminus\Int D$.
Attach $S^1_c\times D\times I$ to the two outer exteriors and denote
the resulting connected manifold by $Q$.
The remaining piece is $P=S^1_c\times F\times I$. The common
boundary $Y$ is $S^1_c\times\Sigma_2$, where $\Sigma_2$ is obtained
by doubling $F$ along $\partial F$. Let $a_i,b_i$ be copies of
the $u,v$ loops on the two punctured tori in $\Sigma_2$, using
paths to the same basepoint through the connecting annulus.
In $\pi_1(P)$ the boundary maps send $a_1,a_2$ to $u$ and $b_1,b_2$ to
$v$. In $\pi_1(Q)$ the boundary maps are
\[
       a_1\longmapsto e_y,\qquad b_1\longmapsto 1,\qquad
       a_2\longmapsto 1,\qquad b_2\longmapsto e_z,\qquad
       c\longmapsto 1.
\]
Both copies of $c$ are trivial in the exterior groups. Hence van
Kampen's theorem applied to the connecting product gives
$\pi_1(Q)=\langle e_y\rangle *\langle e_z\rangle$.

Choose a nonseparating curve $\eta$ formed by banding parallel
copies of $b_1$ and $a_2$ across the separating circle of
$\Sigma_2$. Choose the band so that $\eta$ is disjoint from
$b_1,a_2$ and orient $\eta$ so that $[\eta]=[b_1]+[a_2]$. Let $t_\eta$
be the Dehn twist about $\eta$. Precompose the original
gluing $\partial P\to\partial Q$ with
$\operatorname{id}_{S^1_c}\times t_\eta^{2n}$ for $n\in\Z$.
Write $X_n$ for the resulting closed manifold and $X_0$ for the
unmodified closure.

\begin{proposition}\label{prop:connected-regluing}
Each $X_n$ is simply connected, has Euler characteristic four and
signature zero, and has the same parity as $X_0$. The piece $Q$
has $b^+(Q)=1$. Every regluing of $Q$ and $P$ with vanishing
rational first homology has zero small-chamber Seiberg-Witten
invariants.
\end{proposition}

\begin{proof}
Choose a basepoint outside the support of the twist. Both $b_1$ and
$a_2$ are nullhomotopic in $Q$, so their band sum $\eta$ is
nullhomotopic in $Q$. Twisting any based loop about $\eta$ inserts only
conjugates of powers of $\eta$. The homomorphism $\pi_1(Y)\to\pi_1(Q)$
is therefore unchanged. The relations for $b_1,a_2,c$ give $v=u=c=1$ in
the image of $\pi_1(P)$. Those for $a_1,b_2$ then give $e_y=e_z=1$.
Euler characteristic and signature are unchanged by regluing along the
full common boundary.

The product $P$ is spin. If $Q$ is nonspin, every regluing is nonspin.
Suppose $Q$ is spin. Every spin structure on $Y$ is a product of spin
structures on $S^1_c$ and $\Sigma_2$. A spin structure on $\Sigma_2$
is determined by the corresponding quadratic refinement on
$H_1(\Sigma_2;\F_2)$. Even powers of $t_\eta$ act trivially on
$H_1(\Sigma_2;\F_2)$ and hence fix every spin structure on $Y$. The
intersection of the sets of spin structures extending over $P$ and $Q$
is therefore independent of $n$. In particular, the parity is
independent of $n$.

For $X_0$, both sides of the Mayer-Vietoris map
\[
 H_1(Y;\Q)\longrightarrow
 H_1(Q;\Q)\oplus H_1(P;\Q)
\]
have dimension five, since $b_1(Q)=2$ and $b_1(P)=3$. The map is
surjective because $H_1(X_0;\Q)=0$, and hence is an isomorphism.
Exactness implies that $H_2(Q;\Q)\oplus H_2(P;\Q)$ maps onto
$H_2(X_0;\Q)$. Cycles in $P$ can be placed in distinct product slices,
so the absolute intersection form of $P$ vanishes. Classes from
distinct pieces also pair trivially. The image of $H_2(P;\Q)$ is
therefore orthogonal to all of $H_2(X_0;\Q)$ and must vanish. Thus $Q$
carries the full rank-two form of type $(1,1)$, and $b^+(Q)=1$. The
image of $H_2(Y;\Q)$ in $H_2(X_0;\Q)$ vanishes because the map factors
through $H_2(P;\Q)$.

The original separating collar contains an essential square-zero
coordinate torus $S$. A push-off of $S$ into an outer exterior lies in
$Q$. A class in $H_2(Q;\Q)$ pairs
nontrivially with $[S]$, so $[S]$ remains essential after any
regluing of the connected boundary. When the first Betti number
of the regluing vanishes, the intersection form has type
$(1,1)$, and the first Chern class of every $\Spin^c$
structure of nonnegative expected dimension has square at
least eight. For a nonzero small-chamber invariant, the adjunction
inequality applied to $S$ would give $c_1\cdot[S]=0$, contradicting
positivity of $c_1^2$ for a form of type $(1,1)$.
\end{proof}

The regluings also admit a description by torus surgery. Let $T$ be a
push-off of $S^1_c\times\eta$ into $P$. Then $T^2=0$ and $[T]=0$ in
$H_2(X_0;\Z)$, since the image of $H_2(Y;\Q)$ in $H_2(X_0;\Q)$
vanishes and $H_2(X_0;\Z)$ is torsion free. Set
$W=X_0\setminus\Int\nuu T$.
Use the surface framing for the longitude $\eta$ on $\partial W$.
With the sign of the meridian $\mu$ chosen to agree with the
twist convention, the boundary twist $t_\eta^j$ corresponds
to filling along $\mu+j\eta$. In fact, the operation is the
product with $S^1_c$ of surgery along a curve in a surface
collar. In an annular neighborhood of the curve, the slope
$\mu+j\eta$ identifies the transverse disk after adding $j$ turns
in the annulus core direction, inducing $t_\eta^j$ on the collar.
Compare the product example in~\cite[Section~2.1]{ADK}.

Since $[T]=0$, the exterior satisfies $b^+(W)=1$ and
$H_1(W;\Z)=\Z\langle\mu\rangle$. The surface-framed longitude $\eta$
admits a push-off into $Q$, where it is nullhomotopic. Hence $[\eta]=0$
in $H_1(W;\Z)$. As for the two longitude fillings of the preceding subsection, the
$\eta$-filling has $b_1=1$, $b^+=b^-=2$ and an essential core. The core
is disjoint from $S$. A class pairing nontrivially with $[S]$ lifts to
$H_2(W;\Q)$ and pairs trivially with the core, so the two torus classes
are independent. They span a maximal isotropic plane. Adjunction on
both tori forces each basic class to have square zero, whereas the
dimension formula requires square at least eight. Thus all
Seiberg-Witten invariants of the $\eta$-filling vanish.

For a fixed boundary-trivial $\Spin^c$ restriction to $W$, denote
the sum over extensions by $\mathcal S(\gamma)$ at slope
$\gamma$. With corresponding small chambers on the
$b^+=1$ fillings, the torus surgery formula~\cite{MMS} gives
\[
             \mathcal S(\mu+2n\eta)
             =\mathcal S(\mu)+2n\mathcal S(\eta)=0.
\]
The regluing changes the marking on $P$. The class $a_1-a_2$
lies in the kernel of $H_1(Y;\Z)\to H_1(P;\Z)$ and meets
$[\eta]=b_1+a_2$ algebraically once up to sign.
The image of $a_1-a_2$ after twisting is $\pm 2n(u+v)$ in $H_1(P;\Z)$.
Consequently a nonzero even power of the twist cannot extend
over $P$. The extension problem over $Q$ remains open.

\subsection{Outer replacements with nonzero form}

Let $V$ be a connected replacement with $\partial V=T^3$. Write
$r=b_1(V)$ and let $s$ be the rank of $H_1(\partial V;\Q)\to
H_1(V;\Q)$. Duality gives $b_3(V)=r-s$, so $b_2(V)=\chi(V)-1+2r-s$. The
radical of the absolute intersection form is the image of $H_2(\partial
V;\Q)$ in $H_2(V;\Q)$. This image has dimension $3-s$ by the exact
sequence of the pair and duality. Subtraction gives the rank of the
form as
\[
 \chi(V)-4+2r.
\]
For $\chi(V)=2$ the rank is $2r-2$. Thus $r\geq1$, with equality
precisely when the form vanishes.

Suppose both replacements have Euler characteristic two, the original
three gluing tori are retained and the closure has $b_1=0$. The three
tori contribute nine generators to the Mayer-Vietoris map on rational
first homology. The middle piece contributes four generators to the
target by~\eqref{eq:middle-group}, and the cap contributes two.
Surjectivity leaves at most three dimensions for the two replacements
together. A nonzero form therefore requires first Betti numbers two and
one. The bound is sharp.
After the meridional cap on $T_2$, use
$V=(T^2\times D^2)\# B$ at one end of the collar, with $B$ a
standard $S^2$-bundle over $S^2$, and the unknotted torus exterior
at the other. Match the cap meridian to the exterior meridian.
The closure is $S^4\# B\cong B$, and the closed summand $B$ accounts
for the rank-two form.

\section{Odd-multiplicity caps}
\label{sec:branched-caps}

To determine the effect of changing the cap slope, first compute the
group of the uncapped manifold. Attach the two outer exteriors by
$A_y(k)$ and $A_z(\ell)$ and denote the resulting manifold by
$W_{k,\ell}$. Use the ordered basis $(p,w,v)$ on $\partial W_{k,\ell}$,
where $w=(pq)^{-1}u^2$. For a primitive class
\[
  \gamma=ap+bw+cv\in H_1(\partial W_{k,\ell};\Z)
\]
denote by $X_\gamma$ the filling identifying the meridian of
$T^2\times D^2$ with $\gamma$. The multiplicity is $|a|$ relative
to the product framing $(p,w,v)$. The filling along $p$ is $Z_{k,\ell}$.

\begin{proposition}\label{prop:branched-caps}
Suppose $a$ is odd. Then $X_\gamma$ is simply connected, has Euler
characteristic four and signature zero, and has the same intersection
form as $Z_{k,\ell}$. The filling core represents a class of exact
divisibility two. The double cover of $X_\gamma$ branched along the
filling core is simply connected, has $b^+=b^-=3$ and has
vanishing Seiberg-Witten invariants.
\end{proposition}

\begin{proof}
The two exterior attachments impose the relations
\[
  y=e_y^k,\quad u=e_y,\quad v=1,\qquad
  z=e_z^\ell,\quad u=1,\quad v=e_z .
\]
Thus $u,v,y,z,e_y,e_z$ are trivial. The half-twist
identifies $p$ with $q$, and the fiber relation becomes $p^2=1$. The
resulting presentation is
\[
  \pi_1(W_{k,\ell})=\langle p\mid p^2=1\rangle,
  \qquad w=v=1 .
\]
Filling along $\gamma$ adds the relation $p^a=1$. Since $a$ is odd,
$p^2=p^a=1$ implies $p=1$.
The Euler characteristic and signature are the same as for the
meridional filling by additivity.

Suppose $W_{k,\ell}$ is spin. A boundary spin structure extends over
the filling cap precisely when the restriction to the product-framed
meridian $\gamma$ is bounding, since the two tangent spin coordinates
on the cap vary freely. The nonzero element of $H^1(W_{k,\ell};\Z/2)$
evaluates to one on $\gamma$. Hence exactly one of the two spin
structures on $W_{k,\ell}$ extends over the filling. Conversely, a
spin structure on $X_\gamma$ restricts to a spin structure on
$W_{k,\ell}$. Applying the same argument to the filling along $p$
shows that $X_\gamma$ and $Z_{k,\ell}$ have the same parity. The
parity determines the unimodular form of rank two and signature zero.

In the pair sequence for $(X_\gamma,W_{k,\ell})$, the map
\[
  H_2(X_\gamma;\Z)\longrightarrow
  H_2(X_\gamma,W_{k,\ell};\Z)\cong\Z
\]
is intersection with the filling core. The following map sends a
generator to the nonzero class of $\gamma$ in
$H_1(W_{k,\ell};\Z)\cong\Z/2$. Thus the image of the intersection
map is $2\Z$, proving the asserted divisibility.

Since $\pi_1(W_{k,\ell})\cong\Z/2$, the connected double cover
$\widetilde W_{k,\ell}$ is simply connected. Its boundary lattice has
basis $2p,w,v$. The covering homomorphism is nonzero on $\gamma$ since
$a$ is odd. The doubled slope
\[
  2\gamma=a(2p)+2bw+2cv
\]
is primitive in this lattice, since $\gcd(a,2b,2c)=\gcd(a,b,c)=1$. To
extend the cover across the cap, add multiples of $\gamma$ to the two
tangent generators so that the covering homomorphism vanishes on both.
In this framing the extension is the product of the identity on the
torus with the squaring map on the disk. The branch locus is the core
torus. The boundary of the covering cap surjects onto its fundamental
group, so van Kampen's theorem gives simple connectivity of the filled
cover. Its Euler characteristic is $2\chi(X_\gamma)-\chi(T^2)=8$.

The covering character vanishes on both exterior groups. Thus the
branched cover decomposes into four outer exteriors, the lift of
$M_{2,1,1}$ and the covering cap. To compute the intersection form of
the lift of $M_{2,1,1}$, extend the cover over the three original
torus neighborhoods in $T^2\times S^2$ with branch locus $B_2$. The
resulting manifold is a sphere bundle over $T^2$, since the double
cover of $S^2$ branched at $p,q$ is $S^2$. The character vanishes on
$T_y$ and $T_z$. Hence each of $S_y$ and $S_z$ lifts to two disjoint
square-zero sections. The image of the second homology of the lift of
$M_{2,1,1}$ is orthogonal to the class of a lifted section. Since a
fiber meets the section once, the section class is nonzero. The
orthogonal complement of the section class in the rank-two form of the
sphere bundle is the isotropic line spanned by the section class. Thus
the lift of $M_{2,1,1}$ has zero intersection form, as do the four
exteriors and the cap. Novikov additivity gives signature zero. Simple
connectivity and Euler characteristic eight give $b^+=b^-=3$.

Theorem~\ref{thm:sw-intro} gives vanishing for the branched
double cover.
\end{proof}

In particular, the slope $3p+w$ gives a multiplicity-three filling
with the same topological type as the meridional closure. Filling the
double cover of the exterior along $3(2p)+2w$ gives the corresponding
branched double cover. For every odd $a$, Theorem~\ref{thm:sw-intro}
also gives vanishing in the small chamber for $X_\gamma$, since all
four summands have zero intersection forms.

\section{Knot exteriors from braid caps}
\label{sec:trefoil-filling}

In Section~\ref{sec:branched-caps} both outer pieces have zero
intersection form, and the small-chamber invariants vanish for every
odd multiplicity. Replacing one outer piece by an elliptic fiber
exterior and the other by a torus cap gives a family in which the
number of basic classes equals the multiplicity. The essential step is
to identify the knot meridian and preferred longitude in the original
boundary coordinates.

In the coordinate model write $d=pq$ and $w=d^{-1}u^2$. For an integer
$s\geq 1$, fill the double-section end along
\[
  \gamma_s=(2s+1)p+s w .
\]
Restore the original neighborhood of $S_z$ and denote the resulting
manifold by $N_s$. The remaining boundary $T_y$ has basis $(y,u,v)$.

\begin{theorem}\label{thm:trefoil-test}
The manifold $N_s$ is the product of the $v$-circle with the
exterior of a $(2,2s+1)$ torus knot, up to the choice of chirality.
In the boundary marking, a knot meridian is $u$ and a zero-linking
longitude is $-y+4su$, with signs chosen according to orientation.
For a regular fiber $F$ in a cusp neighborhood of $E(2)$, a suitable
gluing of $N_s$ to $E(2)\setminus\Int\nuu F$ gives a closed manifold
with Seiberg-Witten series
\[
   \sum_{j=-s}^{s}(-1)^{s-j}t^j,\qquad
   t=\exp\bigl(2\operatorname{PD}[F]\bigr),
\]
where $[F]$ is the fiber class under the knot surgery identification.
The same boundary pairing with the marked product solid torus gives
the elliptic $K3$ surface, with Seiberg-Witten series $1$.
\end{theorem}

\begin{proof}
The coordinate complement is a product of the $v$-circle with the
mapping torus of the half-twist on the four-holed sphere. A curve
enclosing $p,q$ decomposes the fiber into two pairs of pants. On the
outer pair of pants the monodromy is the identity. The corresponding
mapping torus is a product with the $u$-circle. The mapping torus of
the inner pair of pants is the exterior of the closed two-strand
half-twist in a solid torus. Simultaneous rotations in the disk and
base directions with weights $-1$ and $2$, respectively, give a
Seifert fibration over an annulus. The closed braid is a regular
orbit, and the core of the solid torus is the unique exceptional fiber
of order two.

The regular fiber on the double-section boundary is $w$, up to
sign. The cable and axis have linking number of absolute value two,
so the two peripheral groups inject into the first homology of
the cable space. To verify the marking, the Artin relations give
$q=u^{-1}pu$ and show that $d^{-1}u^2$ is central. The center of
the cable space group consists of powers of a regular fiber,
since the quotient by the fiber subgroup is
$\Z*(\Z/2)$ and has trivial center. The regular fiber projects to
twice the $u$-circle, so $d^{-1}u^2$ is a generator of the fiber
subgroup. The regular fiber has slope $-d+2u$ on the outer boundary.

The filling along $\gamma_s$ is a product with the $v$-circle.
In the three-dimensional factor the filling meridian has geometric
intersection number $2s+1$ with the regular fiber. Hence the filled
manifold is Seifert fibered over a disk with exceptional fibers of
orders $2$ and $2s+1$. Set $x=u^{-1}p$. The identities $u^{-1}pu=q$
and $u^{-2}pu^2=d^{-1}pd$ give
\[
 x^2=(u^{-1}pu)(u^{-2}pu^2)u^{-2}
     =q d^{-1}p d u^{-2}=d u^{-2}=w^{-1}.
\]
Since $u=px^{-1}$ and $q=u^{-1}pu$, both $u$ and $q$ can be eliminated.
In these generators $[p,x^2]=1$ is equivalent to $upu^{-1}=pqp^{-1}$,
and the filling relation $p^{2s+1}w^s=1$ becomes $p^{2s+1}=x^{2s}$.
Thus the filled group has the presentation
\[
 \bigl\langle x,p\ \bigm|\ [p,x^2]=1,\
                 p^{2s+1}=x^{2s}\bigr\rangle ,
 \qquad u=px^{-1}.
\]
The outer slope $u$ has geometric intersection one with the fiber
$-d+2u$. Filling along $u$ extends the fibration with regular core.
The relation $u=1$ gives $p=x$, so $p^{2s+1}=p^{2s}$ and hence
$p=x=1$. The filled Seifert manifold has base $S^2$ with two
exceptional fibers. Splitting the base into two disks, each containing
a single exceptional value, gives a union of two solid tori. Simple
connectivity identifies the filled manifold with $S^3$. The core of
the $u$-filling is a regular fiber on the splitting torus and hence a
$(2,2s+1)$ torus knot.

If $h$ generates the first homology of the knot exterior, the
presentation gives
\[
   [x]=(2s+1)h,\qquad [p]=2sh,\qquad
   [u]=-h,\qquad [d]=4sh.
\]
Consequently $d+4su$ is a primitive longitude representing zero in
first homology. Restoring the original neighborhood of $S_z$ caps the
$z$-boundary of the outer pair of pants by a disk. The resulting
annulus gives $[d]=-[y]$. In the boundary basis $(y,u,v)$ the meridian
and longitude are therefore $u$ and $-y+4su$, respectively.

Let $F$ be a regular fiber in a cusp neighborhood in $E(2)$.
A section meets $F$ once, so $[F]$ is essential.
Since $E(2)$ is simply connected, the complement group is normally
generated by the meridian of $F$. The punctured section bounds the
meridian in the complement. Hence the complement is simply connected.
Use the knot surgery boundary identification from the complement
of $\nu F$ to $N_s$. The normal meridian of $F$ is identified with
the knot longitude $-y+4su$, and the two fiber directions are
identified with the $v$-circle and the knot meridian $u$.
Signs are chosen so that the gluing reverses the boundary
orientation. The resulting manifold is obtained by knot surgery on
$E(2)$. Choose the homology orientation giving Seiberg-Witten series
$1$ for $E(2)$. By the knot surgery
formula~\cite[Theorem~1.5]{FSKnots}, the series of the closure equals
the symmetrized Alexander polynomial of the $(2,2s+1)$ torus knot
evaluated at $t$. The polynomial is unchanged by passage to the mirror
image.

For the comparison use a product cap with marked meridian
$-y+4su$ and tangent directions $u,v$. The same pairing
restores $\nu F$ and hence the elliptic $K3$ surface.
\end{proof}

The number $2s+1$ of basic classes distinguishes the oriented
diffeomorphism types of the resulting homotopy $K3$ surfaces.

\subsection{Twist knots and elliptic exteriors}
\label{subsec:twist-elliptic}

Return to a $d$-strand braid $\beta$ with closure $K_n$ as in
Subsection~\ref{subsec:closed-twist-braids}. Filling the section
boundary along $u=\mu_A$ restores the tubular neighborhood of the axis
in $S^3$, leaving
\[
                    S^1_v\times(S^3\setminus\Int\nuu K_n).
\]
The remaining boundary has basis $(p,L,v)$, where $L$ is the preferred
knot longitude. Glue this boundary to the exterior of a regular fiber
$F$ in a cusp neighborhood of $E(2)$ by sending $L$ to the normal
meridian of $F$ and $p,v$ to a fiber basis. As in the proof of
Theorem~\ref{thm:trefoil-test}, the fiber is essential and its exterior
is simply connected. The resulting homotopy $K3$ surface $Y_n$ has
\begin{equation}\label{eq:twist-Alexander}
 \SW_{Y_n}=\Delta_{K_n}(t)
      =n(t+t^{-1})+1-2n,\qquad t=\exp(2\PD[F]).
\end{equation}
The formula uses~\cite[Theorem~1.5]{FSKnots} and the
normalized Alexander polynomial of $J(2,2n)$~\cite[Lemma~7.3]{MPvL}. In particular, $5_2$ gives
$2t-3+2t^{-1}$ and $6_1$ gives $-2t+5-2t^{-1}$.
For $n\ne0$ the absolute coefficient at the zero class
and the absolute coefficient at a nonzero basic class
are $|1-2n|$ and $|n|$, respectively. The ordered pair of absolute
coefficients determines the signed parameter $n$ and distinguishes the
oriented diffeomorphism types.

To fill both boundary components of $M_\beta$, attach two $E(1)$
fiber exteriors using the
Fintushel-Stern link-surgery prescription for the
axis link $\mathcal L=A\sqcup K_n$. Compare the braid-axis
gluing in~\cite[Section~4, equation~(4)]{FSTori}.
In the coordinates
of Proposition~\ref{prop:twist-braid-closures}, the
normal meridians of the elliptic pieces correspond to
$-z-du$ and $L-dp$, and the pairs $(u,v)$ and $(p,v)$
correspond to the respective fiber directions. The complement of
a regular fiber in $E(1)$ is simply connected by the
section argument as above. By duality and $H^1=0$, the map
from $H_2(T^3;\Z)$ to the second homology of each elliptic
exterior is injective. Mayer-Vietoris then gives an injection
from $H_2(M_\beta;\Z)$, where the two meridian tori
are independent by K\"unneth. In particular, the two fiber
classes are independent in the closed manifold. The
Fintushel-Stern link-surgery
formula~\cite[Theorem~1.9]{FSKnots} gives
\[
  \SW=\Delta_{\mathcal L}(x,y),
  \qquad x=\exp(2\PD[S^1_v\times\mu_A]),
  \qquad y=\exp(2\PD[S^1_v\times p]).
\]
Half powers in the symmetric link-polynomial normalization
are interpreted as the corresponding single fiber classes.
By the Torres formula~\cite[Theorem~3]{Torres}, the
specialization at $x=1$ is, up to a Laurent monomial and sign,
\[
 \Delta_{\mathcal L}(1,y)
   =\frac{y^d-1}{y-1}\Delta_{K_n}(y)
   =(1+y+\cdots+y^{d-1})\Delta_{K_n}(y).
\]
Thus the specialization is nonzero and nonconstant. When $d$ is odd,
the filling is homeomorphic to $K3$~\cite[discussion following Corollary~1.10]{FSKnots}.
For even $d$, one Markov stabilization preserves $K_n$
and makes the linking number odd.

For $5_2$ take $\beta=\sigma_1^3\sigma_2\sigma_1^{-1}\sigma_2$,
a cyclic conjugate of the word above. The reduced Burau
matrices for the generators can be taken to be
\[
 A=\begin{pmatrix}-y&1\\0&1\end{pmatrix},
 \qquad B=\begin{pmatrix}1&0\\y&-y\end{pmatrix}.
\]
For the cyclically conjugate word the reduced Burau matrix
$A^3BA^{-1}B$ has trace $-(1-y+y^2-y^3+y^4)$ and determinant $y^4$, as
in Proposition~\ref{prop:higher-twist-alexander}. Multiplying
$\det(I-xA^3BA^{-1}B)$ by $x^{-1}y^{-2}$ gives the symmetric axis-link
polynomial~\cite[Theorem~1]{MortonBurau}, up to sign,
\[
      x^{-1}y^{-2} + y^{-2}-y^{-1}+1-y+y^2+xy^2 .
\]
Filling the $3+1$ block for $5_2$ with two elliptic fiber exteriors
gives seven basic classes.

\section{Torus exteriors with infinite cyclic fundamental group}
\label{sec:exotic-transfer}

\subsection{Knot surgery along a nullhomologous torus}
\label{subsec:twist-rank-two}

The two-exterior closures of Sections~\ref{sec:closures}
and~\ref{sec:31-torus} have vanishing small-chamber invariants. In this
section the torus exterior $E$ may itself carry a positive direction in
its intersection form. The question is how the Seiberg-Witten
invariants change when a knot exterior times a circle replaces a torus
cap.

As in the introduction, let $\pi_1(E)=\Z\langle e\rangle$ and fix a
boundary basis $(m,\lambda_1,\lambda_2)$ with $m\mapsto e$ and
$\lambda_1,\lambda_2\mapsto1$. Set $\delta_r=m+r\lambda_1$ and
$X_r=E(\delta_r)$. The manifold $Y_r(K)$ is obtained by attaching
$S^1_v\times(S^3\setminus\Int\nuu K)$ to $E$ by
\begin{equation}\label{eq:twist-rank-two-pairing}
                (L,p,v)\longmapsto(\delta_r,\lambda_1,\pm\lambda_2),
\end{equation}
where $p,L$ are the meridian and preferred longitude of $K$,
respectively. The sign is chosen to reverse the boundary orientation.
For the unknot the gluing gives $X_r$. For any disk braid with
closure $K$, filling the section boundary along $u$ gives the
indicated product.

\begin{lemma}\label{lem:filling-lattice}
For every $r\in\Z$ and knot $K\subset S^3$, the manifolds $X_r$
and $Y_r(K)$ are simply connected and homeomorphic to $X_0$ by
orientation-preserving maps. The inclusions of $E$ identify both
integral intersection lattices with the quotient
\[
 H_2(E;\Z)\big/\im\bigl(H_2(\partial E;\Z)\longrightarrow H_2(E;\Z)\bigr)
\]
equipped with the pairing induced from $E$.
\end{lemma}

\begin{proof}
The gluing gives $p=v=1$. Since $p$ normally generates the knot group,
$L=1$. The relation $L=\delta_r$ therefore implies $e=1$. Thus
$Y_r(K)$ is simply connected. The relation $\delta_r=1$ gives
$\pi_1(X_r)=1$ as well.

The knot product and the torus cap have the same boundary maps in
homology. In degree one, $L$ vanishes and $p,v$ form a basis. In degree
two, $p\times v$ generates and the products involving $L$ vanish. On
the $E$ side, $L$ maps to a generator of $H_1(E;\Z)$ and $p,v$ vanish.
Moreover, the class of $p\times v$ on the boundary is dual, up to sign,
to the restriction of the generator of $H^1(E;\Z)$ evaluating to one on
$\delta_r$. Poincar\'e-Lefschetz duality therefore gives $[p\times
v]=0$ in $H_2(E;\Z)$.

For either gluing, the map on first homology from the boundary to the
direct sum of the two pieces is thus an isomorphism. In the
Mayer-Vietoris sequence the class of $p\times v$ eliminates the second
homology of the attached piece. The remaining two boundary classes
impose exactly the relations from the image of $H_2(\partial E;\Z)$ in
$H_2(E;\Z)$. Intersections can be computed on representatives in $E$,
so the quotient lattice is independent of $r$ and $K$. Freedman's
classification~\cite{Freedman} gives the orientation-preserving
homeomorphisms.
\end{proof}

Since the unknot gives $X_r$, it suffices to compare two knots related
by one crossing change. The two knots give two fillings of a common
exterior. To compare their invariants, the proof identifies the
restrictions of the corresponding $\Spin^c$ structures and then cuts
the third filling in the surgery formula along $\partial E$.
Both sides of this cut have $b^+>0$.

\begin{proof}[Proof of Theorem~\ref{thm:twist-rank-two}]
By Lemma~\ref{lem:filling-lattice}, the two manifolds have the same
intersection lattice and $b^+(E)=b^+(X_r)>0$. Simple connectivity
implies that a characteristic class determines a unique $\Spin^c$
structure. Use the lattice identification to match the first Chern
classes. The expected dimensions agree.

Let $D$ be a crossing circle for $K$, chosen to have linking
number zero with $K$. The changed knot is obtained by surgery
along $\mu_D\pm\lambda_D$, where $\mu_D,\lambda_D$ are the
meridian and preferred longitude of $D$~\cite[Section~3]{FSKnots}.
Write $T^3_K$ for the product of $S^1_v$ with the boundary of a tubular
neighborhood of $K$. Glue the product of $S^1_v$ and the exterior of
$K\sqcup D$ to $E$ along $T^3_K$, and denote the resulting manifold by
$R$. The three slopes in the surgery formula are
\[
             \mu_D,\qquad \mu_D\pm\lambda_D,\qquad \lambda_D .
\]
The first two give the knot replacements before and after the
crossing change. Since $\lk(K,D)=0$, both preferred longitudes
vanish in the first homology of the link exterior, and $L$ remains the
preferred longitude after the crossing change.

In the Mayer-Vietoris calculation for $R$, the gluing eliminates $p,v$
on the link side and the generator on the $E$ side. Thus
$H_1(R;\Z)=\Z\langle\mu_D\rangle$. Both filling slopes represent
generators, so the exact sequence of each filling pair shows that the
core torus is nullhomologous. Thus the determinant class restricts
trivially to the boundary at $D$. The kernel of restriction in degree
two is generated by the Poincar\'e dual of the core and hence is zero.
A fixed $\Spin^c$ structure on $R$ therefore has at most one extension
to each of the two fillings.

The map on first homology from $T^3_K$ to the two pieces
is injective. Indeed, $L$ maps to a generator on the $E$
side, while $p,v$ map to independent generators on the
link side. By Mayer-Vietoris the two pieces therefore
generate $H_2(R;\Z)$. The classes from $E$ have the same
evaluations in both integral fillings by the lattice
identification above. The second homology of the link
product is generated by a boundary torus and the products
of $v$ with the two link meridians. The boundary torus bounds
the filled knot exterior slice in each integral filling,
$v\times\mu_K$ maps to the zero class from
$\lambda_1\times\lambda_2$ in $E$, and $\mu_D$ vanishes in the
first homology of each integrally filled knot exterior.
Consequently the first Chern classes agree on $H_2(R;\Z)$. Since
$H_1(R;\Z)$ is free, $H^2(R;\Z)$ is torsion-free. Equality of the first
Chern classes on $R$ therefore implies equality of the restricted
$\Spin^c$ structures. The lifts in $E$ of a basis of the common
intersection lattice give a positive direction in $R$. For $b^+=1$ this
direction identifies the positive cones of the two fillings.

The zero-slope filling is
\[
 Z=R(\lambda_D)=E\cup_{T^3_K} P,\qquad
 P=S^1_v\times \bigl(S^3_0(D)\setminus\Int\nuu K\bigr).
\]
The map from $H_1(T^3_K;\Z)$ into $H_1(E;\Z)\oplus H_1(P;\Z)$
has primitive image of rank three. The longitude $L$ maps to a
generator of $H_1(E;\Z)$, and $p,v$ map to two members of a basis of
$H_1(P;\Z)$. The $D$-surgery core freely generates the cokernel. In
particular $H_1(Z;\Z)=\Z$ and
the Mayer-Vietoris connecting map
$H_2(Z;\R)\to H_1(T^3_K;\R)$ is zero.

Cap a Seifert surface for $D$ disjoint from $K$ by a meridian disk in
the zero-surgery solid torus. At fixed $v$ the capped surface has
square zero and meets the product of the surgery core with $S^1_v$
once. The resulting hyperbolic pair lies in $P$. Hence both $E$ and
$P$ have positive index. The pair spans a unimodular summand
orthogonal to the lattice carried by $E$. The zero filling has the
same Euler characteristic and signature as the generator fillings and
has $b_1=1$. Thus the rank increases by two, and the hyperbolic plane
is the full orthogonal complement.

All $\Spin^c$ structures on $Z$ restrict to the torsion structure
on the cut. Indeed, $p\times L$ is a boundary in $P$, $L\times v$
vanishes in $P$ by the preferred longitude relation, and
$p\times v$ vanishes in $E$. The reduced monopole Floer group of
$T^3$ with untwisted coefficients vanishes. Since the connecting map
is zero, the weighted gluing formula uses untwisted coefficients on
the cut. For every insertion $U^j$ the formula factors through the
zero reduced group~\cite[Propositions~3.10.1 and~3.11.1(ii), and equations
{\rm(3.28)} and {\rm(3.29)}]{KMMonopoles}.
To pass from the weighted sum to the individual counts, note that
$H_1(Z;\Z)=\Z$ implies that $H^2(Z;\Z)$ is torsion-free. Distinct
$\Spin^c$ structures have distinct first Chern classes. Choose $h\in
H_2(Z;\R)$ on which the finitely many contributing classes take
distinct values. Such an $h$ exists because each equality excludes only
a proper hyperplane. Restricting the weighted identity to $\R h$ gives
a linear combination of exponentials with distinct exponents. Linear
independence forces each point evaluation to vanish.

The first Chern class of each extension in the surgery formula has the
prescribed restriction to the lattice carried by $E$ and pairs
trivially with the product of $S^1_v$ and the surgery core. Indeed,
the product torus is homologous to a push-off of $S^1_v\times\mu_D$ on
the $D$ boundary of $R$. In the complementary hyperbolic plane the
orthogonal complement of the core class is the line spanned by the
core class. Hence the component of the first Chern class in the
hyperbolic plane has square zero. All the extensions therefore have
the same expected dimension as the structures on the
two generator fillings. The Morgan-Mrowka-Szab\'o formula
with point insertions and the homology orientations induced
from $R$ has zero contribution from $Z$~\cite[Theorem~1.1, Remark~1.2 and Section~3]{MMS}.
For $b^+=1$ the common positive direction identifies the chambers,
including the small chambers for classes of positive square. Thus the
two remaining terms of the surgery formula agree in absolute value.
Repeating the crossing change argument reduces $K$ to the unknot and
proves the theorem.
\end{proof}

\subsection{The degree-two cap and the rank-two comparison}
\label{subsec:degree-two-cap}

Suppose $\chi(X_0)=4$ and $\sigma(X_0)=0$. In the
$2+1+1$ block restore $S_z$ and attach $E$ along $T_y$ by
$(y,u,v)\mapsto(m,\lambda_1,\pm\lambda_2)$, with the sign
chosen to reverse orientation. Denote the resulting exterior by $W_E$
and use the basis $(p,w,v)$ on $\partial W_E$. Fill $W_E$ along
\begin{equation}\label{eq:transfer-slopes}
                  \gamma_s=(2s+1)p+sw,\qquad s\geq1 .
\end{equation}
For a common boundary-trivial $\Spin^c$ restriction on $E$,
denote by $\mathcal S_E(\delta)$ the sum of point evaluations
over extensions to $E(\delta)$, with homology orientations
and chambers as in~\cite{MMS}. For a filling slope representing a
generator, the restriction admits at most one extension.

\begin{corollary}\label{thm:exotic-transfer}
There is an orientation-preserving homeomorphism from
$W_E(\gamma_s)$ to $X_0$.
For corresponding $\Spin^c$ structures of nonnegative expected
dimension, set $A=\mathcal S_E(m)$ and
$D=\mathcal S_E(\lambda_1)$. Then
\begin{equation}\label{eq:transfer-exact}
 \bigl|\SW^{\mathrm{small}}_{W_E(\gamma_s)}\bigr|
 =|A-4sD|
 =\bigl|\SW^{\mathrm{small}}_{E(m-4s\lambda_1)}\bigr|.
\end{equation}
If a square-eight structure satisfies $|A|=1$ and
$|\mathcal S_E(m+4\lambda_1)|>1$, the fillings $W_E(\gamma_s)$ include
infinitely many exotic oriented smooth types.
\end{corollary}

\begin{proof}
By Theorem~\ref{thm:trefoil-test}, the capped block is
the product of $S^1$ and the exterior of the $(2,2s+1)$ torus knot.
In the notation of~\eqref{eq:twist-rank-two-pairing}, choose
the knot meridian $p=u$ and take $L=y-4su$ as the oriented
preferred longitude. A suitable choice of chirality and orientation
realizes the prescribed meridian and longitude. Indeed, a reflection
followed by reversal of the knot orientation preserves the meridian
and reverses the longitude. Reverse the product circle if necessary to
preserve the product orientation. The gluing gives
\[
       (L,p,v)\longmapsto(m-4s\lambda_1,\lambda_1,\pm\lambda_2).
\]
Thus $W_E(\gamma_s)\cong Y_{-4s}(K)$ for one of the two
chiralities of the torus knot. Theorem~\ref{thm:twist-rank-two}
gives the equality with the direct filling. The common
exterior $E$ has positive index one and the square of every
class under consideration is at least eight. The chambers
thus agree, and the surgery formula on $E$ gives $A-4sD$.
The same formula at $r=4$ gives $|\mathcal S_E(m+4\lambda_1)|=|A+4D|$.
The hypotheses $|A|=1$ and $|A+4D|>1$ force $D\ne0$. Hence
$|A-4sD|\geq4s|D|-1$. There are only finitely many characteristic
classes of square eight in either rank-two lattice. The maximum
absolute count over these classes is an oriented diffeomorphism
invariant and is unbounded as $s$ increases. The standard bundles have
vanishing small-chamber counts.
\end{proof}

\subsection{Comparison with the direct fillings}

\begin{proposition}\label{prop:marked-transfer}
If $K$ is nontrivial, the pairs $(Y_r(K),E)$ and $(X_r,E)$
are not homeomorphic. For $s\geq1$, the same holds for
$(W_E(\gamma_s),E)$ and $(E(m-4s\lambda_1),E)$.
\end{proposition}

\begin{proof}
A homeomorphism of pairs identifies the groups of the
complementary pieces. The torus cap has group $\Z^2$. The
product of the knot exterior with $S^1$ has nonabelian group
because a nontrivial knot has nonabelian knot group. The
degree-two cap case follows from the identification in the
proof of Corollary~\ref{thm:exotic-transfer}.
\end{proof}

The distinction concerns pairs with a specified copy of $E$. The
diffeomorphism problem for the unmarked manifolds $Y_r(K)$ and $X_r$
remains unresolved by the complement calculation.

\subsection{Rank-two fillings from higher twists}
\label{subsec:higher-twist-rank-two}

Fix $E$ and the marking of Theorem~\ref{thm:twist-rank-two}. At any
fixed $r$, filling the section along $u$ and varying the knot among
$K_n,G_q,J_k$ leaves the absolute point evaluations equal to those of
$X_r$. The complements of $E$ nevertheless distinguish the marked pairs
within each family. For the higher twists in the $2+1+1$ model of
Subsection~\ref{subsec:higher-twist-braids}, use the two caps specified
there and send the preferred knot longitude to $m-4s\lambda_1$. The
direct filling is then $X_{-4s}$.

Write $P_K=S^1\times(S^3\setminus\Int\nuu K)$ for the closure of the
complement of $E$ in $Y_r(K)$. The commutator subgroup of $\pi_1(P_K)$
is the commutator subgroup of the knot group, since the circle factor
is central. Its rational first homology is the underlying vector space
of the rational Alexander module. Over the principal ideal domain
$\Q[t^{\pm1}]$ this module is a direct sum of cyclic torsion modules
whose orders multiply to $\Delta_K(t)$ up to a unit. The dimension of a
summand of order $f$ is the breadth of $f$, the difference between its
largest and smallest exponents. Breadth is additive under
multiplication. Thus the dimensions for $G_q$ and $J_k$ are $2q$ and
$6k+2$, respectively, by Proposition~\ref{prop:higher-twist-alexander}.

For the classical twist knots $K_n$, $n\ne0$, the breadth is always
two. Instead consider the cover of $P_K$ corresponding to the kernel of
$\pi_1(P_K)\to H_1(P_K;\F_2)$. This kernel is characteristic, so any
homeomorphism of complements lifts to the corresponding covers. The
cover is the product of the double cover of the circle and the double
cyclic cover of the knot exterior.
Filling the cyclic cover along the lifted meridian $\mu_K^2$ gives the
double branched cover of $S^3$ along $K$. The linking-number
homomorphism restricted to the cyclic cover takes only even values and
sends $\mu_K^2$ to two. Division by two gives a homomorphism to $\Z$
taking $\mu_K^2$ to one. Thus the subgroup generated by $[\mu_K^2]$ is
a free direct summand of first homology and is precisely the kernel of
the filling map. If $V$ is a Seifert
matrix of $K$, the first homology of the double branched
cover is presented by $V+V^T$~\cite[Chapter~9]{Lickorish}.
Thus the torsion subgroup of first homology of the canonical
cover has order $|\det(V+V^T)|=\lvert\Delta_K(-1)\rvert$,
since the circle factor contributes only a free summand. For
$K_n$ the order is $\lvert 4n-1\rvert$ by~\eqref{eq:twist-Alexander}.
The orders distinguish the pairs for all nonzero integers $n$.

The preceding comparisons fix $r$ and vary the knot. Fixing the
multisection gluing and twisting about the braid axis varies both. For
an axis of linking number $d$, the change in surgery coefficient has
magnitude $|k|d^2$ after $k$ full
twists~\cite[Section~1.2]{BakerMotegi}. Tracking both boundary maps
determines the sign.

\begin{samepage}
\begin{proposition}\label{prop:full-twist-cap}
Let $\beta$ be a disk braid with a single moving orbit of
degree $d\geq2$. In the $d+1$ complement, fix the gluing
at the multisection boundary by $(L,p,v)\mapsto(m,\lambda_1,\pm\lambda_2)$ with the
orientation convention of~\eqref{eq:twist-rank-two-pairing}.
For $k\in\Z$, filling the section boundary along $u+kz$ gives
$Y_{-d^2k}(J)$, where $J$ is the closure of
$\Delta_d^{2k}\beta$ and $\Delta_d^2$ is the positive
full twist on the $d$ strands.
\end{proposition}
\end{samepage}

\begin{proof}
Set $\beta_k=\Delta_d^{2k}\beta$. Use a complex coordinate
$w$ on the sphere with the singleton at infinity. A
counterclockwise rotation of the moving disk by one turn
is the positive full twist in the geometric braid convention.
The diffeomorphism
\[
 (w,u,v)\longmapsto \bigl(e^{2\pi iku}w,u,v\bigr)
\]
carries the moving braid to $\beta_k$ and takes $M_\beta$
to $M_{\beta_k}$. Choose the tubular
neighborhoods by transport and use the preferred
marking $(z_k,u_k,v_k)$ and $(p_k,L_k,v_k)$ for the
target complement. In the coordinate $1/w$ near the
singleton, rotation along $u$ has degree $-k$. Thus
$z\mapsto z_k$, $u\mapsto u_k-kz_k$ and $v\mapsto v_k$.
At the multisection boundary $p\mapsto p_k$ and
$L\mapsto L_k+a p_k$ for some integer $a$, because the
base projection of $L$ winds $d$ times around $u$
and has no $v$ component. In the target homology,
\[
 [L_k]+a[p_k]=d([u_k]-k[z_k])
             =d[u_k]+d^2k[p_k].
\]
Here $[L_k]=d[u_k]$ and $[z_k]=-d[p_k]$ by the linking-number
calculation in Proposition~\ref{prop:twist-braid-closures}. Comparing
coefficients of $[p_k]$ gives $a=d^2k$. At the section, $u+kz$ maps to
$u_k-kz_k+kz_k=u_k$, restoring the axis neighborhood. At the
multisection, the fixed gluing sends $L_k+d^2kp_k$ to $m$ and $p_k$ to
$\lambda_1$. Solving for the image of $L_k$ gives $m-d^2k\lambda_1$,
the defining slope of $Y_{-d^2k}(J)$.
\end{proof}

\subsection{Small-chamber counts in rank two}
\label{subsec:rank-two-counts}

An orientation-preserving diffeomorphism may permute the
conjugate pairs of characteristic classes of square eight.
The proof of Theorem~\ref{thm:rank-two-braids} therefore compares
the maxima of the absolute small-chamber counts for different
numbers of full twists. For rank two and signature zero, at
most two conjugate pairs enter the calculation.

Assume $b_2(X_0)=2$ and $\sigma(X_0)=0$. The intersection form
of $X_0$ is even or odd according as $X_0$ is homeomorphic to
$S^2\times S^2$ or $\CP^2\#\CPb{}^2$. In a hyperbolic basis
$a,b$ for the even form a characteristic class $2xa+2yb$ has
square eight precisely when $xy=1$. Hence the only conjugate pair
is $\pm(2a+2b)$. In a diagonal basis $h,e$ for the odd form with
$h^2=1$ and $e^2=-1$, the coefficients of a characteristic class
$xh+ye$ are odd. The equation
\[
                         (x-y)(x+y)=8
\]
gives the two pairs $\pm(3h+e)$ and $\pm(3h-e)$.

For a representative $c_i$ of the $i$th pair, denote by
$\mathcal S_{E,i}(\delta)$ the sum in
Subsection~\ref{subsec:degree-two-cap} for the restriction to $E$
of the $\Spin^c$ structure with first Chern class $c_i$. Set
\[
       A_i=\mathcal S_{E,i}(m),\qquad
       D_i=\mathcal S_{E,i}(\lambda_1).
\]
The direct filling calculation is the rank-two case of the
argument of Fintushel, Park and Stern~\cite[Theorem~1]{FPS}.

\begin{corollary}\label{cor:rank-two-twist-criterion}
For every $r\in\Z$ and knot $K\subset S^3$, the absolute
small-chamber count on $Y_r(K)$ for the $i$th pair is
$|A_i+rD_i|$. In particular, for a fixed braid and gluing map as
in Proposition~\ref{prop:full-twist-cap}, the section filling
along $u+kz$ gives the count $|A_i-d^2kD_i|$.
\end{corollary}

\begin{proof}
By Lemma~\ref{lem:filling-lattice}, the inclusions of $E$ identify
the square-eight pairs for all $r$ and $K$. Every class from
$H_2(\partial E;\Z)$ vanishes in $H_2(X_0;\Z)$. Hence the
restriction of $c_i$ to $\partial E$ vanishes. For each slope
$m+r\lambda_1$ the extension is unique, and the small chambers
correspond since $c_i^2=8$ and $b^+(E)=1$.

The longitude filling $E(\lambda_1)$ has $b_1=1$, $\chi=4$ and
$\sigma=0$, so $b^+=2$. Cap a surface in $E$ bounded by $\lambda_1$
with a meridian disk. The resulting surface meets the core torus once.
Since the core has square zero, the two classes span a unimodular plane
with intersection matrix
$\left(\begin{smallmatrix}0&1\\1&s\end{smallmatrix}\right)$, where $s$
is the square of the capped surface.

The core is a push-off of a boundary torus, so the first Chern class of
every extension evaluates to zero on the core. Its component in this
plane is therefore a multiple of the dual of the core and has square
zero. To obtain a basis of the orthogonal complement, lift a basis of
$H_2(X_0;\Z)$ to $E$ and subtract from each lift its intersection
number with the capped surface times the core class. This preserves
both the intersection matrix and the Chern class evaluations. The
square on the orthogonal complement is thus $c_i^2=8$. Every extension
has expected dimension zero.

With the homology orientations induced from $E$, the
Morgan-Mrowka-Szab\'o formula~\cite[Theorem~1.1]{MMS} gives
\[
 \mathcal S_{E,i}(m+r\lambda_1)
 =\mathcal S_{E,i}(m)+r\mathcal S_{E,i}(\lambda_1)=A_i+rD_i .
\]
Theorem~\ref{thm:twist-rank-two} gives the absolute count on
$Y_r(K)$. Proposition~\ref{prop:full-twist-cap} gives $r=-d^2k$.
\end{proof}

\begin{proof}[Proof of Theorem~\ref{thm:rank-two-braids}]
For an oriented smooth four-manifold $X$ homeomorphic to either
$S^2$-bundle over $S^2$, set
\[
 M(X)=\max_{\substack{c\ \mathrm{characteristic}\\ c^2=8}}
          \bigl|\SW_X^{\mathrm{small}}(c)\bigr|,
\]
where $c$ denotes the first Chern class of the $\Spin^c$ structure.
Conjugation preserves the absolute small-chamber count, and an
orientation-preserving diffeomorphism permutes the conjugate pairs.
Hence $M(X)$ is an oriented diffeomorphism invariant.

First suppose $X$ admits a symplectic form $\omega$ inducing the given
orientation. The bound $M(X)\leq1$ follows by considering the sign of
$K_\omega\cdot[\omega]$, where $K_\omega$ is the symplectic canonical
class. This pairing is nonzero since $K_\omega^2=8$ and $b^+(X)=1$. If
it is negative, Liu's theorem~\cite[Theorem~B]{LiuWall} implies that
$X$ is rational or ruled. As in the proof of
Corollary~\ref{cor:rank-two-symplectic}, $X$ is a standard $S^2$-bundle
over $S^2$. Both standard bundles admit metrics of positive scalar
curvature, so $M(X)=0$.

Suppose $K_\omega\cdot[\omega]>0$. Choose the positive cone containing
$[\omega]$. In each conjugate pair of square eight choose the unique
representative $c$ with $c\cdot[\omega]<0$. For this sign the zero
perturbation lies in the negative chamber in the convention
of~\cite[Section~2]{LiLiuCone}. In particular, the small chamber for
$-K_\omega$ is the Taubes chamber, so
\[
            \bigl|\SW_X^{\mathrm{small}}(-K_\omega)\bigr|=1
\]
by Taubes's theorem~\cite[Theorem~2.2]{LiLiuCone}.
Suppose $X$ contains no smoothly embedded sphere of square $-1$.
Then $X$ is symplectically minimal. Both $c$ and $-K_\omega$
are characteristic, so $c=-K_\omega+2a$ for some $a\in H^2(X;\Z)$.
Since
$K_\omega^2>0$, a nonzero invariant
in the negative chamber implies $a=0$ by Li and
Liu~\cite[Lemma~3.2{\rm(II.1)}]{LiLiuCone}.
Thus only the canonical pair contributes.

Suppose instead that $X$ contains a smoothly embedded sphere of
square $-1$, and let $e$ be the Poincar\'e dual of the sphere.
The form is odd and $e^\perp$ is generated by a class $h$ of
square one. The reflection
\[
                   x\longmapsto x+2(x\cdot e)e
\]
is induced by an orientation-preserving diffeomorphism supported
in a tubular neighborhood of the sphere. Indeed, identify the
neighborhood with $\CPb{}^2\setminus\Int B^4$, with the sphere
as a projective line. Choose the ball in the complementary affine
chart, centered at the origin. Complex conjugation preserves the
four-dimensional orientation and reverses the orientation of the
line. On the boundary of the ball, conjugation is the restriction
of an element of $\mathrm{SO}(4)$. A path to the identity in
$\mathrm{SO}(4)$ gives a modification in a collar that extends by
the identity over the complement. Since the common boundary is $S^3$,
Mayer-Vietoris identifies the second cohomology of the complement
with $e^\perp$. The diffeomorphism therefore fixes $e^\perp$
pointwise and sends $e$ to $-e$.
In particular, the reflection interchanges the two pairs
$\pm(3h+e)$ and $\pm(3h-e)$.
Since the canonical pair has absolute count one, both pairs
have absolute count one. Hence $M(X)\leq1$ in both parities.

Each $Y_{-d^2k}(J_k)$ is homeomorphic to $X_0$ by
Lemma~\ref{lem:filling-lattice}. By Corollary~\ref{cor:rank-two-twist-criterion},
\[
 M_k=M\bigl(Y_{-d^2k}(J_k)\bigr)=\max_i |A_i-d^2kD_i|.
\]
Fix an index $i$ with $D_i\ne0$. If $M_k\leq1$ and $M_\ell\leq1$
for distinct integers $k,\ell$, then
\[
 4\leq d^2|k-\ell|\,|D_i|
 \leq |A_i-d^2kD_i|+|A_i-d^2\ell D_i|\leq2,
\]
a contradiction. Thus $M_k>1$ with at most one exception.
The symplectic bound and the vanishing of the small-chamber
invariants on the standard bundles prove \textup{(i)}.

Put $D=\max_i|D_i|>0$. For sufficiently large positive $k$, each
function $|A_i-d^2kD_i|$ is affine with slope $d^2|D_i|$. Among the
functions of maximal slope, one with largest constant term eventually
dominates all the others. Thus $M_k$ is eventually affine with slope
$d^2D>0$, proving \textup{(ii)}.

Finally, suppose $X_0$ admits a symplectic form inducing the
construction orientation. Then $M_0=M(X_0)\leq1$, so the only
possible exception in \textup{(i)} is $k=0$. Since $|A_i|\leq1$
for every $i$, the triangle inequality gives
\[
                 d^2kD-1\leq M_k\leq d^2kD+1
                 \qquad (k\geq1),
\]
where the lower bound follows by choosing $i$ with $|D_i|=D$.
The intervals are pairwise disjoint since $d^2D\geq4$. Hence
the positive integers $k$ give pairwise distinct oriented
diffeomorphism types, proving \textup{(iii)}.
\end{proof}

Table~\ref{tab:higher-twist-rank-two} illustrates the distinction
between choosing the slope and determining it by a twist. In the first
two rows the longitude coefficient $r$
in~\eqref{eq:twist-rank-two-pairing} is chosen separately for each
knot. In the third row the multisection gluing is fixed, and
Proposition~\ref{prop:full-twist-cap} forces $r=-9k$. In each row the
slopes are distinct. If some $D_i\ne0$, the maximum absolute count
distinguishes the closures within each row for all sufficiently
negative $r$.

\begin{table}[!ht]
\centering
\begin{tabular}{@{}lcc@{}}
\toprule
Braid closure & Direct slope coefficient $r$ &
  Absolute count\\
\midrule
$K_n$, $\lvert n\rvert\geq3$ & $-4j(n)$ & $\lvert A_i-4j(n)D_i\rvert$\\
$G_q$, $q\geq1$ & $-4q$ & $\lvert A_i-4qD_i\rvert$\\
$J_k$, $k\geq1$ & $-9k$ & $\lvert A_i-9kD_i\rvert$\\
\bottomrule
\end{tabular}
\caption{Square-eight small-chamber counts by conjugate pair.
The index is $j(n)=2n-1$ for $n>0$ and $j(n)=-2n$ for $n<0$.}
\label{tab:higher-twist-rank-two}
\end{table}

At the untwisted slope $r=0$, the three-strand braid
$\sigma_1^{-1}\sigma_2\sigma_1^3\sigma_2$ closes to $5_2$
and gives the counts $\lvert A_i\rvert$. Any nonzero
$A_i$ distinguishes the closure for $5_2$ from the standard bundle of
the corresponding parity. If $X_0$ is symplectic in the construction
orientation and $D_i\ne0$ for some $i$, the same three-strand braid
gives
\[
 M\bigl(Y_{-9k}(J_k)\bigr)\geq 9|k|\,|D_i|-|A_i|
                         \geq 9|k|-1
 \qquad (k\ne0).
\]
In particular, a single full twist in either direction gives an
exotic smoothing with no symplectic form inducing the construction
orientation.

A single auxiliary Luttinger filling determines all the extension sums
$D_i$ under the following framing hypothesis. The argument adapts
Kronheimer's auxiliary surgery~\cite[proof of
Theorem~11.1]{KronheimerFixedTorus} to both parities and every positive
framing coefficient $q$. For the related argument in odd parity, see
Szab\'o~\cite[proof of Theorem~1.2]{SzaboOdd}. The choice of $m+3\ell$
makes the difference between the two signed counts divisible by three,
while the symplectic bound limits its absolute value to two.

\begin{corollary}\label{cor:lagrangian-braids}
Let $T$ be a Lagrangian torus in a closed connected symplectic
four-manifold $V$ with $\chi(V)=4$ and $\sigma(V)=0$. Suppose
$E=V\setminus\Int\nuu T$ has infinite cyclic fundamental group.
Let $\mu$ be a meridian of $T$ and let $\ell$ be the Lagrangian
push-off of a simple closed curve representing a primitive class
in $H_1(T;\Z)$. Suppose that for some integers $a$ and $q$,
with $q\geq1$, the inclusion into $E$ induces
\[
        m=\mu+a\ell\longmapsto e,\qquad
        \ell\longmapsto qe
        \quad\text{in } H_1(E;\Z)=\Z\langle e\rangle .
\]
Set $\lambda_1=\ell-qm$ and $X_r=E(m+r\lambda_1)$. Complete
$(m,\lambda_1)$ to a boundary basis by a second zero-linking
longitude $\lambda_2$. Then $X_0$ is a symplectic exotic
smoothing of $S^2\times S^2$ or $\CP^2\#\CPb{}^2$ according
to the parity of the intersection form. Moreover,
$D_i=-qA_i$ for every $i$ and $\max_i|A_i|=1$.
For every $r\in\Z$ and knot $K\subset S^3$,
\[
             M\bigl(Y_r(K)\bigr)=M(X_r)=|1-qr|,
\]
where $M$ is the maximum absolute small-chamber count over the
characteristic classes of square eight.

For every $d$-strand braid with knot closure, $d\geq2$, the section
fillings of Theorem~\ref{thm:rank-two-braids} satisfy
\[
                M\bigl(Y_{-d^2k}(J_k)\bigr)=|1+qd^2k|.
\]
Every $k\ne0$ gives an exotic smoothing admitting no symplectic
form inducing the construction orientation. The fillings for
$k\geq0$ are pairwise nondiffeomorphic as oriented four-manifolds.
\end{corollary}

\begin{proof}
The pair $(\mu,\ell)$ extends to a basis of $H_1(\partial E;\Z)$.
The change from $(\mu,\ell)$ to $(m,\lambda_1)$ has determinant
one, since
\[
 \begin{vmatrix}1&-q\\ a&1-aq\end{vmatrix}=1.
\]
Subtracting a multiple of $m$ from the third basis element gives
a second longitude $\lambda_2$ nullhomotopic in $E$. Thus
$(m,\lambda_1,\lambda_2)$ is a marking as in
Theorem~\ref{thm:twist-rank-two}.

Consider the two Luttinger fillings
\[
 X_0=E(\mu+a\ell),\qquad Z=E(\mu+(a+3)\ell)=E(m+3\ell).
\]
Both admit symplectic forms inducing the given
orientations~\cite[Proposition~2.2]{ADK}. By the Seifert-van Kampen
theorem,
\[
             \pi_1(X_0)=1,\qquad \pi_1(Z)=\Z/(1+3q)\Z .
\]
Torus surgery preserves the Euler characteristic and signature.
Hence both fillings have $b_2=2$ and $b^+=1$.
By Freedman's classification~\cite{Freedman}, $X_0$ is
homeomorphic to the standard $S^2$-bundle over $S^2$ of the
corresponding parity.

Let $\omega$ be the symplectic form on $Z$. Since $\pi_1(Z)$
is finite and nontrivial, $Z$ is neither rational nor ruled.
By Liu's theorem~\cite[Theorem~B]{LiuWall},
$K_\omega\cdot[\omega]\geq0$. Since $K_\omega^2=8$ and
$b^+(Z)=1$, the inequality is strict.

Choose lifts in $H_2(E;\Z)$ of a basis of $H_2(X_0;\Z)$ as in
Lemma~\ref{lem:filling-lattice}. The images in $H_2(Z;\Z)$
have the same unimodular intersection matrix. Since $b_2(Z)=2$,
the images form a basis modulo torsion. Use the resulting lattice
isomorphism to identify the characteristic classes of $X_0$ with
the characteristic classes of $Z$ modulo torsion.

The lifts and the boundary classes generate $H_2(E;\Z)$. The boundary
classes are orthogonal to the lifts, so their images vanish modulo
torsion in both fillings. Consequently the evaluations on the lifts
determine the restriction of the first Chern class to $E$. Indeed,
$H_1(E;\Z)=\Z$, so the universal coefficient theorem identifies
$H^2(E;\Z)$ with $\operatorname{Hom}(H_2(E;\Z),\Z)$. There is no
two-torsion in this group, and the first Chern class determines the
restricted $\Spin^c$ structure. Thus the extensions of $\mathfrak
s_i|_E$ to $Z$ are exactly the structures with first Chern class $c_i$
modulo torsion.

Write $B_i=\mathcal S_{E,i}(m+3\ell)$. Since $b^+(E)=1$
and $c_i^2=8$, the small chambers correspond under the
identification of the positive cones. Let $\mathfrak s_\omega$
denote the canonical $\Spin^c$ structure on $Z$. Since
$c_1(\mathfrak s_\omega)=-K_\omega$ pairs negatively with
$[\omega]$, the small chamber is the Taubes chamber.
Every $\Spin^c$ structure with first Chern class $-K_\omega$
modulo torsion has the form $\mathfrak s_\omega\otimes L$ with
$2c_1(L)$ torsion. Hence $c_1(L)$ is torsion and
$c_1(L)\cdot[\omega]=0$. By Taubes's theorem~\cite[Theorems~2.2 and~2.9{\rm(1)}]{LiLiuCone}, the canonical
structure has absolute count one and every nontrivial torsion
twist has count zero. Conjugation gives the same conclusion for
the opposite sign.

If $Z$ contains no smoothly embedded sphere of square $-1$, then $Z$ is
symplectically minimal. Up to conjugation take $c_i\cdot[\omega]<0$.
For an extension $\mathfrak s_\omega\otimes L$ with first Chern class
$c_i$ modulo torsion, a nonzero small-chamber count implies $c_1(L)=0$
by Li and Liu~\cite[Lemma~3.2{\rm(II.1)}]{LiLiuCone}. Hence only the
canonical pair contributes.

If $Z$ contains a smoothly embedded sphere of square $-1$, the
reflection constructed in the proof of
Theorem~\ref{thm:rank-two-braids} interchanges the two square-eight
pairs modulo torsion. Pullback and conjugation then give exactly one
nonzero count of absolute value one over each of the four classes
modulo torsion. Thus no cancellation occurs in the sum for a
contributing class, and in both cases
\[
                         \max_i |B_i|=1.
\]

Since $m+3\ell=(1+3q)m+3\lambda_1$, the
Morgan-Mrowka-Szab\'o formula~\cite[Theorem~1.1 and Remark~1.2]{MMS}
with the homology orientations induced from $E$ gives
\[
 B_i=(1+3q)A_i+3D_i=A_i+3(qA_i+D_i).
\]
The symplectic bound in the proof of
Theorem~\ref{thm:rank-two-braids} gives $|A_i|\leq1$. Thus
\[
              3|qA_i+D_i|=|B_i-A_i|\leq2.
\]
Integrality implies $D_i=-qA_i$ and $B_i=A_i$ for every $i$.
In particular, $M(X_0)=1$, whereas both standard bundles have
vanishing small-chamber invariants. Hence $X_0$ is exotic and
$D_i\ne0$ for some $i$. By Theorem~\ref{thm:twist-rank-two} and
Corollary~\ref{cor:rank-two-twist-criterion},
\[
 M\bigl(Y_r(K)\bigr)=M(X_r)
 =\max_i |A_i+rD_i|=|1-qr|.
\]
Proposition~\ref{prop:full-twist-cap} gives $r=-d^2k$.
The remaining assertions follow from
Theorem~\ref{thm:rank-two-braids}\,\textup{(iii)} and the strict
increase of $1+qd^2k$ for $k\geq0$.
\end{proof}

\smallskip
\noindent\emph{Comparison of the three constructions.}
In the notation of Corollary~\ref{cor:lagrangian-braids}, the
integer $q$ records the image of the Lagrangian push-off in
$H_1(E;\Z)$, and $r$ is the coefficient of the zero-linking
longitude in the direct filling slope. Table~\ref{tab:rank-two-comparison}
gives the values of $M$ obtained from the formula $|1-qr|$.

\begin{table}[!ht]
\centering
\begin{tabular}{@{}lcccc@{}}
\toprule
Construction & Parity & $q$ & $r$ & $M$\\
\midrule
Kronheimer~\cite{KronheimerFixedTorus} & Even & $2$ & $2n$ &
  $\lvert4n-1\rvert$\\
Szab\'o~\cite{SzaboOdd} & Odd & $1$ & $-n$ & $n+1$\\
Three-strand braid & Either & $q\geq1$ & $-9k$ &
  $\lvert1+9qk\rvert$\\
\bottomrule
\end{tabular}
\caption{Maximum absolute small-chamber counts of square eight
from Corollary~\ref{cor:lagrangian-braids}, with $n\geq0$ and
$k\in\Z$. The first two rows concern direct fillings. The last
row concerns section fillings with the multisection gluing fixed.}
\label{tab:rank-two-comparison}
\end{table}

For the fixed torus in Kronheimer's symplectic homotopy
$S^2\times S^2$, the meridian $m$ generates the exterior group
and the Lagrangian push-off $\ell$ represents twice the
generator~\cite[Theorem~1.1 and Section~10.1]{KronheimerFixedTorus}.
Thus $a=0$, $q=2$ and $\lambda_1=\ell-2m$. The slope
$s_n$ of~\cite[equation~{\rm(10.2)}]{KronheimerFixedTorus}
satisfies
\[
             s_n=(4n-1)m-2n\ell=-(m+2n\lambda_1).
\]
Reversing the sign of a filling slope preserves the filling.
Hence Kronheimer's $N_n$ is $X_{2n}$, and the formula gives
$|4n-1|$ as in~\cite[Theorem~1.2]{KronheimerFixedTorus}.

For Szab\'o's construction, take $V$ to be the symplectic
manifold before surgery on the Lagrangian torus at $C_2$.
The meridian is $s_0$ and the Lagrangian push-off $\ell$
generates the exterior group~\cite[equation~{\rm(4.9)}, Proposition~5.1 and Section~7]{SzaboOdd}.
Write $[s_0]=\kappa[\ell]$ in $H_1(E;\Z)$. In the notation of~\cite[proof of Theorem~1.2]{SzaboOdd}, set
$\lambda=s_0-\kappa\ell$. Then
\[
          m=s_0+(1-\kappa)\ell=\lambda+\ell,\qquad
          \lambda_1=\ell-m=-\lambda.
\]
Thus $a=1-\kappa$, $q=1$, and $X_0$ is the manifold denoted by
$X_1$ in~\cite[Theorem~1.1]{SzaboOdd}. The slope $m+n\lambda$
is $m-n\lambda_1$, so Szab\'o's $Y_n$ is the direct filling
$X_{-n}$. Szab\'o proves unboundedness of the counts on the
extensions of the canonical class. Corollary~\ref{cor:lagrangian-braids}
gives the exact maximum $M(X_{-n})=n+1$ for $n\geq0$.

For a three-strand braid, Proposition~\ref{prop:full-twist-cap}
gives $r=-9k$. The two values $q=2$ and $q=1$ give the respective
counts $|1+18k|$ and $|1+9k|$. The equality of the counts for
$Y_{-9k}(J_k)$ and $X_{-9k}$ leaves open the diffeomorphism
problem for the unmarked manifolds when $J_k$ is nontrivial.

More generally, take $\beta=\sigma_1\cdots\sigma_{d-1}$
for $d\geq2$. Then
$\Delta_d^2=\beta^d$, so $J_k$ is the torus knot $T(d,dk+1)$.
At $k=0$ the braid closure is the unknot and the filling is
$X_0$. For $k\geq1$ the same gluing at the multisection gives
infinitely many nonsymplectic exotic smoothings in the
construction orientation. Even after forgetting the orientation,
infinitely many diffeomorphism types remain, since each unoriented
diffeomorphism type gives at most two oriented types.

\subsection{Stabilization of the two-exterior closures}
\label{subsec:two-exterior-stabilization}

\begin{proposition}\label{prop:211-stable}
Assume both exteriors of $Z_{k,\ell}$ have parity-adapted
markings and meridional fillings diffeomorphic to $S^4$.
If $B$ is the standard $S^2$-bundle over $S^2$ of the parity of $Z_{k,\ell}$, then
\[
 Z_{k,\ell}\#(S^2\times S^2)\cong B\#(S^2\times S^2).
\]
\end{proposition}

\begin{proof}
Return to the two-exterior closure $Z_{k,\ell}$ of
Section~\ref{sec:closures}. In the meridionally capped collar with
coordinates $(c,u,v)$, perform surgery on the product-framed
$u$-circle. As in Proposition~\ref{prop:31-stable}, the common boundary
after surgery is $\#_2(S^1\times S^2)$. Cap both sides with copies of
the product of a punctured torus and $D^2$. Since $A_y(k)$ sends $u$ to
$m_y$ and $A_z(\ell)$ sends $u$ to $\lambda_{z,2}$, the two closed
fillings are $E_y(m_y)\cong S^4$ and $E_z(\lambda_{z,2})$.

Choose $v,c+\ell v$ as the tangent basis for the $u$-cap.
The $z$-gluing sends $v,c+\ell v$ to $m_z,\lambda_{z,1}$, respectively.
The two attaching loops in the proof of
Proposition~\ref{prop:31-stable} therefore represent $m_z$
and the trivial element of $\pi_1(E_z(\lambda_{z,2}))$.
On the $y$ side, $v$ maps to $\lambda_{y,2}$ and hence has
spin value $1$ in $E_y(m_y)$. On the $z$ side the spin
structure with vector $(1,0,1)$ extends over the
$\lambda_{z,2}$-cap and has value $1$ on the product-framed
$m_z$-core. As in Proposition~\ref{prop:31-stable}, the two spin
structures agree on a regular neighborhood of the paired $v$-circle.
Thus the first two-handle has the product framing. By
Lemma~\ref{lem:two-framed-meridian-surgeries}, surgery on the
$m_z$-core gives $S^2\times S^2$. Surgery on the second circle in a
disjoint ball gives a connected sum with a standard sphere bundle.

In even parity the spin value on the product-framed $u$ is
bounding by~\eqref{eq:spin-pullbacks}. Both standard summands
must be even. In odd parity the equivalence of the two
stabilizations for simply connected nonspin
manifolds~\cite[Proposition~5.2.4]{GompfStipsicz} gives the claimed sum.
\end{proof}

Under the same hypotheses, Proposition~\ref{prop:one-unknotted}
determines the unstabilized type whenever one outer torus is unknotted.
Whether an unstabilized $Z_{k,\ell}$ with both outer tori
knotted in standard four-spheres is exotic remains open.
In either parity, Theorem~\ref{thm:sw-intro} gives small-chamber
vanishing, and Corollary~\ref{cor:rank-two-symplectic} applies
in either orientation.

\section{Pair-of-pants bundles and Stein doubles}
\label{sec:pants-stein-doubles}

\subsection{The original braid and higher-genus bases}
\label{sec:higher-genus}

The monodromies that motivated the $2+1+1$ model occur in the
aspherical Stein block $\mathcal E_k$ of~\cite{AAPY}, a
$\Sigma_{0,4}$-bundle over a pair of pants $Q$. For $k=1$ the
monodromies about two boundary circles of $Q$ are
\[
                         \sigma_1,\qquad \sigma_2^2.
\]
The subgroup $\langle\sigma_1,\sigma_2^2\rangle$ has orbit sizes
$2,1,1$. The obstruction to using these same two braids over $T^2$
persists after the boundary circles of the fiber are collapsed to
marked points.

\begin{proposition}\label{prop:no-torus-original}
No nonsingular $\Sigma_{0,4}$-bundle over $T^2$ has standard
monodromies $\sigma_1$ and $\sigma_2^2$.
\end{proposition}

\begin{proof}
The two standard generators of $\pi_1(T^2)$ commute. After collapsing
the boundary circles, work in
$B_3/\langle\Delta^2\rangle\cong\operatorname{PSL}(2,\Z)$. In the usual
matrix representation the two images act by $x\mapsto x+1$ and
$x\mapsto x/(1-2x)$. The first fixes only $\infty$ and the second moves
$\infty$ to $-1/2$, so the two images cannot commute. Rotations of
boundary circles do not affect these images.
\end{proof}

The closed-base construction in~\cite[Theorem~5.3]{AAPY}
doubles $Q$ and inserts any additional handles where the
configuration map is constant. For $g\ge2$ the resulting surfaces in
$\Sigma_g\times S^2$ consist of a double section of genus $2g-1$ and
two sections of genus $g$. Denote the exterior of the union by $M_g$.
Then
\begin{equation}\label{eq:higher-boundary}
 \partial M_g\cong
 (\Sigma_{2g-1}\times S^1)\sqcup
 (\Sigma_g\times S^1)\sqcup(\Sigma_g\times S^1)
\end{equation}
and
\begin{equation}\label{eq:higher-chi}
                         \chi(M_g)=4g-4.
\end{equation}

\begin{proposition}\label{prop:higher-euler-obstruction}
Suppose the three ends in~\eqref{eq:higher-boundary} are converted to
$T^3$ ends by products of compression bodies with $S^1$. Attaching
two $\Z$-torus exteriors and one copy of $T^2\times D^2$ then gives
Euler characteristic $4g$. For $g\ge2$, the resulting manifold
cannot be a homotopy
$S^2\times S^2$.
\end{proposition}

\begin{proof}
A compression-body product with $S^1$ has Euler characteristic zero.
The two torus exteriors contribute four in total and the torus cap
contributes zero. Equation~\eqref{eq:higher-chi} gives $4g$.
\end{proof}

Doubling the pair-of-pants $3+1$ model of
Subsection~\ref{sec:31-pants} and inserting trivial handles
gives a connected degree-three multisection of genus $3g-2$ and one
section of genus $g$. The exterior has boundary
\[
             (\Sigma_{3g-2}\times S^1)\sqcup
             (\Sigma_g\times S^1)
\]
and Euler characteristic $4g-4$. Converting the two ends
to $T^3$ by the same compression-body products and
attaching two $\Z$-torus exteriors gives Euler
characteristic $4g$. Hence a simply connected closure of rank two in
either construction requires $g=1$.

For $h\ge2$, the center of
$\pi_1(\Sigma_h\times S^1)$ is the normal-circle factor and is
characteristic. Hence no boundary diffeomorphism can exchange a normal
meridian with a surface longitude. The compression bodies change the
boundary before gluing.

\subsection{The double of the original block}
\label{sec:full-double}

Doubling the base gives the Euler characteristic obstruction of
Proposition~\ref{prop:higher-euler-obstruction}. Doubling the total
space along its entire boundary gives Euler characteristic
$2(-1)(-2)=4$, since the base and fiber have Euler characteristics $-1$
and $-2$. It remains to choose a boundary diffeomorphism for which the
double is simply connected and spin.

Let $\mathcal E=\mathcal E_1$ be the original $\Sigma_{0,4}$-bundle
over the pair of pants $Q$ in~\cite[\S5]{AAPY}, and let
$L=\partial\mathcal E$. For an orientation-preserving
self-diffeomorphism $\phi$ of $L$, write
\begin{equation}\label{eq:full-double}
 D_\phi=\mathcal E\cup_\phi(-\mathcal E).
\end{equation}

\begin{theorem}\label{thm:double-candidate}
There is an orientation-preserving diffeomorphism $\phi$ of $L$
such that $D_\phi$ is simply connected and spin. Consequently
$D_\phi$ is homeomorphic to $S^2\times S^2$. For every gluing with
$b_1(D_\phi)=0$, the small-chamber Seiberg-Witten invariants of
$D_\phi$ vanish.
\end{theorem}

\begin{proof}
The proof uses a divisor in $\CP^1_t\times\CP^1_x$ to locate four
disjoint tori in $L$. Twists along these tori kill the two base
generators and the fiber meridians in the double. Consider the curves
\[
 B=\{t=x^2\},\qquad Y=\{x=1\},\qquad Z=\{x=\infty\},\qquad
 V_i=\{t=i\},\quad i\in\{0,1,\infty\}.
\]
Over a small positive basepoint the four punctures, in order, are
$-\sqrt t,\sqrt t,1,\infty$. A positive loop $a$ about zero
exchanges the first two punctures by $\sigma_1$. A positive
loop $b$ about one moves the second around the third by
$\sigma_2^2$. Thus the open complement is the interior of the
braided block.

Blow up the tangency at zero twice, and denote the proper first
exceptional curve and the second exceptional curve by $R_0,T_0$.
The second blowup resolves the ordinary triple point remaining after
the first blowup. Over $t=1$, blow up the triple point of $B,Y,V_1$,
with exceptional curve $U_1$. At infinity write $v=1/t$ and
$w=1/x$. The curve $B$ has equation $v=w^2$, while $V_\infty$ and $Z$
have equations $v=0$ and $w=0$. The first blowup separates $Z$
from the remaining triple point. The second blowup resolves the triple point.
Denote the proper first exceptional curve and the second
exceptional curve by $R_\infty,T_\infty$.

Orient the boundary of a small plumbing neighborhood of the resulting
normal crossings divisor as the boundary of the complement. To identify
this boundary with $L$, choose small disks about $0,1,\infty$ in the
base and tubular neighborhoods of the punctures over the complementary
pair of pants. At a crossing of two vertical components, a local base
coordinate is a unit times a monomial in the two normal coordinates.
Replacing a level of its absolute value by the rounded boundary of
product tubes gives a collar isotopy. At a crossing of a vertical and a
horizontal component, the base coordinate is a unit times a power of
the vertical normal coordinate. The same truncation rounds the original
bundle corner. The tubes about the horizontal components over the pair
of pants give the vertical boundary of the bundle. These
identifications match the rounded boundaries and their pieces.

The plumbing graph has one vertex for each circle-bundle piece and one
edge for each intersection torus. The edges, grouped by the value of
$t$, are
\[
\begin{array}{c|lllll}
0 & V_0T_0 & BT_0 & R_0T_0 & YV_0 & ZV_0\\
1 & BU_1 & YU_1 & V_1U_1 & BV_1 & ZV_1\\
\infty & BT_\infty & V_\infty T_\infty & R_\infty T_\infty
       & R_\infty Z & YV_\infty
\end{array}
\]
Choose the spanning tree with edges
\[
 ZV_0,\ V_0T_0,\ BT_0,\ R_0T_0,\ BU_1,\ YU_1,\ ZV_1,
 \ V_\infty T_\infty,\ R_\infty T_\infty,\ R_\infty Z.
\]
Use the indicated spanning tree to base the vertex groups at the
vertex $Z$. The images of the vertex groups generate $\pi_1(\mathcal
E)$. The circle bundle over the punctured $Z$ contains the lifts of
$a,b$ along the section at infinity and the fiber meridian $z$. In a
fiber over a small positive value of $t$, the $V_0$ piece contains the
meridian $y$. The path through $V_0,T_0$ gives a meridian $p$ of a
moving puncture. Indeed, near
$T_0$ use the blowup chart $t=x^2 h$, where $T_0$ is $x=0$, the
$V_0$ end is $h=0$, and the $B$ end is $h=1$. In a fixed small
fiber the path from the $V_0$ end to the $B$ end lifts under
$x^2=t/h$ to an arc approaching one of the two punctures.
Choose Artin basing arcs in the fiber with meridians ordered
$p,q,y,z$. The half-twist relation expresses $q$ in terms of $a,p$.
Hence the images of the vertex groups contain the fiber generators and
lifts of the base generators.

On the four tori outside the tree listed below, take the normal
circle to the indicated component as the twisting slope.
\[
\begin{array}{c|cccc}
\text{torus} & BV_1 & YV_\infty & YV_0 & V_1U_1\\
\text{component} & B & Y & V_0 & V_1
\end{array}
\]
The four slopes are conjugate in $\pi_1(\mathcal E)$ to $p$ or $q$,
$y$, $a$ and $b$, respectively. For the last two slopes, move the
normal circle to a smooth point of the proper vertical fiber away from
the exceptional curves. The blowdown is an isomorphism near the chosen
point and identifies the normal circle with a small loop in the
$t$-coordinate at fixed $x$. For a sufficiently small loop an arc from
$x$ to the section at infinity avoids the punctures along the entire
loop. Thus the vertical meridians are conjugate to the section lifts
of $a$ and $b$.

For a primitive slope $v$ on any of the four tori, use the collar
diffeomorphism
\[
 (x,s)\longmapsto (x+\rho(s)v,s),\qquad x\in\R^2/\Z^2,
\]
where $\rho$ is zero near one end and one near the other. Let $\phi$ be
the product of the four twists in disjoint collars. The paths in the
spanning tree avoid these collars, so $\phi$ fixes the based vertex
groups. A loop representing the stable letter of a twisted edge crosses
its collar once. Its image differs from the original loop by the
corresponding slope, up to conjugacy and sign. The stable letter for
$BT_\infty$ is fixed.

In the double the two inclusions of $\pi_1(\mathcal E)$ agree on the
vertex groups and hence on the entire group. The four stable-letter
relations therefore kill the four twisting slopes. This kills $a,b,y$
and one of $p,q$. The half-twist relation kills the other moving
meridian, and $pqyz=1$ gives $z=1$. With $j:\pi_1(L)\to\pi_1(\mathcal
E)$ induced by inclusion, van Kampen's theorem gives
\begin{equation}\label{eq:double-pi1}
 \pi_1(D_\phi)\cong
 \pi_1(\mathcal E)\big/\langle\!\langle
          j\phi_*(\ker j)\rangle\!\rangle =1.
\end{equation}

The embedding $\mathcal E\hookrightarrow B^4$ supplies a spin
structure. On a collar torus use the constant tangent frame together
with the collar direction. A spin structure is periodic on a slope if
its spin holonomy in this frame is trivial, equivalently if its spin
value is $0$. The derivative of a torus twist is a shear homotopic to
the identity relative to the collar ends. Thus the change in spin
holonomy along a transverse loop crossing the collar once is the
holonomy along the twisting slope. A twist preserves every spin
structure periodic along its slope.

The four slope classes $[p],[y],[a],[b]$ form a basis of $H_1(\mathcal
E;\Z)$ because the monodromies impose only $[p]=[q]$ on fiber homology.
Adding a class in $H^1(\mathcal E;\F_2)$ therefore makes the spin
structure periodic on all four slopes simultaneously. Its boundary
restriction is fixed by $\phi$, so the double is spin.

The block has $b_1=4$, $b_2=5$, and $b_3=0$~\cite[Proposition~5.2]{AAPY}. The absolute intersection form of
$\mathcal E$ vanishes by the embedding in $B^4$.
Additivity across the full boundary gives
\begin{equation}\label{eq:double-numerics}
 \chi(D_\phi)=4,\qquad \sigma(D_\phi)=0.
\end{equation}
The simply connected spin double therefore has intersection form
$H$, and Freedman's theorem~\cite{Freedman} gives the claimed
homeomorphism.

For the vanishing assertion with arbitrary gluing and $b_1=0$, the
homology spectral sequence of the surface bundle identifies
$H_2(\mathcal E;\Z)$ with
$H_1(Q;H_1(\Sigma_{0,4};\Z))$. In the cellular complex for
$Q\simeq a\vee b$, the second monodromy acts trivially on fiber
homology and the first exchanges $[p],[q]$. Thus
\[
 H_2(\mathcal E;\Z)\cong
 \ker((\sigma_1)_*-1)\oplus H_1(\Sigma_{0,4};\Z).
\]
The first summand is generated by $[y],[z]$ carried along $a$,
and the second by any three puncture meridians carried along
$b$. The five resulting tori can be pushed into $\mathcal E$
from the horizontal-vertical corners and have trivial normal
bundles.

The pair sequence and Poincar\'e-Lefschetz duality give
$b_1(L)=b_1(\mathcal E)+b_2(\mathcal E)=9$, since the absolute
intersection form of $\mathcal E$ is zero and
$H_1(L;\Q)\to H_1(\mathcal E;\Q)$ is surjective. For a double
with $b_1(D_\phi)=0$, the Mayer-Vietoris homomorphism
\[
 H_1(L;\Q)\longrightarrow
 H_1(\mathcal E;\Q)\oplus H_1(\mathcal E;\Q)
\]
is surjective with one-dimensional kernel. Since $b_2(D_\phi)=2$,
the image of the two copies of $H_2(\mathcal E;\Q)$ has dimension
one. At least one peripheral square-zero torus survives in
$H_2(D_\phi;\Q)$. The form has type $(1,1)$, and the first
Chern class of every $\Spin^c$ structure of nonnegative
expected dimension has square at least eight. Applying the
small-chamber genus-one adjunction argument from the proof of
Theorem~\ref{thm:sw-intro} gives the vanishing.
\end{proof}

The same vanishing argument applies when the singleton sections are
$x=1$ and $x=-1$ and the only removed vertical fibers are at $0$ and
$\infty$. Both sections meet $t=x^2$ transversely over $t=1$. Resolving
the two end tangencies requires four blowups. Denote the resulting
surface by $A$, the divisor plumbing by $N$, the compact complement by
$P$ and the common boundary by $L_P$.

The divisor has nine sphere components and twelve intersections. Its
classes span $H_2(A;\Q)$. Over each end, the proper transform of the
first exceptional curve and the second exceptional curve generate both
exceptional classes. A singleton section and a proper vertical fiber
give the two ruling classes modulo the exceptional classes. Hence the
absolute form of $P$ vanishes. The divisor has Euler characteristic
$2\cdot9-12=6$, so $\chi(P)=8-6=2$. The exact sequence of $(A,P)$ gives
$b_1(P)=9-6=3$.
Excision identifies $H_2(N,\partial N;\Q)$ with
$H_2(A,P;\Q)$. Since the divisor classes span $H_2(A;\Q)$,
the maps from $H_2(N;\Q)$ and $H_2(A;\Q)$ to $H_2(A,P;\Q)$ have the
same image. The pair sequences for $(N,L_P)$ and $(A,P)$ thus identify
the meridian subspace of $H_1(L_P;\Q)$ with $H_1(P;\Q)$. The quotient
is the first homology of the divisor graph, of rank $12-9+1=4$. In a
double with $b_1=0$, the Mayer-Vietoris map on first homology is
therefore a surjection from a space of dimension seven to one of
dimension six. Its one-dimensional kernel meets the meridian subspace
trivially and hence projects nontrivially to the graph. A closed
two-cycle mapping to a generator of this kernel meets some corner torus
nontrivially, since the intersection number records the signed
crossings of the corresponding edge. The same adjunction argument gives
small-chamber vanishing.

The smooth type of the spin double in
Theorem~\ref{thm:double-candidate} remains open.

\subsection{Doubles of the \texorpdfstring{$3+1$}{3+1} block}
\label{sec:31-pants}

In $\CP^1_t\times\CP^1_x$ consider the curves
\[
 B=\{t=x^3\},\qquad Y=\{x=1\},\qquad
 V_i=\{t=i\}\quad(i=0,1,\infty).
\]
Remove small disks about $0,1,\infty$ in the base, then remove
disk neighborhoods of the four points of $B\cup Y$ in each
remaining fiber.
Denote the resulting four-holed-sphere bundle over the pair of pants by
$\mathcal F$. A loop about $0$ cycles the three roots. A
loop about $1$ gives a positive full twist of the root meeting
$Y$ with the singleton.

\begin{theorem}\label{thm:31-pants}
There are contactomorphisms of the full boundary of a Stein
representative of $\mathcal F$ giving simply connected doubles
homeomorphic to $S^2\times S^2$ and to $\CP^2\#\CPb{}^2$,
respectively. For every full-boundary double of $\mathcal F$
with first Betti number zero, the small-chamber Seiberg-Witten
invariants vanish.
\end{theorem}

\begin{proof}
At $0$ and $\infty$ resolve the tangency of $B$ and $V_i$
by three blowups. At each end the exceptional chain is
$R_{i,1}$, $R_{i,2}$, $T_i$, with $T_i$ meeting $B$ and
$V_i$. The section $Y$ meets $V_i$ separately. At $1$,
blow up the triple point of $B,Y,V_1$, creating $U$.
There are two other intersections of $B$ with $V_1$.
Rounding the fiber tubes and the inverse images of the three small
base circles identifies the boundary of the complement with the
plumbing boundary of the resolved divisor, oriented from the
complement as in Subsection~\ref{sec:full-double}. The original
divisor has bidegree $(4,4)$. Lemma~\ref{lem:toric-stein-twists}
therefore gives a Stein structure on $\mathcal F$ and contact
representatives of the torus twists below.

Choose a spanning tree containing the four edges
$B T_i,V_i T_i,T_iR_{i,2},R_{i,2}R_{i,1}$ at each of
$i=0,\infty$, and the three edges $BU,YU$ and one of
the two $BV_1$ edges. Base the vertex groups at $Y$ along the spanning
tree. The images of the vertex groups generate $\pi_1(\mathcal F)$.
Indeed, the normal circle bundle of $Y$ contains the
singleton meridian and lifts of the base generators
$a_0,a_\infty$. The chart near $U$ with
$t-1=h(x-1)$ connects a normal neighborhood of $Y$
to a meridian of the root near $x=1$. Transport the root and the
basing path toward $t=0$ along the real base arc. The first two powers
of a cutoff rotation through $2\pi/3$ carry the initial path to radial
paths to the other two vertices of the equilateral triangle.
Separating the common initial segments gives three Artin basing paths.
Hence the meridian $p$ based along the tree and the lifted loop about
$0$ generate the remaining moving meridians.

On the three edges $YV_0,YV_\infty$ and the second $BV_1$ outside the
tree, twist along the normal circles to $V_0,V_\infty$ and $B$,
respectively. As in the proof of Theorem~\ref{thm:double-candidate},
the twists fix the based vertex groups, and the stable-letter relations
kill the three twisting slopes. The three moving meridians are
conjugate, so all become trivial. The fiber relation then kills the
section meridian. The two vertical meridians project to free generators
of the base group, proving simple connectivity.

For the spin calculation, take the reference structure
$s_0$ pulled back from $\CP^1\times\CP^1$. The restriction of $s_0$ to
each of the three slopes is bounding in the constant torus framing.
Indeed, each slope is a normal circle to a proper transform and admits
a push-off into an ordinary product chart of the corresponding
component. The three slope classes form a basis of
$H_1(\mathcal F;\F_2)$. Indeed, the three meridians of
the moving points become equal, the section meridian
is $-3p$, and the two vertical meridians at $0,\infty$
project to a basis of the first homology of the base. Since the based
vertex groups generate $\pi_1(\mathcal F)$ and the twists fix these
groups, the restrictions of a spin structure on the double must
coincide on both copies. A loop crossing one of the three indicated
edges and returning along the tree detects the spin holonomy of that
slope alone. Compatibility therefore requires periodicity along all
three slopes. The unique solution is $s_0+\eta$, where
$\eta(p)=\eta(a_0)=\eta(a_\infty)=1$ and $a_i$ denotes the proper
vertical meridian in homology.

For the odd double, also twist at $UV_1$ along the normal
meridian $m_U$ of $U$. In the first blowup chart
$x-1=a$, $t-1=ah$ at $U\cap V_1$, the Jacobian matrix and determinant are
given by
\[
 \frac{\partial(x,t)}{\partial(a,h)}
   =\begin{pmatrix}1&0\\h&a\end{pmatrix},
 \qquad
 \det\frac{\partial(x,t)}{\partial(a,h)}=a .
\]
As $a$ traverses the normal circle to $U$, the determinant
winds once. The polar normal frame contributes one more
turn. The total winding is therefore even, so $s_0$ has
trivial spin holonomy on $m_U$. In homology,
\[
 [m_U]=p+[Y]+a_1,\qquad [Y]=-3p,\qquad
 a_1=-p-a_0-a_\infty ,
\]
where $[Y]$ denotes the meridian class of $Y$. Indeed, the exceptional
meridian is the sum of the three local meridians at the blown-up point.
A generic fiber of the $t$-projection gives $3p+[Y]=0$, and a generic
fiber of the $x$-projection gives $p+a_0+a_1+a_\infty=0$. Thus
$[m_U]=-3p-a_0-a_\infty$ and $\eta(m_U)=-3-1-1=1$ in $\F_2$. The unique
matching structure for the first three twists is therefore bounding on
$m_U$. The fourth twist precludes a compatible spin structure and adds
only a relation to the already trivial fundamental group.

The Euler characteristic is two for $\mathcal F$.
The absolute form is zero. The proper transforms of the
exceptional components span the exceptional subspace of
the ambient second homology by the triangular change of
basis. The singleton and one proper vertical fiber span
the two ruling classes modulo the exceptional subspace. The image of
the second homology of the complement is orthogonal to all divisor
classes and therefore vanishes.

Use loops about $0$ and $1$ as free generators of the base group.
Homology with coefficients in $H_1(\Sigma_{0,4};\Z)$ gives
\[
 H_2(\mathcal F;\Z)\cong
 \ker(\beta_*-1)\oplus H_1(\Sigma_{0,4};\Z)
 \cong\Z\oplus\Z^3 ,
\]
with $\beta$ the three-cycle and the second monodromy
pure. The first summand is generated by the singleton
meridian carried along the three-cycle loop. The second
is generated by the three moving meridians carried along
the pure loop. All four generators are represented by
peripheral tori. Therefore both doubles have Euler
characteristic four and signature zero, and Freedman's
theorem applies with the computed parity.

Write $L_{\mathcal F}=\partial\mathcal F$. By duality and
the zero absolute form, $b_1(L_{\mathcal F})=3+4=7$.
In any double with $b_1=0$, the Mayer-Vietoris map from
$H_1(L_{\mathcal F};\Q)$ onto
$H_1(\mathcal F;\Q)^{\oplus2}$ has one-dimensional kernel.
Since the double has second Betti number two, the image
of the two copies of $H_2(\mathcal F;\Q)$ has dimension one.
Hence at least one peripheral square-zero torus is essential. The
small-chamber adjunction argument of
Theorem~\ref{thm:sw-intro} gives the vanishing.
\end{proof}

\subsection{Contact gluings and Weinstein cobordisms}
\label{sec:stein}

\begin{lemma}\label{lem:toric-stein-twists}
For the resolved divisors of Subsections~\ref{sec:full-double}
and~\ref{sec:31-pants}, the rounded complement admits a Stein
structure such that every prescribed twist along a corner torus is
isotopic relative to the ends of the collar to a contactomorphism.
\end{lemma}

\begin{proof}
The initial divisors have bidegree $(4,4)$ for $\mathcal E,\mathcal F$
and $(3,4)$ for $P$, so all are ample. At each blowup $\pi$,
replace $D$ by $\pi^*(ND)-E_{\rm exc}$ for
sufficiently large $N$. This divisor is ample and has positive
coefficients on the full transformed support. On the final surface
choose a Hermitian metric of positive curvature on the divisor line
bundle. For the divisor section $s_D$, the function
$\rho=-\log\|s_D\|^2$ is a strictly plurisubharmonic exhaustion of the
open complement. At a crossing of components of multiplicities
$b_1,b_2$, use coordinates $z_i=r_i e^{2\pi\sqrt{-1}\theta_i}$ with
$\theta_i\in\R/\Z$. Then
\[
 \rho=-2b_1\log r_1-2b_2\log r_2+\psi,\qquad
 (r_1\partial_{r_1}+r_2\partial_{r_2})\rho
      =-2(b_1+b_2)+O(r_1+r_2),
\]
where $\psi$ is smooth. Along a smooth branch the analogous
radial derivative is $-2b_1+O(r_1)$. The radial fields point out of
the small divisor tubes and decrease $\rho$. Choose product tubes in
the crossing charts and round the corners transversely to the radial
fields. A partition of
unity on the intervening collars gives a field transverse
to both the rounded tubes and the large levels of $\rho$.
The flow of the resulting field identifies the boundaries and
preserves the two
normal-circle slopes at each crossing.

At an ordinary crossing choose holomorphic coordinates and a local
frame with $s_D$ monomial. A change of frame eliminates the linear and
pure quadratic terms of the smooth metric weight at the crossing.
Absorb the resulting holomorphic unit into one coordinate. The
remaining quadratic part of the weight is positive definite. Taking a
regularized maximum of the weight and a small positive multiple of
$|z_1|^2+|z_2|^2$ plus a suitable constant gives a radial weight on a
smaller ball and preserves the original weight near the boundary of
the larger ball. The modification preserves positive curvature and can
be performed in disjoint neighborhoods of the crossings. The
logarithmic terms of the exhaustion determine the rounded product
collar. In angular coordinates $(\theta_1,\theta_2)$ the contact form
on the collar is
\[
                 f(r)\,d\theta_1+g(r)\,d\theta_2
\]
with $fg'-gf'\ne0$, where $r$ parametrizes the rounded radial level in
the coordinate quadrant.

To realize a twist by $w\in\Z^2$, seek a translation
$(\theta,r)\mapsto(\theta+a(r),r)$ with $a=0$ near one end and $a=w$
near the other. Pullback adds $(fa'_1+ga'_2)\,dr$ to the contact form,
so it suffices to take $a'=h(-g,f)$ and arrange
\[
  \int h(r)\bigl(-g(r),f(r)\bigr)\,dr=w.
\]
Since $fg'-gf'\ne0$, the vectors $(-g,f)$ at two suitably chosen
interior points are linearly independent. Choose smooth nonnegative
functions $h_1,h_2$ of integral one supported near those points.
For sufficiently small supports, the two integrals with $h=h_1,h_2$
are still linearly independent. A linear combination of $h_1,h_2$
therefore gives the required $h$. Integrating from the first end
gives the path $a$. Linear interpolation between $a(r)$ and
$\rho_0(r)w$, where $\rho_0$ is a cutoff from zero to one, gives
an isotopy relative to the ends. The prescribed twists have disjoint
collars, so their contact representatives can be composed.
\end{proof}

The block $\mathcal E$ is an aspherical Stein domain and embeds
smoothly in $B^4$~\cite{AAPY}. The four-piece
decomposition~\eqref{eq:closed-construction-intro}, however, cannot be
realized as a gluing of Stein domains.

Eliashberg~\cite{EliashbergT3} showed that, up to contactomorphism,
the only strongly fillable contact structure on the three-torus
is the standard tight structure
\[
 \xi_0=\ker\bigl(\cos(2\pi\theta)\,dq_1+
                  \sin(2\pi\theta)\,dq_2\bigr).
\]
Every minimal strong filling of $(T^3,\xi_0)$
is diffeomorphic to $T^2\times D^2$~\cite[Corollary~4]{Wendl}.
In particular, every exact filling is diffeomorphic to $T^2\times D^2$.
See also~\cite{StipsiczT3} for Stein fillings.
Since $H_2(E_i;\Z)\cong\Z^2$,
a $\Z$-torus exterior $E_i$ admits no Stein structure with the
prescribed torus boundary.

Suppose $E_i$ is embedded in a Stein domain and $\partial E_i$
is of contact type. Write $\omega=d\lambda$ for the restriction
of the ambient symplectic form and let $\alpha$ be the local
Liouville form on the boundary, so $d\alpha=\omega|_{\partial E_i}$.
Since $\alpha-\lambda|_{\partial E_i}$ is closed, Stokes gives
\[
 \int_{\partial E_i}\alpha\wedge d\alpha
 =\int_{\partial E_i}\lambda\wedge d\lambda
 =\int_{E_i}\omega\wedge\omega>0.
\]
The connected contact-type boundary must therefore be convex. The
domain $E_i$ would be a strong filling, minimal because exactness
excludes symplectic exceptional spheres. This contradicts Wendl's
theorem. The braided exteriors with disconnected boundary also admit no
Stein structure. Indeed, a connected compact Stein surface has a handle
decomposition of index at most two. Turning it upside down gives only
handles of index at least two, which cannot join distinct components of
the boundary collar.

For $h>1$, let $C_h$ be the compression body from $\Sigma_h$ to
$T^2$ in Subsection~\ref{sec:higher-genus}. The
relative K\"unneth formula gives
\[
 H_3(C_h\times S^1,\Sigma_h\times S^1;\Z)
 \cong H_2(C_h,\Sigma_h;\Z)\otimes H_1(S^1;\Z)
 \cong \Z^{h-1}.
\]
Since four-dimensional Weinstein handles have index at most
two, the nonvanishing relative homology group obstructs a Weinstein
structure with
negative boundary $\Sigma_h\times S^1$. For the opposite
direction, start with $h-1$ disjoint pairs of parallel
Legendrian circles in the $q_2$ direction at $\theta=0$ on
$(T^3,\xi_0)$, with disjoint
annular Liouville neighborhoods in the local form
$dq_1+\tan(2\pi\theta)\,dq_2$. The annuli $q_1=\mathrm{const}$
have Liouville form $\tan(2\pi\theta)\,dq_2$ near $\theta=0$.
Avdek's attachment for
each pair is the product of a Weinstein annulus with
a two-dimensional one-handle~\cite[Theorem~1.8]{Avdek}.
The underlying smooth attachment is the product of the corresponding
three-dimensional one-handle with $S^1$. The construction preserves
the prescribed markings outside the attaching neighborhoods. The
smooth embedding $\mathcal E\hookrightarrow B^4$ does not specify a
Weinstein embedding.

By Akbulut and Matveyev~\cite[Theorem~3]{AM}, every closed oriented
smooth four-manifold admits a convex decomposition into a Stein domain
and a Stein domain with reversed orientation.

The contact representatives in Lemma~\ref{lem:toric-stein-twists}
realize the spin gluing of
Theorem~\ref{thm:double-candidate} and both gluings of
Theorem~\ref{thm:31-pants}.
Each double identifies the two convex boundaries before
reversing orientation on one piece. For the two-exterior
closures, the remaining problem is to construct explicit Weinstein
cobordisms changing the gluing boundaries, determine the images of the
peripheral bases in~\eqref{eq:peripheral-bases-clean} and realize the
matrices in~\eqref{eq:two-parameter-matrices} in the induced bases.

\section{Comparison with the homotopy-sphere construction}
\label{sec:open}

If the homotopy four-sphere of Alp\"oge and Claude is exotic,
its marked torus exterior distinguishes the resulting splittings
of the braided closures from those obtained with unknotted tori.
Gluing two copies of the exterior by a suitable interchange of
meridian and longitude gives a spin closure. The quotient by the
involution exchanging the two copies is the Alp\"oge-Claude sphere.

\subsection{Fillings of the marked exterior}

Let $W$ be the marked exterior of the Alp\"oge-Claude construction,
with meridian $m$ and product longitude $\delta$. The pair $(m,\delta)$
extends to a peripheral basis, and $\delta$ represents $4m$ in the
infinite cyclic group generated by $m$~\cite[Proposition~3.8 and
Remark~3.13]{AlpogeClaude}. Thus $\lambda=\delta-4m$ is a primitive
zero-linking longitude. The two filling slopes are $m$ and
$3m-\delta=-(m+\lambda)$~\cite[Theorem~G.1 and
Corollary~G.2]{AlpogeClaude}. Writing $\Sigma_A$ for the homotopy
four-sphere of Alp\"oge and Claude, the filling identifications are
\begin{equation}\label{eq:alpoge-fillings}
 W(m)\cong S^4,\qquad W(m+\lambda)\cong\Sigma_A .
\end{equation}

The following argument strengthens the unknotting obstruction
in~\cite[Corollary~G.2 and Lemma~G.7]{AlpogeClaude}
by allowing an arbitrary diffeomorphism of exteriors.

\begin{proposition}\label{prop:alpoge-marked}
Assume~\eqref{eq:alpoge-fillings} and $\Sigma_A\not\cong S^4$.
The exterior $W$ is not diffeomorphic to the exterior of the
unknotted torus in $S^4$, even as an unparametrized manifold.
In particular, with parity-adapted markings, two copies of
$W$ give a splitting distinct from the unknotted-exterior
splitting in each parity of $Z_{k,\ell}$ and of
$X_{\beta,j}$.
\end{proposition}

\begin{proof}
A diffeomorphism from $W$ to the unknotted exterior would send
$m+\lambda$ to a primitive slope generating the first homology of the
unknotted exterior. The image slope has absolute multiplicity one. By
the multiplicity-one theorem of Montesinos~\cite{Montesinos}, in the
form stated in~\cite[Theorem~5.1]{Larson}, the corresponding filling
is $S^4$. Hence $W(m+\lambda)\cong S^4$, contrary to
$W(m+\lambda)\cong\Sigma_A\not\cong S^4$.

Since $W(m)\cong S^4$, the induced spin structure on the torus has Arf
invariant zero~\cite[Section~2.4]{Larson}. Choose an oriented
zero-linking longitude basis with product-framed spin values $(0,1)$ as
in Definition~\ref{def:parity-adapted}.
Proposition~\ref{prop:parameter-parity} gives the two parities of
$Z_{k,\ell}$ at $(k,\ell)=(0,0)$ and $(0,1)$.
Theorem~\ref{thm:31-intro} gives the two parities of $X_{\beta,j}$ at
$j=0$ and $j=1$. In either family a diffeomorphism preserving the
splitting would identify an outer copy of $W$ with an unknotted
exterior, which is impossible. Proposition~\ref{prop:31-stable} also
gives the one-stabilization conclusion for $X_{\beta,j}$.
\end{proof}

\subsection{The copy-exchanging involution}

\begin{proposition}\label{prop:alpoge-swap}
In the meridionally capped construction, two copies of $W$
joined by interchanging $m$ and $-\lambda$ give a spin closure
homeomorphic to $S^2\times S^2$. The quotient by the involution
interchanging the two copies is $W(m+\lambda)$.
Under~\eqref{eq:alpoge-fillings} the quotient is diffeomorphic to
$\Sigma_A$.
\end{proposition}

\begin{proof}
Use the basis $(m,a,b)$ on each copy of the exterior, where
$b=-\lambda$ and $a$ is a complementary zero-linking
longitude. The basis need not be parity-adapted. The collar
transition $A_z(0)\operatorname{diag}(-1,1,1)A_y(0)^{-1}$
interchanges $m,b$ and fixes $a$. The extending spin vectors are
$(\epsilon,\alpha,\eta)$ with $\epsilon$ arbitrary. Setting
$\epsilon=\eta$ gives equal restrictions. The
lattice criterion gives simple connectivity, and the
Euler characteristic and signature are four and zero.
Hence the spin closure is homeomorphic to $S^2\times S^2$.

Exchange the two outer copies and act on the collar by
\[
 (\theta_a,\theta_m,\theta_b,r)
 \longmapsto
 (\theta_a,\theta_b,\theta_m,-r).
\]
The $a$-circle is fixed. On the remaining three-dimensional factor the
map $(\theta_m,\theta_b,r)\mapsto\theta_m+\theta_b$ descends to a
projection onto a circle. Before passage to the quotient each fiber is
an annulus. The involution reverses the angular and interval
coordinates and has two fixed points. The quotient is an orientable
surface with one boundary component and Euler characteristic
$(0+2)/2=1$, hence a disk. The disk monodromy preserves orientation, so
the quotient of the three-dimensional factor is a solid torus.

On its boundary both $m$ and $b$ map to the same generator of the solid
torus group. The kernel is generated by $m-b=m+\lambda$. Thus the
quotient collar supplies a torus cap with meridian $m+\lambda$. With
the smooth structure induced by the codimension-two fixed set, the
quotient is $W(m+\lambda)$, as claimed.
\end{proof}

Assume~\eqref{eq:alpoge-fillings}. If $\Sigma_A$ is exotic,
the involution of Proposition~\ref{prop:alpoge-swap} is not smoothly
conjugate to the corresponding involution on the two unknotted
exteriors. Indeed, the quotient for the unknotted exteriors is $S^4$, and the smooth
quotient of either action is well defined up to
diffeomorphism~\cite[Lemmas~7.5 and~7.13]{HambletonHausmann}.
On a fiber of the addition map, use the difference coordinate
$d=(\theta_m-\theta_b)/2$. Increasing a lift of
the addition coordinate by one shifts $d$ by one half.
Relative to the boundary longitude $b$, the two branch points
therefore undergo a half-twist. The branch torus in the cap is the
product of the $a$-circle and the closed $(2,\pm1)$ braid in the solid
torus. The exterior of the branch torus in $\Sigma_A$ has fundamental
group $\Z$. Indeed, the gluing to $W$ gives $a=b=1$. The relation
$b=1$ identifies the two puncture meridians in the mapping torus of
the half-twist. The outer meridian maps to the product of the puncture
meridians and is identified with the generator of $\pi_1(W)$.
Eliminating the exterior generator gives an infinite cyclic group. The
calculation for the branch torus associated to the two unknotted
exteriors is identical. By
Conway's topological unknotting theorem~\cite[Theorem~1.1]{ConwayUnknotting},
both branch pairs are topologically equivalent to the
standard torus pair. The unique connected double cover of the branch
exterior extends across the branch torus, giving topological
conjugacy of the two actions.

The original branched double cover in the Alp\"oge-Claude construction
is connected over $W$. The cover in Proposition~\ref{prop:alpoge-swap}
is split over $W$ and branches in the cap. The monopole
comparison in~\cite[Remark~6.6]{AlpogeOutline}
concerns the closed sphere. The diffeomorphism type of the closure in
Proposition~\ref{prop:alpoge-swap} remains open.

\section{The projective-plane construction}
\label{sec:cp2-braided}

The projective-plane construction uses the same capped braid in two
different gluings. In each knot bar of~\cite{APCircle}, the preferred
knot longitude is identified with the longitude of an unknot. In
Theorem~\ref{thm:twist-rank-two}, it is identified with the slope
$m+r\lambda_1$ representing a generator of the exterior group. The
first gluing describes the homotopy-sphere summand. The second relates
the Seiberg-Witten count to a direct torus filling.

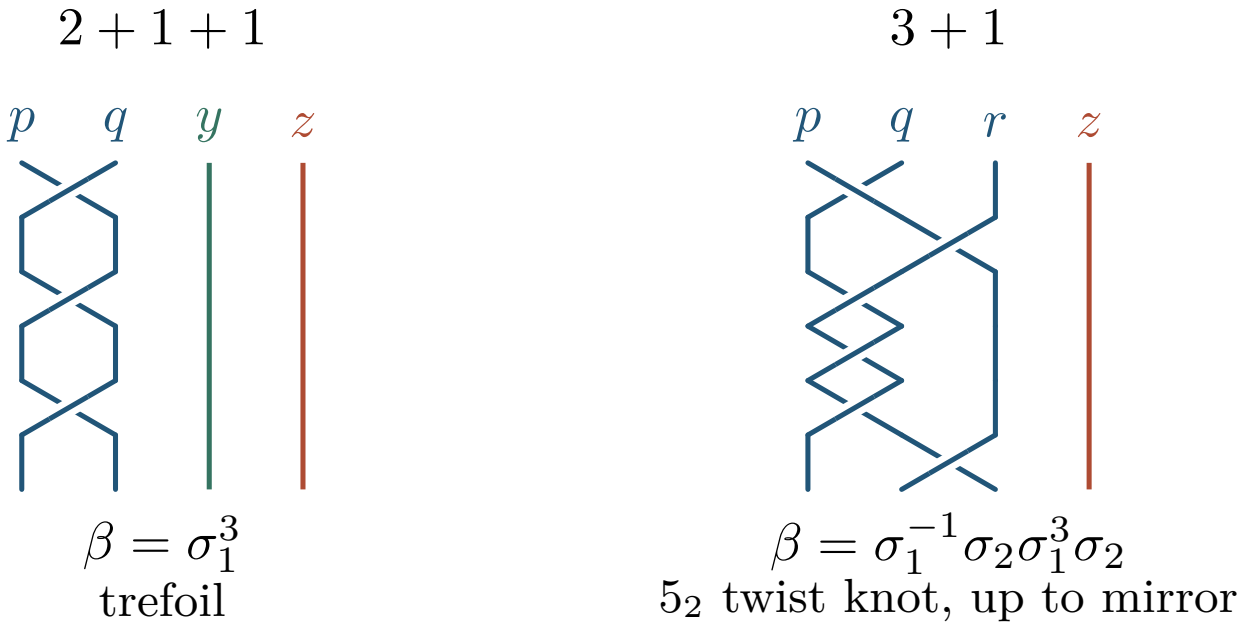
\begin{figure}[htbp]
\centering
\begin{tikzpicture}[font=\small]
  \begin{scope}[shift={(0,0)}]
    \node at (0.93,0.88) {$2+1+1$};
    \node[braidblue] at (0,0.25) {$p$};
    \node[braidblue] at (0.62,0.25) {$q$};
    \node[braidgreen] at (1.24,0.25) {$y$};
    \node[braidred] at (1.86,0.25) {$z$};
    \foreach \y in {0,-0.72,-1.44} {
      \CPcross{0}{\y}{1}
      \draw[cpstrand] (0,\y-0.36)--(0,\y-0.72)
          (0.62,\y-0.36)--(0.62,\y-0.72);
    }
    \draw[braidgreen,line width=0.95pt] (1.24,0)--(1.24,-2.16);
    \draw[braidred,line width=0.95pt] (1.86,0)--(1.86,-2.16);
    \node at (0.93,-2.52) {$\beta=\sigma_1^3$};
    \node[font=\footnotesize] at (0.93,-2.89) {trefoil};
  \end{scope}
  \begin{scope}[shift={(5.2,0)}]
    \node at (0.93,0.88) {$3+1$};
    \node[braidblue] at (0,0.25) {$p$};
    \node[braidblue] at (0.62,0.25) {$q$};
    \node[braidblue] at (1.24,0.25) {$r$};
    \node[braidred] at (1.86,0.25) {$z$};
    \foreach \y/\x/\op/\other in {0/0/-1/1.24,-0.36/0.62/1/0,
        -0.72/0/1/1.24,-1.08/0/1/1.24,-1.44/0/1/1.24,-1.80/0.62/1/0} {
      \CPcross{\x}{\y}{\op}
      \draw[cpstrand] (\other,\y)--(\other,\y-0.36);
    }
    \draw[braidred,line width=0.95pt] (1.86,0)--(1.86,-2.16);
    \node at (0.93,-2.52) {$\beta=\sigma_1^{-1}\sigma_2\sigma_1^3\sigma_2$};
    \node[font=\footnotesize] at (0.93,-2.89) {$5_2$ twist knot, up to mirror};
  \end{scope}
\end{tikzpicture}
\caption{Braid representatives with two and three moving strands. Read the words
from top to bottom, numbering the moving strands from left to right.
As in Figure~\ref{fig:knot-gallery}, strand $i+1$ passes over
strand $i$ in a positive crossing $\sigma_i$. The letters label
punctures. The strand $z$ gives the axis section. In the $2+1+1$
pattern the $y$-section is capped meridionally first.}
\label{fig:cp2-words}
\end{figure}

Let $K=\widehat\beta$ be the knot closure of a $d$-strand disk braid
and write $C(K)=S^3\setminus\Int\nuu K$. Denote the meridian and
preferred longitude of $K$ by $p$ and $L$, respectively. As in
Proposition~\ref{prop:twist-braid-closures}, the trace of $\beta$
along $u$ and the identity along $v$ give a connected degree-$d$
multisection of $T^2\times S^2\to T^2$. A fixed point outside the
braid disk gives the axis section. In the $2+1+1$ pattern, restore
the neighborhood of $S_y$ by filling along the normal meridian $y$,
leaving $S_z$ as the axis section. The resulting exterior is the
block $M_\beta$ with a single fixed section.
Figure~\ref{fig:cp2-words} illustrates both patterns.

On the axis boundary use $(z,u,v)$ as in Section~\ref{sec:31-torus}.
The section meridian is $z=-\lambda_A$, whereas $u=\mu_A$ is the
meridian of the braid axis. Filling along $u$ restores the axis
neighborhood in the link exterior and leaves the marked piece
\begin{equation}
  P_\beta=S^1_v\times C(K),\qquad
  \partial P_\beta\ \text{marked by }(L,p,v).
  \label{eq:cp2-braidpiece}
\end{equation}

\subsection{The two knot bars and the blowdown}
\label{subsec:cp2-bars}

Let $U$ be the unknot. From the straight-strand manifold $X(U,U)$
of~\cite[Section~2]{APCircle}, remove the interiors of the two copies
of $S^1\times C(U)$ at the knot bars labeled $03$ and $12$. In this
section $W$ denotes the remaining manifold with two boundary
components. For each homotopy four-sphere $X_i$ in~\cite{APCircle}, let
$K_0,K_1$ denote the two companion knots, indexed here by the two bars.
Choose braid representatives $\beta_0,\beta_1$ of these knots. The
product markings give
\begin{equation}
  X_i\cong W\cup_{03} P_{\beta_0}\cup_{12} P_{\beta_1},
  \qquad (L_j,p_j,v_j)\longmapsto
     (\lambda_{U,j},\mu_{U,j},v_j).
  \label{eq:cp2-bar-marks}
\end{equation}
This follows from~\eqref{eq:cp2-braidpiece} and the peripheral
identification in~\cite[Section~2]{APCircle}. The replacement can be
made for any braid representative of each companion knot.

\begin{figure}[htbp]
\centering
\begin{tikzpicture}[font=\small]
  \node[cpbox,minimum width=22mm,fill=white] (lup) at (-4.20,0)
     {$-P_{\beta_0}$};
  \node[cpbox,minimum width=46mm] (mup) at (0,0)
     {$(-W)\#(\CP^2\#\CPb{}^2)$};
  \node[cpbox,minimum width=22mm,fill=white] (rup) at (4.20,0)
     {$-P_{\beta_1}$};
  \draw[braidblue,thick] (lup.east)--node[above] {$03$} (mup.west);
  \draw[braidblue,thick] (mup.east)--node[above] {$12$} (rup.west);
  \node[cpbox,minimum width=22mm,fill=white] (ldown) at (-4.20,-2.18)
     {$-P_{\beta_0}$};
  \node[cpbox,minimum width=46mm] (mdown) at (0,-2.18)
     {$(-W)\#\CP^2$};
  \node[cpbox,minimum width=22mm,fill=white] (rdown) at (4.20,-2.18)
     {$-P_{\beta_1}$};
  \draw[braidblue,thick] (ldown.east)--node[above] {$03$} (mdown.west);
  \draw[braidblue,thick] (mdown.east)--node[above] {$12$} (rdown.west);
  \draw[cparrow,braidred] (mup.south)--node[right=5pt,align=left]
     {blow down the exceptional\\[-2pt]sphere in the summand} (mdown.north);
  \node[braidblue] at (0,0.76) {$Q_i$};
  \node[braidblue] at (0,-2.91) {$P_i$};
\end{tikzpicture}
\caption{The projective summand before and after blowdown. The two
horizontal attachments use the markings in~\eqref{eq:cp2-bar-marks}
on the orientation-reversed pieces.}
\label{fig:cp2-blowdown}
\end{figure}
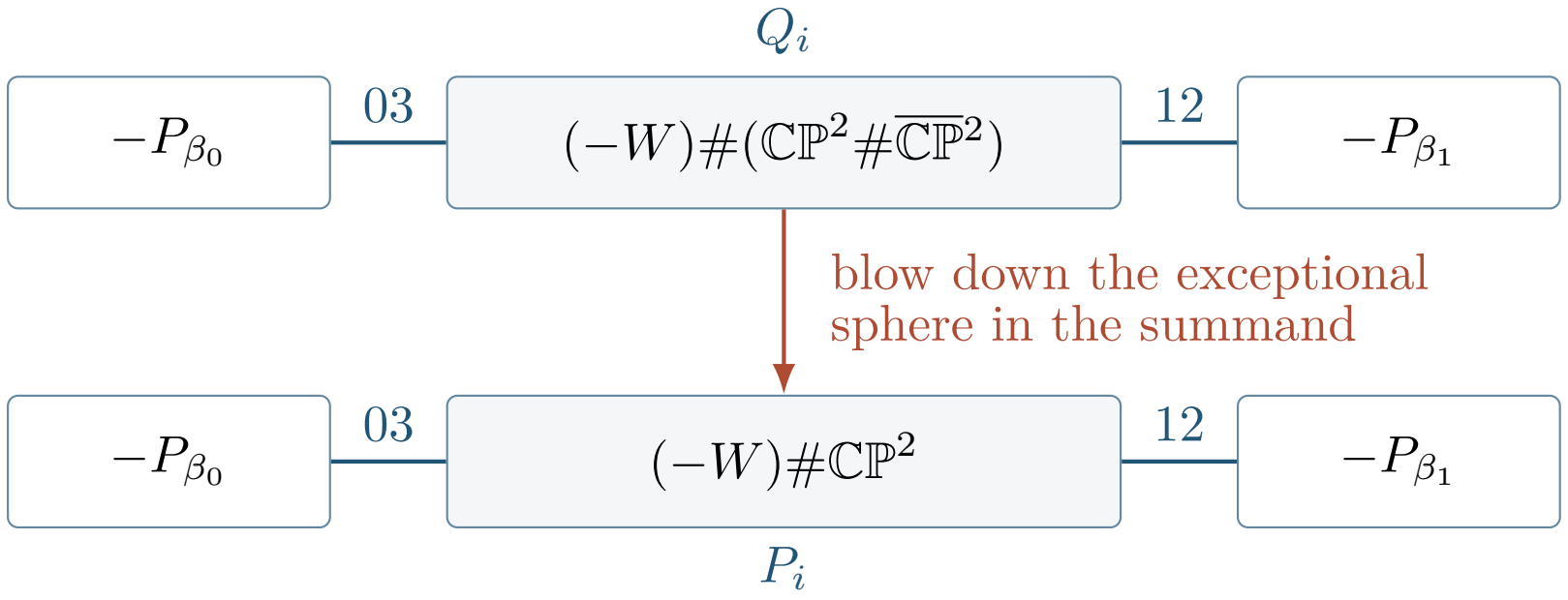

Take the connected sum of $-W$ with $\CP^2\#\CPb{}^2$ in the
interior, away from the exceptional sphere. Blowing down this sphere
commutes with the two bar attachments because its neighborhood misses
both gluing boundaries. The blowdown in Figure~\ref{fig:cp2-blowdown}
is therefore
\begin{equation}
  Q_i=(\CP^2\#\CPb{}^2)\#(-X_i)
  \quad\longrightarrow\quad
  P_i=\CP^2\#(-X_i).
  \label{eq:cp2-blowdown}
\end{equation}
The line in the $\CP^2$ summand can be chosen disjoint from the
exceptional sphere and the connected-sum ball. In particular, it
survives as a smooth sphere of square $+1$ in $P_i$.

\begin{proposition}\label{prop:cp2-bar}
The manifold $P_i$ is simply connected and is orientation-preservingly homeomorphic
to $\CP^2$. It has $\chi=3$, $\sigma=1$, $b^+=1$ and
$b^-=0$. Its cup product ring is $\Z[h]/(h^3)$, with
$\langle h\smile h,[P_i]\rangle=1$, and $w_2(P_i)$ is the mod~$2$ reduction of $h$.
For every odd $n$ with $|n|\geq 3$, the Seiberg-Witten invariants
for the class $nh$, evaluated with the requisite power of the
point class, satisfy
\begin{equation}
  \SW_{P_i}^{\mathrm{small}}(nh)=0,\qquad
  |\SW_{P_i}^{\mathrm{opp}}(nh)|=1.
  \label{eq:cp2-sw}
\end{equation}
The zero-dimensional classes are $3h$ and $-3h$.
\end{proposition}

\begin{proof}
Since $X_i$ is a homotopy four-sphere, the connected sum is simply
connected and the surviving projective line generates second homology.
Let $h$ be its Poincar\'e dual. The line has square one, so the
intersection form is $\langle1\rangle$ and the cup product is
determined by $\langle h^2,[P_i]\rangle=1$. The characteristic classes
are exactly the odd multiples of $h$, and the reduction of $h$ modulo
two is $w_2(P_i)$. Freedman's classification~\cite{Freedman} gives the
oriented homeomorphism. The expected dimension for $nh$ is
\[
  \delta(nh)=\frac{n^2-2\chi(P_i)-3\sigma(P_i)}4
            =\frac{n^2-9}{4}.
\]
The classes $\pm h$ have negative expected dimension. The dimension is
zero exactly for $\pm3h$. Fix an odd integer $n$ with $|n|\geq3$.

Blow up a point of the projective line. Regard $h$ as a pullback
class, and let $e$ be the Poincar\'e dual of the exceptional class.
The proper transform $F$ of the line has square zero and dual class
$h-e$. For $c=nh+e$,
\[
  c^2=n^2-1>0,\qquad c[F]=n+1\neq 0.
\]
Stretch a product neck with cross section $S^1\times S^2=\partial\nuu
F$ and choose a product metric of positive scalar curvature on the
cross section. The $L^2$ norm of the negative part of the scalar
curvature stays bounded as the neck length increases. For an
unperturbed solution the integrated Weitzenb\"ock identity therefore
gives a uniform $L^4$ bound on the spinor. The curvature equation
bounds the self-dual part of the curvature in $L^2$, and the fixed
Chern-Weil number then bounds the full curvature in $L^2$.

On every sphere slice of the neck the determinant connection has flux
of magnitude $2\pi|n+1|$. If the slice has area $A_F$, the
Cauchy-Schwarz inequality gives a lower bound $4\pi^2(n+1)^2/A_F$ for
the integral of the squared curvature over the slice. Integrating over
the circle and the neck interval gives a lower bound growing linearly
with the neck length. This contradicts the uniform bound for a
sufficiently long neck. Compactness then excludes solutions for all
sufficiently small generic perturbations of this fixed metric.

Since $c^2>0$, these perturbations lie in the small chamber. With the
forward cone chosen by $h$, the classes $nh$ and $c=nh+e$ determine
corresponding small chambers under blowup and have the same expected
dimension. The chamber-specific blowup
formula~\cite[Proposition~4.3]{cpLLblow} gives the first equality
in~\eqref{eq:cp2-sw}. Wall crossing for $b_1=0$ gives the
second~\cite[Proposition~1.1]{LiLiu}.
\end{proof}

The counts in~\eqref{eq:cp2-sw} agree in absolute value with those
of $\CP^2$. Assume the closed skein lasagna module calculation
for $X_i$ in~\cite[Theorems~1.1(1) and~1.2]{OpenAIKhovanov}.
The empty filling and the paired torus filling are then independent
over $\Q$ in homology class zero and bidegree $(0,0)$.
Thus $P_i=\CP^2\#(-X_i)$ is exotic by~\cite[Theorem~1]{APCircle}.

The only rational surface with $b_2=1$ is the standard $\CP^2$,
so $P_i$ is not rational. Suppose $P_i$ admits a symplectic form
inducing the given orientation. Since $b^+(P_i)=1$ and
$b_1(P_i)=b^-(P_i)=0$, Hamilton's Proposition~3.4~\cite{Hamilton}
implies that every smoothly embedded sphere representing a nonzero
rational homology class has negative square. This contradicts
$H\cdot H=+1$ for the projective line $H$.
In the reverse orientation, $b^+(-P_i)=0$ excludes a symplectic form.

\subsection{A standard projective-plane exterior}
\label{subsec:cp2-standard}

There is an explicit cyclic exterior in the standard projective
plane for which every capped braid gives the standard smooth
structure. Write
\[
  S^4=\partial(D^2_v\times B^3)
     =(S^1_v\times B^3)\cup(D^2_v\times S^2)
\]
and take $U$ to be an unknot in the interior of $B^3$. Let
$E_U=S^4\setminus\Int\nuu(S^1_v\times U)$ and use
$E=\CP^2\# E_U$, with the sum taken in the interior. The marking
$(m,\lambda_1,\lambda_2)=(\mu_U,\lambda_U,v)$ gives
$\pi_1(E)=\Z\langle m\rangle$, with $\lambda_1,\lambda_2$
trivial. Indeed, the unknot exterior in $B^3$ is a punctured solid
torus, and the $D^2_v\times S^2$ piece kills $v$.

Glue the capped braid to $E$ by the product map with peripheral
identification
\begin{equation}
 (L,p,v)\longmapsto(m+r\lambda_1,\lambda_1,\varepsilon\lambda_2),
 \qquad r\in\Z,
 \label{eq:cp2-cyclicglue}
\end{equation}
where $\varepsilon$ makes the gluing orientation reversing.
This is the marking of~\eqref{eq:twist-rank-two-pairing}. The
meridian disk of the punctured solid torus has boundary $\lambda_U=\lambda_1$. Thus gluing the
three-dimensional factors is meridional filling of $C(K)$ with one
ball removed. It gives $B^3$, independently of $r$ and $K$.
Restoring the $D^2_v\times S^2$ piece then gives $S^4$ before taking
the projective connected sum. Hence the smooth closure is $\CP^2$
for every braid and every $r$. The torus fillings $E(m+r\lambda_1)$
likewise give $\CP^2$, since the slope $\mu_U+r\lambda_U$ meets
$\lambda_U$ once.

\subsection{Full twists and the longitudinal Seiberg-Witten term}
\label{subsec:cp2-full-twists}

Let $E$ now be any compact oriented torus exterior with
$\pi_1(E)=\Z\langle m\rangle$, with both marked longitudes
trivial in $\pi_1(E)$, and with $E(m)$ an oriented homotopy
projective plane. As in Section~\ref{sec:exotic-transfer}, put
$\delta_r=m+r\lambda_1$ and denote the closure under
\eqref{eq:cp2-cyclicglue} by $Y_r(K)$. By
Lemma~\ref{lem:filling-lattice}, both $E(\delta_r)$ and $Y_r(K)$
are simply connected and orientation-preservingly homeomorphic to
$E(m)$. In particular, both have $\chi=3$, $\sigma=1$ and
intersection form $\langle1\rangle$.

For each $r$, the connecting map $H^1(E;\Z)\to
H^2(E(\delta_r),E;\Z)\cong\Z$ evaluates on the cap meridian $\delta_r$.
It is surjective because $\delta_r$ represents a generator of
$H_1(E;\Z)$. Thus the cap core is nullhomologous and restriction to $E$
is injective in degree two. By Mayer-Vietoris its image is the kernel
of $H^2(E;\Z)\to H^2(\partial E;\Z)$. Indeed, every class in this
kernel extends by zero over the cap, and every class on the filling
evaluates trivially on the core.

Choose a generator $h_E$ of this common kernel and let $h_r$ be its
unique lift to $E(\delta_r)$. Use $h_r$ to choose the forward cone. The
class $3h_r$ determines a $\Spin^c$ structure whose restriction
$\mathfrak s_E$ is independent of $r$, since $H^2(E;\Z)$ has no
two-torsion.

For a primitive filling slope $\gamma$, denote by $\mathcal S_E(\gamma)$
the signed sum over extensions of $\mathfrak s_E$ on $E(\gamma)$
with trivial determinant class on the cap, with compatible homology
orientations and the small chambers for the fillings along
$m+r\lambda_1$. The common positive class carried by $E$ fixes the
forward cones, as in~\cite[proof of Theorem~5.3]{cpFS}. Define
\[
   A=\mathcal S_E(m),\qquad D=\mathcal S_E(\lambda_1).
\]
The longitude filling has $b_1=1$, $\chi=3$ and $\sigma=1$, so $b^+=2$
and the sum $D$ is independent of the chamber. Each extension has
expected dimension zero. Indeed, choose a compactly supported closed
two-form $\eta$ representing $3h_E$ over $\R$. Extension by zero over
the cap of $E(m)$ gives $\int_E\eta\wedge\eta=9$. On any filling the
real first Chern class differs from the class of the extended form by a
multiple of the dual of the core torus. This torus has square zero and
$\eta$ vanishes on the cap. Thus the square remains $9=2\chi+3\sigma$.
The Morgan-Mrowka-Szab\'o formula~\cite[Theorem~1.1]{MMS} yields
\begin{equation}
   \mathcal S_E(m+r\lambda_1)=A+rD.
   \label{eq:cp2-mms}
\end{equation}
The left side consists of one term. By
Theorem~\ref{thm:twist-rank-two}, the corresponding small-chamber
invariant of $Y_r(K)$ has absolute value $|A+rD|$. Write $h$ for
the generator of $H^2(Y_r(K);\Z)$ corresponding to $h_r$ under
the lattice identification of Lemma~\ref{lem:filling-lattice}.

Keep the moving-boundary gluing fixed at $r=0$ and fill the axis
boundary along $u+kz$. Write $\Delta_d^2=(\sigma_1\cdots\sigma_{d-1})^d$
for the positive full twist. By Proposition~\ref{prop:full-twist-cap},
the new knot is $J_k=\widehat{\Delta_d^{2k}\beta}$ and the old
longitude maps to $L_k+d^2kp_k$ in the new knot marking. Thus
$L_k\mapsto m-d^2k\lambda_1$, and
\begin{equation}
 \bigl|\SW_{Y_{-d^2k}(J_k)}^{\mathrm{small}}(3h)\bigr|=|A-d^2kD|.
 \label{eq:cp2-fulltwist}
\end{equation}
The coefficient $d^2$ is $4$ for the $2+1+1$ pattern and $9$ for the
$3+1$ pattern. If $E$ contains a smooth sphere of square $+1$, as in
Subsection~\ref{subsec:cp2-standard}, the proof of
Proposition~\ref{prop:cp2-bar} gives $A=0$. The sphere retains
square $+1$ in $E(\lambda_1)$. Since $b^+(E(\lambda_1))=2$,
Hamilton's result~\cite[Proposition~3.3]{Hamilton} gives vanishing
of every Seiberg-Witten invariant of $E(\lambda_1)$, so $D=0$.

If $D\ne0$, the absolute counts in~\eqref{eq:cp2-fulltwist} grow
without bound. Conjugation interchanges the two dimension-zero
classes and preserves the small chamber, so the absolute count
is independent of the generator. Full twists would therefore give
infinitely many distinct smoothings of $\CP^2$.

For the two-strand example of Figure~\ref{fig:cp2-words}, the
full-twist closures are the torus knots $T(2,2k+3)$. For $k\geq0$
their Alexander polynomials are $(1+t^{2k+3})/(1+t)$ up to a unit,
and have breadth $2k+2$. For the three-strand example the closed
braid at $k=0$ is $5_2$ up to mirror~\cite[Example~2.19]{cpCollins}.
By Proposition~\ref{prop:higher-twist-alexander}, the Alexander
polynomial of the three-strand closure is, up to a unit in
$\Z[t,t^{-1}]$,
\begin{equation}
 \Delta_{J_k}(t)\doteq
 \frac{1+t^{3k}(t^4-t^3+t^2-t+1)+t^{6k+4}}{1+t+t^2}.
 \label{eq:cp2-alexander}
\end{equation}
At $k=0$ the symmetrized polynomial normalized to take value one at
$t=1$ is $2t-3+2t^{-1}$. For $k\geq0$ the breadth is $6k+2$.
Thus both breadths increase strictly for $k\geq0$.

For the explicit standard exterior, all ambient manifolds are
diffeomorphic to $\CP^2$. In each sequence the pairs $(\CP^2,E)$ are
pairwise nonhomeomorphic for $k\geq0$. A homeomorphism of pairs would
identify the fundamental groups of the complements of $E$. By
Subsection~\ref{subsec:higher-twist-rank-two}, the rational first
homology of the commutator subgroup of $\pi_1(S^1\times C(J_k))$ has
dimension equal to the Alexander breadth of $J_k$.

\Needspace{5\baselineskip}
\subsection{Non-twist knots and nonsymplectic projective planes}
\label{subsec:cp2-nontwist}

\subsubsection{The satellite knots in the two bars}

The two companions defining $X_i$ in~\cite[Section~2]{APCircle} are
satellites. To see why neither is a classical twist knot, let $D(n)$
denote the four-plat with top caps $12,34$, bottom caps $14,23$, two
full twists of strands $23$ and then $n$ full twists of strands $12$.
The knot $D(0)$ is an unknot. Let $J$ be the crossing circle for the
second set of twists. Its disk meets $D(0)$ in two points of opposite
sign. For each odd prime $p\geq5$, the satellite construction
of~\cite{OpenAIKhovanov}, also used in~\cite[proof of Corollary~3.2]{APCircle},
replaces the neighborhood of $J$ by $C(T(2,p))$ using
\[
  \mu_J=\lambda_{T(2,p)},\qquad \lambda_J=\mu_{T(2,p)}.
\]
The exterior of $J$ is a solid torus with meridian $\lambda_J$,
so the ambient filling is $S^3$. Write $K(p)$ for the image of
$D(0)$. Its winding number in the solid torus with companion
$T(2,p)$ is zero. In the symmetric normalization with value one at
$t=1$, the satellite formula~\cite[Corollary to Theorem~2]{cpLM}
gives $\Delta_{K(p)}(t)=1$.

The companion torus is essential. A compression on the pattern
side would be a meridian disk of the solid torus disjoint from
$D(0)$. Cutting on that disk would put the pattern in a ball.
Twisting along $J$ would then preserve the knot type of $D(0)$,
contrary to the nontrivial double-twist knots $D(n)$ obtained for
large positive $n$ in the same construction. On the companion
side the torus is incompressible because $T(2,p)$ is nontrivial.
Winding zero rules out parallelism to the boundary of the knot
exterior. Thus $K(p)$ is nontrivial. Every nontrivial classical
twist knot has Alexander breadth two~\cite[Figure~2]{cpCDM}.
Moreover, every nontrivial knot that is the closure of a
three-braid has nontrivial Alexander polynomial~\cite[Corollary~3.7]{cpSto}.
Hence each $K(p)$ has braid index at least four.

Take $K_0=K(p_{i1})$ and $K_1=K(p_{i2})$ for one of the prime pairs
defining $X_i$. Choose a braid for each satellite and attach the two
capped pieces by~\eqref{eq:cp2-bar-marks}. The connected sum and
blowdown in~\eqref{eq:cp2-blowdown} give $P_i$. For these selected
pairs the conclusion about exotic smoothings and nonsymplecticity is
conditional on the closed-module calculation stated after
Proposition~\ref{prop:cp2-bar}. The chamber counts in that proposition
are unconditional.

If the $X_i$ are pairwise nondiffeomorphic as oriented spheres, the
pairs $(P_i,H)$ marked by the projective line are pairwise
nondiffeomorphic. Indeed, blowing down the marked sphere $H$ of square
$+1$ recovers $-X_i$~\cite[Theorem~2]{APCircle}.

\subsubsection{Low-degree braids in a ball}

In the interior of the $-W$ piece of $P_i$, place a ball
containing the spun unknot torus of the standard exterior
construction. In detail, remove a coordinate ball from the
interior of $D^2_v\times S^2$ in the displayed decomposition of
$S^4$. The remaining ball contains $S^1_v\times U$. Let $F_i$
be the exterior of this torus in $P_i$, with the spun unknot
marking. Perform the capped-braid attachment
\eqref{eq:cp2-cyclicglue} in this ball, with $r=0$.

\Needspace{6\baselineskip}
\begin{proposition}\label{prop:cp2-nontwist-ball}
For every knot $K$, the resulting closed manifold is orientation-preservingly
diffeomorphic to $P_i$ by a diffeomorphism fixed outside the ball.
If $K$ and $K'$ have different Alexander breadths, the two
resulting pairs with marked submanifold $F_i$ are nonhomeomorphic.
\end{proposition}

\begin{proof}
Gluing the three-dimensional factors gives the meridional filling of
$C(K)$ with a ball removed, hence a copy of $B^3$. Since a
diffeomorphism of $S^2$ extends over $B^3$, choose the identification
to agree with the original one on a collar of the outer sphere. Its
product with the identity on $S^1_v$ then extends by the identity over
$D^2_v\times S^2$, including the removed coordinate ball. This gives
the relative diffeomorphism. The complementary piece to $F_i$ is
$S^1\times C(K)$. By Subsection~\ref{subsec:higher-twist-rank-two}, the
rational first homology of the commutator subgroup of its fundamental
group has dimension equal to the Alexander breadth of $K$. Different
breadths therefore distinguish the marked pairs.
\end{proof}

For explicit choices, take the following braid words. The last
three rows have one moving three-cycle and one fixed axis section.
The first row can also be used with the $2+1+1$ pattern.
\[
\begin{array}{@{}lll@{}}
\text{Knot} & \text{Moving braid} & \text{Alexander breadth}\strut\\
T(2,2a+1) & \sigma_1^{2a+1} & 2a,\quad a\geq2\\
T(3,q) & (\sigma_1\sigma_2)^q & 2q-2,\quad q\geq4,\ 3\nmid q\\
T(2,2a+1)\mathbin{\#}T(2,2b+1)
  & \sigma_1^{2a+1}\sigma_2^{2b+1} & 2(a+b),\quad a,b\geq1\\
W(3,q) & (\sigma_1\sigma_2^{-1})^q & 2q-2,\quad q\geq4,\ 3\nmid q .
\end{array}
\]
The composite braid is obtained by joining the two closed
two-braids along a common strand. The formula
\[
  \Delta_{T(a,b)}(t)\doteq
  \frac{(1-t^{ab})(1-t)}{(1-t^a)(1-t^b)}
\]
and multiplicativity under connected sum give the first three
breadths. For the weaving family~\cite{cpCKP}, put $s_0(x)=2$,
$s_1(x)=x$ and $s_{q+1}(x)=xs_q(x)-s_{q-1}(x)$. The reduced Burau
matrix of $\sigma_1\sigma_2^{-1}$ has determinant $1$ and trace
$1-t-t^{-1}$. By Cayley-Hamilton, the trace of its $q$th power is
$s_q(1-t-t^{-1})$. The braid-axis calculation of
Proposition~\ref{prop:higher-twist-alexander} gives
\begin{equation}
 \Delta_{W(3,q)}(t)\doteq
 \frac{2-s_q(1-t-t^{-1})}{1+t+t^2}.
 \label{eq:cp2-weaving-alexander}
\end{equation}
Since $s_q$ is monic of degree $q$ for $q\geq1$, the extreme exponents
of the numerator are $-q$ and $q$. The quotient has breadth $2q-2$. In
all four rows the breadth exceeds two, so none of the knots is a
classical twist knot. Within each row a strictly increasing sequence of
breadths distinguishes the marked pairs of
Proposition~\ref{prop:cp2-nontwist-ball}.

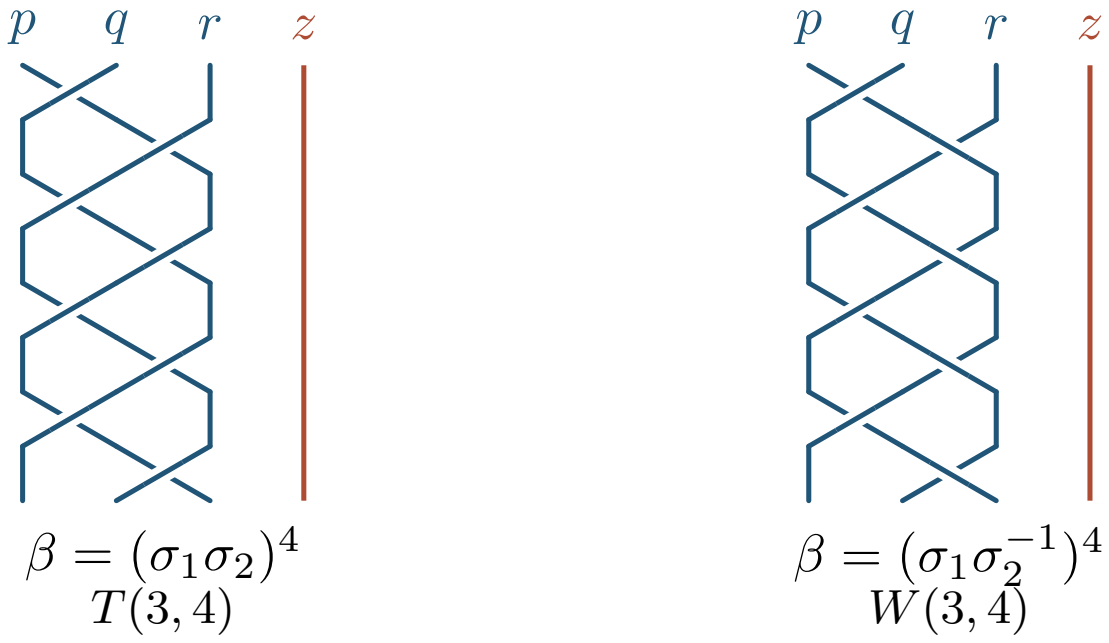
\begin{figure}[htbp]
\centering
\begin{tikzpicture}[font=\small]
  \foreach \xshift/\sgn in {0/1,5.2/-1} {
    \begin{scope}[shift={(\xshift,0)}]
      \node[braidblue] at (0,0.25) {$p$};
      \node[braidblue] at (0.62,0.25) {$q$};
      \node[braidblue] at (1.24,0.25) {$r$};
      \node[braidred] at (1.86,0.25) {$z$};
      \foreach \row in {0,1,2,3} {
        \pgfmathsetmacro{\first}{-0.72*\row}
        \pgfmathsetmacro{\second}{\first-0.36}
        \CPcross{0}{\first}{1}
        \draw[cpstrand] (1.24,\first)--(1.24,\second);
        \CPcross{0.62}{\second}{\sgn}
        \draw[cpstrand] (0,\second)--(0,\second-0.36);
      }
      \draw[braidred,line width=0.95pt] (1.86,0)--(1.86,-2.88);
      \ifnum\sgn>0
        \node at (0.93,-3.24) {$\beta=(\sigma_1\sigma_2)^4$};
        \node[font=\footnotesize] at (0.93,-3.61) {$T(3,4)$};
      \else
        \node at (0.93,-3.24) {$\beta=(\sigma_1\sigma_2^{-1})^4$};
        \node[font=\footnotesize] at (0.93,-3.61) {$W(3,4)$};
      \fi
    \end{scope}
  }
\end{tikzpicture}
\caption{A torus knot and a weaving knot in the $3+1$ pattern.
The crossing convention is that of Figure~\ref{fig:cp2-words}.
The stationary strand $z$ gives the axis section.}
\label{fig:cp2-nontwist}
\end{figure}

The two knots in Figure~\ref{fig:cp2-nontwist} both have breadth six.
Their determinants, $3$ and $45$, distinguish the marked pairs in this
case. Indeed, by Subsection~\ref{subsec:higher-twist-rank-two} the
cover of $S^1\times C(K)$ defined by the kernel of mod-two
abelianization has first homology with torsion subgroup of order
$|\Delta_K(-1)|$. Each closure has the counts in~\eqref{eq:cp2-sw} and,
under the closed-module hypothesis for $X_i$, admits no symplectic form
in either orientation.

\subsubsection{Additional knot bars}

Arbitrary non-twist knots can also be placed in two additional
bars with the original peripheral maps. For any knots
$K_0,K_1$, attach their capped braid pieces to $W$ by
\eqref{eq:cp2-bar-marks}, and call the resulting closed manifold
$X(K_0,K_1)$. In the four-ended exterior before the polygon
caps are attached, the four polygon meridians freely generate
the fundamental group. Capping them kills this free basis and
gives Euler characteristic two. See~\cite[Proposition~2.3]{OpenAIKhovanov}
and~\cite[Section~2]{APCircle}.
Hence $X(K_0,K_1)$ is a homotopy four-sphere.

Under the same closed-module hypothesis for $X_i$, Theorem~1
of~\cite{APCircle} applied to the oriented smoothing
$\CP^2\#\bigl(-X(K_0,K_1)\bigr)$ of $\CP^2$ and the sphere
$X_i$ gives the exotic projective plane
\[
  P_i(K_0,K_1)=\CP^2\#(-X_i)\#\bigl(-X(K_0,K_1)\bigr).
\]
The projective line misses both connected-sum balls. The proof of
Proposition~\ref{prop:cp2-bar} therefore gives the same chamber
counts, and the argument following the proof excludes symplectic
forms in either orientation. The two braids in Figure~\ref{fig:cp2-nontwist} give
one choice of companions. Distinguishing the closed smoothings as
the companions vary remains open.

\subsubsection{An obstruction from the longitudinal count}

\begin{proposition}\label{prop:cp2-nontwist-count}
A closed manifold in~\eqref{eq:cp2-fulltwist} admits no symplectic
form in either orientation if
\[
  |A-d^2 kD|>1 .
\]
In particular, a marked exterior with $D\ne0$ would give infinitely
many pairwise nondiffeomorphic nonsymplectic projective planes
using the non-twist torus braids $(\sigma_1\sigma_2)^q$ with
$q\geq4$ and $3\nmid q$.
\end{proposition}

\begin{proof}
Suppose a symplectic form induces the projective-plane orientation.
Its canonical class has square $2\chi+3\sigma=9$, so the determinant
class $-K_\omega$ is one of $\pm3h$. In the symplectic homology
orientation, Taubes's theorem gives count one in the symplectic
chamber for that class. The signed wall-crossing formula for
$b_1=0$ gives count zero in the other chamber~\cite[Theorem~2.2 and Lemma~3.3]{LiLiuCone}. By conjugation the
absolute small-chamber count is the same for both
dimension-zero classes, and hence is at most one. The opposite
orientation has $b^+=0$, which rules out a symplectic form in that
orientation. This proves the obstruction.

For the torus braid, adding $k$ full twists gives $T(3,q+3k)$.
For $k\geq 0$ these have Alexander breadth $2(q+3k)-2>2$.
If $D\ne0$, the values $|A-9kD|$ are strictly increasing and
exceed one for all sufficiently large $k$. They distinguish the
closed manifolds.
\end{proof}

The exterior $F_i$ of Proposition~\ref{prop:cp2-nontwist-ball} retains
the projective line of square $+1$. Hence $A=D=0$ by
Subsection~\ref{subsec:cp2-full-twists}. An application of
Proposition~\ref{prop:cp2-nontwist-count} with $D\ne0$ requires an
exterior containing no smooth sphere of square $+1$.

\section*{AI disclosure}

The braided constructions in the present paper are due to the authors.
The authors used ChatGPT (OpenAI) to help write the paper using their ideas.
This includes preparing the figures, revising the exposition and checking proofs
and references.

\begingroup
\raggedbottom

\endgroup

\end{document}